\documentclass[11pt, leqno]{amsart} 
\usepackage{amssymb,amscd,amsfonts,amsbsy}
\usepackage{latexsym}
\usepackage{exscale}
\usepackage{amsmath,amsthm,amsfonts}
\usepackage{mathrsfs}
\usepackage{xcolor}
\usepackage[colorlinks=true,linkcolor=blue,citecolor=red,urlcolor=red, 
]{hyperref}
\usepackage{esint}
\usepackage{stmaryrd}
\usepackage{pifont}

\usepackage[utf8]{inputenc}

\calclayout

\usepackage{autobreak}
\allowdisplaybreaks

\makeatletter
\@namedef{subjclassname@2020}{%
  \textup{2020} Mathematics Subject Classification}
\makeatother

\theoremstyle{plain}
\newtheorem{theorem}[equation]{Theorem}
\newtheorem{lemma}[equation]{Lemma}
\newtheorem{corollary}[equation]{Corollary}
\newtheorem{proposition}[equation]{Proposition}

\theoremstyle{definition}

\numberwithin{equation}{section} 

\def\D{\mathcal{D}}
\def\E{\mathcal{E}}

\def\H{\mathbb{H}}

\def\R{\mathbb{R}}
\def\Rn{\mathbb{R}^n}

\newcommand{\ind}{\mathbf 1}
\newcommand{\supp}{\operatorname{supp}}
\newcommand{\dist}{\operatorname{dist}}
\newcommand{\diam}{\operatorname{diam}}

\newcommand{\Lip}{\operatorname{Lip}}

\newcommand{\tr}{\mathrm{tr}}

\begin{document}

\author{Mingming Cao}
\address{Mingming Cao\\
Institute for Advanced Study in Mathematics\\ 
Harbin Institute of Technology\\ 
Harbin 150001\\
People's Republic of China}
\email{mingming.cao@hit.edu.cn}

\thanks{The author was supported by the National Natural Science Foundation of China (No. 12571101, 12526417, and 12671117).}

\year=2026 \month=12 \day=14

\date{\today}




\begin{abstract}
Let $\mu$ be an $s$-Ahlfors--David regular measure in the Heisenberg group $\mathbb{H}^n$ ($n \ge 1$) of vertical codimension $m \in \{1,\dots,2n\}$, where $s = 2n + 2 - m$. We resolve the David--Semmes problem across all vertical codimensions in $\mathbb{H}^n$, by  characterizing when boundedness of a single $s$-dimensional Heisenberg Riesz transform with kernel $K_s = (1-s)^{-1}\nabla_H \rho^{1-s}$ captures the strong geometric lemma for $\mu$. More precisely, we prove that for $1 \le m \le n$, $\mu$ satisfies the strong geometric lemma for $\mu$ if and only if $K_s$ is bounded on $L^2(\mu)$; for $n < m \le 2n$, the same equivalence holds upon adjoining the higher spatial dimension condition. This reduces infinite families of horizontally odd Calder\'on--Zygmund operators to a single canonical kernel, establishes the converse $L^2$ bound in all codimensions, and explains why intrinsic Lipschitz graphs in $\mathbb{H}^1$ with unbounded Riesz transform [Chousionis, Li, Young, Mem. Amer. Math. Soc. 2026] necessarily fail the strong geometric lemma.
\end{abstract}

\title{The David--Semmes problem in the Heisenberg group} 

\maketitle


\section{Introduction}\label{sec:intro}

\subsection{Background}
A foundational question at the interface of harmonic analysis and geometric measure theory is to relate the boundedness of certain singular integral operators on $L^2(\mu)$ to the geometric properties of $\supp \mu$. In Euclidean space $\Rn$, David and Semmes \cite{DS93} introduced the notion of \emph{uniform rectifiability} for an $s$-Ahlfors--David regular ($s$-ADR) measure $\mu$, and proved that it is equivalent to the simultaneous $L^2(\mu)$-boundedness of all smooth, odd, $s$-dimensional Calder\'on--Zygmund operators. While the forward implication built upon the classical theory of singular integrals on Lipschitz graphs \cite{Cal, CMM, D88}, the converse raised the celebrated David--Semmes problem: 
\begin{align*}
& \emph{Does the $L^2(\mu)$-boundedness of the single $s$-dimensional Riesz} 
\\ 
& \emph{transform $K_s(x) = \tfrac{x}{|x|^{s+1}}$ suffice to force uniform rectifiability?}
\end{align*}

The resolution of the Euclidean David--Semmes problem encountered fundamental structural barriers across different dimensions, each requiring new methodological breakthroughs:
\begin{itemize}
\item Dimension $s = 1$ and the Menger curvature barrier. In the complex plane and for $1$-ADR measures in $\mathbb{R}^d$, Mattila, Melnikov, and Verdera \cite{MMV} (see also \cite{Fa}) resolved the problem using Melnikov's Menger curvature $c(x,y,z)^2$, an algebraic identity turning the symmetrized $L^2(\mu)$ norm of the Cauchy kernel into a nonnegative three-point collinearity functional. This breakthrough paved the way for the solutions of Vitushkin's conjecture \cite{D98} and Painlev\'e's problem \cite{NTV03, T03}, yet Menger curvature identities fail completely for $s \ge 2$, where symmetrizing higher-dimensional Riesz kernels destroys pointwise positivity \cite{Fa}.

\item Codimension one ($s = d - 1$) and the maximum-principle barrier. Nazarov, Tolsa, and Volberg \cite{NTV} overcame the absence of curvature by combining a weak-limit flattening lemma \cite{Pre, T08, Tolsa} with the Eiderman--Nazarov--Volberg variational scheme \cite{ENV, JNV, MT}. Reflecting across a shifted hyperplane and hiding the negative part of an adjoint test field inside the holes of non-flat cells, they derived a contradiction via the maximum principle for subharmonic functions, unlocking far-reaching advances in harmonic and elliptic measure \cite{AHMMMTV, AMTV, DT, MMPT, PPT}. However, reliance on harmonicity, Euclidean reflection, and the subharmonic maximum principle barred this method from higher codimensions and non-Euclidean groups \cite[Section~1]{NTV}.

\item Higher codimension ($2 \le s \le d - 2$) and renormalized excess propagation. Very recently, the remaining Euclidean range $2 \le s \le d - 2$ was treated in \cite{OAI}, building on the reflectionless measure theory of Jaye, Nazarov, and Tolsa \cite{JN18, JN, JNT}. Bypassing maximum principles altogether, this approach extracts a positive local fractional energy from pairing the Riesz kernel against renormalized normal heights on moving supports and establishes a weighted nonlocal affine rigidity theorem to propagate flatness across scales.
\end{itemize}

\subsection{Motivation}
While the Euclidean theory has reached a remarkable level of completeness, extending the David--Semmes problem to non-commutative sub-Riemannian manifolds---above all, the Heisenberg group $\mathbb{H}^n$, which serves as the model step-two Carnot group---has stood out as a major open problem in sub-elliptic harmonic analysis and metric geometric measure theory \cite[Sections~10.5--10.6]{M}. In $\mathbb{H}^n$, homogeneous subgroups of integer dimension $s = 2n + 2 - m$ ($1 \le m \le 2n$) that remain invariant under central translations are vertical $k$-planes $P = (a + V) \times \mathbb{R}$ with $k = 2n - m = s - 2$ horizontal directions; they serve as the canonical linear models in quantitative sub-Riemannian geometry, perimeter theory, and non-embeddability \cite{CFO, FS, FSS, NY18, NY22}. Analytically, the canonical $s$-dimensional Heisenberg Riesz kernel is the horizontal gradient $K_s = (1-s)^{-1}\nabla_H \rho^{1-s}$ of the negatively homogeneous powers of the Kor\'anyi norm $\rho$, which in codimension one ($m = 1, s = 2n + 1$) coincides up to a constant factor with $\nabla_H G$ for Folland's fundamental solution $G$ of the sub-Laplacian $-\Delta_H$ \cite{Fo}.

Prior to the present work, a complete single-operator characterization across all dimensions $n \ge 1$ and vertical codimensions $1 \le m \le 2n$ remained elusive, due to three fundamental gaps between Euclidean and sub-Riemannian phenomena:
\begin{enumerate}
\item From infinite operator families to a single Riesz transform. Existing quantitative rectifiability theorems across vertical codimensions in $\mathbb{H}^n$ followed the David--Semmes paradigm \cite{DS91} of assuming the simultaneous $L^2(\mu)$-boundedness of all admissible horizontally antisymmetric $s$-dimensional Calder\'on--Zygmund kernels, yielding the weak geometric lemma in $\mathbb{H}^1$ \cite{Or} and, recently, the vertical $k$-plane $\beta^2$-Carleson condition (under an isotropic product exclusion condition when $m > n$) in \cite{HJ} (cf. \cite{Hoff} for small-slope entire parabolic graphs). Under the $L^2(\mu)$-boundedness of a single Riesz transform, only qualitative or density criteria \cite{CM, CM14, DV, Me} and the companion codimension-one intrinsic-graph characterization for $n \ge 2$ were known. Conversely, even the forward $L^2$-boundedness of $K_s$ from the vertical $\beta^2$-Carleson condition alone had not been established across general vertical codimensions, as previous forward estimates relied on stronger graph or curve parameterizations \cite{CFOAdv, CLYR, FO21, FO23}.

\item Reconciling the codimension-one $\mathbb{H}^1$ phenomenon. For codimension-one intrinsic Lipschitz graphs, Chousionis, Li, and Young discovered a striking dimensional split: in $\mathbb{H}^n$ for $n \ge 2$, such graphs satisfy the vertical $\beta^2$-Carleson condition---the strong geometric lemma \cite{CLY} (see also \cite{CLY25})---and support an $L^2$-bounded Riesz transform, whereas in $\mathbb{H}^1$ ($n = 1, m = 1$) there exist intrinsic Lipschitz graphs on which the Heisenberg Riesz transform is unbounded \cite{CLYR}. Formulating uniform rectifiability directly through the vertical $\beta^2$-Carleson condition $\mathfrak{S}_2(\mu) < \infty$ resolves this tension for all $n \ge 1$: we show that $\mathfrak{S}_2(\mu) < \infty$ is necessary and sufficient for $L^2(\mu)$-boundedness of $K_{2n+1}$ even in $\mathbb{H}^1$, demonstrating that the pathological $\mathbb{H}^1$ graphs fail Riesz boundedness precisely because their uncontrolled central oscillation violates $\mathfrak{S}_2(\mu) < \infty$.

\item Two sub-Riemannian phase transitions across $1 \le m \le 2n$. Investigating all vertical codimensions simultaneously uncovers two critical thresholds with no Euclidean counterpart. The first threshold, $m = n$, is symplectic: $K_s$ cancels not only on vertical $k$-planes, but also on product measures whose horizontal factor is an $(k+1)$- or $(k+2)$-dimensional $\omega$-isotropic subspace ($\omega = 0$), where the group law becomes additive. Since isotropic subspaces of $\mathbb{R}^{2n}$ have dimension at most $n$, this second source of cancellation is absent when $1 \le m \le n$ ($k \ge n$), but becomes an unavoidable obstruction when $n < m \le 2n$ ($k < n$). The second threshold, $m = 2n$ ($k = 0, s = 2$), occurs at the central endpoint where approximating planes are translates of the vertical axis $\{a\} \times \mathbb{R}$ (compare $1$-rectifiability for horizontal curves of dimension $s = 1$ \cite{CL, FO21}). Since the center carries homogeneous dimension $2$ with zero horizontal directions, the inversion-antisymmetric part of $K_2$ vanishes cubically in horizontal displacements and fails to detect quadratic deviations from the axis; remarkably, the inversion-symmetric part $4tJz/\rho^5$ steps in as a central half-derivative operator to restore the full characterization.
\end{enumerate}

\subsection{Main theorem}

Write $p = (z_p, t_p) \in \mathbb{H}^n = \mathbb{R}^{2n} \times \mathbb{R}$, let $J$ be the standard orthogonal complex structure, and set $\omega(z,w) = \langle Jz, w\rangle$. We use the conventions
\[
(z,t)(w,u) = \Bigl(z+w, \, t+u + \frac{1}{2}\omega(z,w)\Bigr), \qquad \delta_r(z,t) = (rz, r^2 t),
\]
\[
\rho(z,t) = (|z|^4 + 16t^2)^{1/4}, \qquad d(p,q) = \rho(q^{-1}p).
\]
For $v \in \mathbb{R}^{2n}$, let $X_v f(p) = \frac{d}{da} f(p(av,0))\big|_{a=0}$. The components of $\nabla_H$ are the fields $X_v$ corresponding to the standard basis vectors, and we write $T = \partial_t$. The homogeneous dimension of $\mathbb{H}^n$ is $2n + 2$. We use $m$ for the vertical codimension and $k$ for the number of horizontal directions in the approximating planes; thus
\[
n \ge 1, \qquad 1 \le m \le 2n, \qquad k = 2n - m, \qquad s = k + 2 = 2n + 2 - m.
\]
Throughout, $\mu$ is a positive Radon measure whose support $E$ has positive diameter. We assume that $\mu$ is \emph{$s$-Ahlfors--David regular} ($s$-ADR) with constant $C_{\mathrm{reg}}$, that is,
\begin{equation*}
C_{\mathrm{reg}}^{-1} r^s \le \mu(B(x,r)) \le C_{\mathrm{reg}} r^s, \qquad \forall x \in E, \, 0 < r < \diam E.
\end{equation*}

We define the $s$-dimensional Heisenberg Riesz kernel and its annular truncations by
\begin{align*}
K_s(z,t)  
& := \frac{1}{1-s} \nabla_H \rho^{1-s}(z,t) = \frac{|z|^2 z + 4tJz}{\rho(z,t)^{s+3}}, 
\\
R_{\mu,\varepsilon,M} f(p) 
& := \int_{\varepsilon < d(p,q) < M} K_s(q^{-1}p) f(q) \, d\mu(q).
\end{align*}
The exponent $1-s$ makes $K_s$ homogeneous of degree $-s$, and our convention for convolution is $K * \mu(p) = \int K(q^{-1}p)\,d\mu(q)$ whenever defined. The particular gradient structure of $K_s$ will be decisive at the central endpoint $s = 2$. We would like to investigate the boundedness of the Heisenberg Riesz transform 
\begin{align}\label{R}
\tag{R}
\mathfrak{R}_s(\mu) 
:= \sup_{0 < \varepsilon < M < \infty} \|R_{\mu,\varepsilon,M}\|_{L^2(\mu) \to L^2(\mu)} < \infty. 
\end{align}

A vertical $k$-plane is a set $P = (a + V) \times \mathbb{R}$ with $V$ a linear $k$-plane in $\mathbb{R}^{2n}$, equipped with reference Haar measure $m_P = (\mathcal{H}_{\mathrm{Eucl}}^k|_{a+V}) \otimes dt$ (for $k = 0$, $P = \{a\} \times \mathbb{R}$ is a translate of the center). Since the time coordinate on $P$ is unrestricted, $d(p,P) = \operatorname{dist}_{\mathbb{R}^{2n}}(z_p, a+V)$. Given an $s$-ADR Radon measure $\mu$, we say that $\mu$ satisfies the \emph{the strong geometric lemma} if 
\begin{align}\label{S}
\tag{S}
\mathfrak{S}_2(\mu) 
& := \sup_{x,R} R^{-s} \int_{B(x,R)} \int_0^R \beta_\mu(p,r)^2 \frac{dr}{r}\,d\mu(p) < \infty,
\end{align}
where
\begin{align*}
\beta_\mu(x,r)^2 
& := \inf_P \frac{1}{r^s} \int_{B(x,r)} \bigg(\frac{d(p,P)}{r} \bigg)^2\,d\mu(p),
\end{align*}
and the infimum runs over vertical $k$-planes. Corollary \ref{bw} below shows that $\mathfrak{S}_2(\mu) < \infty$ also implies the vertical bilateral weak geometric lemma.

To quantify the isotropic product obstruction when $k < n$, notice that fixing $t$ in $K_s(z, t)$ gives $K_s(-z,t) = -K_s(z,t)$. On $U \times \mathbb{R}$ for an isotropic subspace $U$ ($\omega|_{U \times U} = 0$), the group law is additive, so integration against Lebesgue measure on $U$ cancels $K_s$ at every fixed time regardless of the time factor. When $k < n$, taking $\dim U = k + 1 \le n$ and a Euclidean $1/2$-ADR measure in time yields a measure of homogeneous dimension $(k+1) + 2(1/2) = s$ on which $R_{\mu,\varepsilon,M}$ is uniformly $L^2$-bounded while $\beta_\mu(x,r) \gtrsim 1$ at all scales (Section \ref{sec:why}). For measures $\lambda, \nu$ set
\[
d_{x,r}^A(\lambda,\nu) = r^{-s-1} \sup_{\substack{\operatorname{supp} f \subset B(x,Ar) \\ \operatorname{Lip}(f) \le 1}} \left| \int f\,d(\lambda - \nu) \right|, \qquad
\alpha_A(x,r) = \inf_{c \ge 0, \, P} d_{x,r}^A(\mu, c m_P).
\]
For $d' \in \{k+1, k+2\}$, let $\mathcal{M}_{d'}(x,r)$ consist of globally $s$-ADR measures with constant $C_{\mathrm{reg}}$ agreeing in $B(x,3r)$ with a left translate of $\mathcal{H}_{\mathrm{Eucl}}^{d'}|_U \otimes \lambda$, where $U$ is an isotropic $d'$-plane and $\lambda$ is a nonzero positive Radon measure on $\mathbb{R}$, and write
\[
\mathfrak{a}_{d'}(x,r) = \inf_{\nu \in \mathcal{M}_{d'}(x,r)} d_{x,r}^3(\mu,\nu), \qquad \inf \varnothing = +\infty.
\]
We say that $\mu$ satisfies the \emph{higher spatial dimension condition} (HSDC) of \cite[(3.3)]{HJ} if there exist $\varepsilon_0 > 0$ and $C_H < \infty$ such that for every admissible $(x,R)$,
\begin{equation}\tag{H}\label{H}
\int_{B(x,R)} \int_0^R \mathbf{1}_{\{\min(\mathfrak{a}_{k+1}(p,r), \, \mathfrak{a}_{k+2}(p,r)) < \varepsilon_0\}} \frac{dr}{r}\,d\mu(p) \le C_H R^s.
\end{equation}

Our main result characterizes vertical uniform rectifiability via the single Riesz transform $K_s$ across all Heisenberg groups and all vertical codimensions.

\begin{theorem}\label{main}
Let $n \ge 1$, $1 \le m \le 2n$, and $\mu$ be $s$-ADR with $s = 2n + 2 - m$. Then
\[
\eqref{S} \iff
\begin{cases}
\eqref{R}, & 1 \le m \le n, \\
\eqref{R} \text{ and } \eqref{H}, & n < m \le 2n.
\end{cases}
\]
\end{theorem}

The threshold $m=n$ has a simple explanation. For $1 \le m \le n$ we have $k = 2n - m \ge n$, so both comparison classes $\mathcal{M}_{k+1}$ and $\mathcal{M}_{k+2}$ are empty because no isotropic subspace of $\mathbb{R}^{2n}$ has dimension exceeding $n$; thus \eqref{H} holds vacuously. For $n < m \le 2n$, Section 10.1 verifies that \eqref{H} cannot be omitted. Compared with \cite[Theorem 3.4 and Corollary 3.5]{HJ}, Theorem \ref{main} reduces the hypothesis from all admissible $s$-dimensional singular integrals to the single vector-valued kernel $K_s$ and establishes the converse implication $\eqref{S} \implies \eqref{R}$ across the entire range $1 \le m \le 2n$.

In codimension one, the theorem has a direct consequence for
intrinsic Lipschitz graphs $\Gamma$. When $n\ge2$, the strong
geometric lemma of Chousionis, Li and Young \cite[Theorem~1.2]{CLY}
gives \eqref{S} for $\mu=\mathcal H^{2n+1}|_\Gamma$, and hence
\eqref{R}. Passing between equivalent homogeneous distances changes
only the aperture and the constants in \eqref{S}. When $n=1$, the
graphs in \cite{CLYR} with unbounded Riesz transform must fail
\eqref{S}, even though \eqref{H} is automatic.

To understand the second threshold at $m = 2n$ ($k = 0, s = 2$), decompose $K_s = K_s^a + K_s^e$ into its inversion-antisymmetric and inversion-symmetric parts:
\begin{equation*}
K_s^a(z,t) = \frac{|z|^2 z}{\rho(z,t)^{s+3}}, \qquad K_s^e(z,t) = \frac{4tJz}{\rho(z,t)^{s+3}},
\end{equation*}
and denote their uniform $L^2(\mu)$ truncation bounds by $(R)_a$ and $(R)_e$. Testing $K_s^a$ against a height function $f$ generates the nonlocal fractional energy
\[
\iint |f(p) - f(q)|^2 \frac{|z_p - z_q|^2}{d(p,q)^{s+3}}\,d\mu(p)\,d\mu(q).
\]
When $k \ge 1$ ($s > 2$), thin vertical tubes carry negligible measure and each ball contains enough horizontally separated points for this energy to control mean-square oscillation; consequently, $(R)_a$ and \eqref{H} alone imply \eqref{S}. When $k = 0$ ($s = 2$), however, this quadratic energy vanishes identically on translates of the center, and Proposition 10.1 constructs a lacunary $2$-ADR curve measure satisfying \eqref{H} and $(R)_a$ for which both \eqref{R} and \eqref{S} fail. Thus the symmetric part $K_2^e$ is indispensable at the central endpoint.

\subsection{Strategy of the proof}

For the forward implication $\eqref{S} \implies \eqref{R} \text{ and } \eqref{H}$ (Sections 3--4), geometric separation from higher-dimensional isotropic subspaces yields \eqref{H}. To establish \eqref{R} via the metric $T1$ theorem \cite{DH}, we first upgrade \eqref{S} on dyadic trees \cite{Christ, HK} to a Tolsa-type square estimate for Wasserstein $\alpha$-numbers (see Lemma \ref{density}) by combining the convex density functional $M^2/(M+A)$ with adapted cutoffs whose horizontal normal derivatives vanish on the fitting vertical planes, making plane-change errors quadratic. In Section \ref{sec:fwd}, we design distinct signed dyadic radial partitions for $K_s^a$ and $K_s^e$: a moment condition $\int_0^\infty \psi(u)u^{-2}\,du = 0$ annihilates first normal derivatives of the plane integral for $K_s^a$, while writing annular pieces of $K_s^e$ as central derivatives $T F_j$ of primitives with $\int_0^\infty \tilde{\xi}(u)\,du = 0$ eliminates linear horizontal errors for all $0 \le k \le 2n - 1$.

\begin{proposition}\label{prop:direct}
For $0 \le k \le 2n - 1$, \eqref{S} implies both \eqref{R} and \eqref{H}.
\end{proposition}

For the converse direction, we first locate a uniformly comparable flat subball inside every ball (Section \ref{sec:seed}). This is the sole step where \eqref{H} is used: descending along reflectionless tangent measures \cite{JN} via a vertical half-space contact principle and horizontal-flow invariance either lowers the horizontal dimension down to $k$, contradicts non-isotropy via central commutators, or produces an isotropic product measure ruled out by \eqref{H}.

\begin{proposition}\label{prop:seed}
Assume $(R)_a$ and \eqref{H}. For each $\varepsilon > 0$ there is $c_\varepsilon > 0$ such that for every admissible $(x,R)$ there exist $y \in E$, a radius $r$, and a vertical $k$-plane $P$ for which
\begin{equation}\label{seedcondition}
B(y,2r) \subset B(x,R), \qquad r \ge c_\varepsilon R, \qquad \sup_{p \in E \cap B(y,r)} d(p,P) < \varepsilon r.
\end{equation}
\end{proposition}

When $k \ge 1$ ($m < 2n$, Section \ref{sec:pos}), we propagate flatness from flat subballs to all finer scales using $(R)_a$ alone. Overcoming the vanishing of $J(p,q) = |z_p - z_q|^2 d(p,q)^{-s-3}$ on central fibers via a vertical-tube covering bound, we prove Bessel packing for energy-normalized tests (Lemma \ref{theta}) and compactness of rescaled least-squares heights on varying supports (Proposition \ref{improve}). Any limiting height satisfies a degenerate nonlocal equation on $W = V \times \mathbb{R}$, which we force to be horizontally affine (Lemma \ref{liouv}) via fractional Caccioppoli estimates \cite{DKP} and iterated left group differences \cite{RS} that exploit the sub-linear step-two metric shift $d(p,gp) \lesssim \sqrt{R}$, extending \cite{OAI}.

\begin{proposition}\label{prop:positive}
If $k \ge 1$, then $(R)_a$ and the flat subball property \eqref{seedcondition} imply \eqref{S}.
\end{proposition}

It remains to resolve the central endpoint $k = 0$ ($m = 2n, s = 2$) in Sections 7--9. Along the center, the linearization of $K_2^e$ acts as a one-dimensional half-derivative in time \cite{Stein}, which we use to recover the mean-square horizontal displacement
\[
D_r(p) = r^{-4} \int_{B(p,r)} |z_p - z_q|^2\,d\mu(q)
\]
across a block of $L$ scales while tracking the horizontal variance lost when averaging multiple points of $E$ sharing nearby time coordinates (controlled by the finest scale $D_h$ alone). Let $\sigma$ be the fixed small dyadic scale ratio of Section \ref{sec:pre} and set $r_j = \sigma^j$. Choose $\theta \in C_c^\infty((0,1))$ with $\sum_{j \in \mathbb{Z}} \theta(\sigma^{-j}u) = 1$ for $u > 0$, and define
\[
\xi(u) = \frac{\theta(u/\sigma) - \sigma\theta(u)}{1 - \sigma}, \qquad
P_j(z,t) = -\frac{Jz}{2\rho(z,t)} \xi\bigl(\rho(z,t)/r_j\bigr), \qquad \kappa_j = T P_j,
\]
so that $\sum_{j \in \mathbb{Z}} \kappa_j = K_2^e$ off the identity and $\int_0^\infty \xi(u)\,du = 0$.

\begin{proposition}\label{prop:block}
Suppose $0 \in E$ and $\operatorname{diam} E > 100$. Write $B_R = B(0,R)$. For each integer $L \ge 1$, let $h = \sigma^L$ and $Z_L = \sum_{j=0}^{L-1} \kappa_j * \mu$. There exist $c_* > 0$ and $C < \infty$, independent of $L$, such that $\alpha_{64}(0,1) \le c_* h^{13}$ implies
\begin{equation}\label{block}
\sum_{j=0}^{L-1} \int_{B_1} D_{r_j}\,d\mu \le C \left( \int_{B_8} |Z_L|^2\,d\mu + \inf_{a \in \mathbb{R}^{2n}} \int_{B_{32}} |z - a|^2\,d\mu + \int_{B_8} D_h\,d\mu \right).
\end{equation}
\end{proposition}

Because a $2$-ADR measure can hug a vertical axis while its density varies substantially in time, $\alpha_{64}$ need not be small everywhere, and the symmetric kernel $K_2^e$ fails to cancel on overlapping pieces of unequal time-projected density. Working on dyadic cubes with $B(x_Q, c_0 l(Q)) \cap E \subset Q \subset B(x_Q, C_0 l(Q))$, fix $H > 10(1 + C_0)$ and set
\[
\beta_Q = \beta_\mu(x_Q, H l(Q)), \qquad
b_Q = \frac{\operatorname{diam}\{z_p : p \in E \cap B(x_Q, H l(Q))\}}{H l(Q)}.
\]
On trees $\mathcal{T}$ where the horizontal diameter ratio $b_Q$ stays below a small threshold $\tau$, Section \ref{sec:tree} sums the block estimate \eqref{block} by tracking both the partial transform and the reciprocal density ratio via an explicit Bellman function \cite{VV}, whose Hessian structure inserts a squared density ratio into the linear transform increment so symmetrization compares both variables with Lebesgue measure $dt$.

\begin{proposition}\label{prop:tree}
Assume $(R)_e$. There are $\tau > 0$ and $C < \infty$ such that for every finite tree $\mathcal{T}$ with top $S$ satisfying $H l(S) < \operatorname{diam} E$,
\begin{equation}\label{treebound}
\sup_{Q \in \mathcal{T}} b_Q \le \tau \implies \sum_{Q \in \mathcal{T}} \beta_Q^2 \mu(Q) \le C \mu(S).
\end{equation}
\end{proposition}

Finally, to pack the exit cubes where $b_Q > \tau$ (Section \ref{sec:exit}), we return to the cubic antisymmetric kernel $K_2^a$: testing $K_2^a$ at record scales of $b_Q$ produces a quartic fractional energy in $W^{3/8,4}(\mathbb{R};\mathbb{R}^{2n})$ \cite{DNPV}, and localized diffeomorphism variations adapted from \cite{SV} force continuous sub-square-root solutions of the limiting quartic nonlocal equation on the center to be constant (Lemma \ref{ex:rigidity}), yielding a Carleson bound for all tree exits.

\begin{proposition}\label{prop:exit}
Assume $(R)_a$ and \eqref{seedcondition}. If \eqref{treebound} holds for some $\tau > 0$ and every such tree, then \eqref{S} holds.
\end{proposition}

\begin{proof}[Proof of Theorem \ref{main} assuming Propositions \ref{prop:direct}--\ref{prop:exit}]
Proposition \ref{prop:direct} proves the forward implication. Conversely, assume \eqref{R} and, when $m > n$, also \eqref{H}; for $m \le n$, \eqref{H} holds automatically. Since interchanging $p$ and $q$ preserves the annulus $\varepsilon < d(p, q) < M$, taking the half-difference and half-sum of each component and its adjoint gives $(R)_a$ and $(R)_e$ with norms at most $C_n \mathfrak{R}_s(\mu)$.

Proposition \ref{prop:seed} now gives \eqref{seedcondition}. If $m < 2n$, Proposition \ref{prop:positive} yields \eqref{S}. If $m = 2n$, Proposition \ref{prop:tree}, proved using Proposition \ref{prop:block}, gives \eqref{treebound} from $(R)_e$, and Proposition \ref{prop:exit} together with $(R)_a$ and \eqref{seedcondition} concludes \eqref{S}.
\end{proof}

The remainder of this article is organized as follows. Section \ref{sec:pre} sets up the dyadic grid on $E$, localizes \eqref{S}, and compares least-squares fitting vertical planes. Section \ref{sec:den} bounds Wasserstein $\alpha$-numbers by vertical $\beta$-numbers on dyadic trees and deduces the vertical bilateral weak geometric lemma. Section \ref{sec:fwd} establishes the direct estimate in Proposition~\ref{prop:direct} via the metric $T1$ theorem. Section \ref{sec:seed} analyzes antisymmetric pairings and proves the flat subball property (Proposition~\ref{prop:seed}), while Section \ref{sec:pos} establishes sub-Riemannian affine height rigidity and proves Proposition~\ref{prop:positive}, completing the converse for $1 \le m < 2n$. Sections~\ref{sec:fourier}--\ref{sec:exit} resolve the central endpoint $m = 2n$ ($s = 2$), proving the finite-block estimate (Proposition~\ref{prop:block}), the Bellman-function tree bound (Proposition~\ref{prop:tree}), and the quartic-energy exit packing (Proposition~\ref{prop:exit}), respectively. Finally, Section \ref{sec:examples} constructs counterexamples demonstrating the necessity of \eqref{H} for $m > n$ and the insufficiency of $(R)_a$ alone at $m = 2n$.

\section{Dyadic estimates and comparison of planes}\label{sec:pre}

\subsection{Localizing the square condition}

Let $\D$ be a dyadic system on $E$ as in Christ~\cite{Christ} and
Hyt\"onen--Kairema~\cite[Theorem~2.2]{HK}. We choose Borel cubes
that partition $E$ at each generation. Any two cubes are nested or
disjoint, and
\[
 B(x_Q,c_0\ell(Q))\cap E\subset Q\subset B(x_Q,C_0\ell(Q))\cap E.
\]
If the original ratio of successive lengths is $2^{-a_0}$, retaining
every $l$th generation gives a grid with ratio $\sigma=2^{-b_0}$,
$b_0=a_0l$. In this way we can make $\sigma$ as small as needed
without changing $c_0,C_0$. We restrict the grid to lengths below
$\diam E$, so that $\mu(Q)\asymp\ell(Q)^s$. We allow equality in
$Q\subset S$. A tree with top $S$ contains $S$ and, with each of its
cubes, every ancestor up to $S$. A cube may have any number of
children in the tree.

Fix $H>10(1+C_0)$ and put
\[
 \beta_Q=\beta_\mu(x_Q,H\ell(Q)),\qquad
 \alpha_L(Q)=\alpha_L(x_Q,\ell(Q))\quad (L\ge1).
\]
Both coefficients are bounded. For $\beta$ one can take a plane
through the center, and for $\alpha_L$ one can take the zero measure.
Unless otherwise indicated, constants may depend on the dimensions,
the regularity constant and the fixed geometric parameters. We keep
track of their dependence on parameters that we will choose later.

The definitions give the following comparisons under the inclusions
$B(x,r)\subset B(y,R)$ and $B(x,Lr)\subset B(y,L'R)$, respectively,
\[
 \beta_\mu(x,r)^2\le (R/r)^{s+2}\beta_\mu(y,R)^2,\qquad
 \alpha_L(x,r)\le (R/r)^{s+1}\alpha_{L'}(y,R).
\]
In each case we may use the same plane at both scales. In particular,
if $\widehat Q$ is the parent of $Q$ in the retained grid, then
$\beta_Q\le C_1\beta_{\widehat Q}$ for a fixed $C_1>1$.
When $k=0$, nesting of the enlarged balls also gives
$b_Q\le\sigma^{-1}b_{\widehat Q}$.

We will use the equivalence
\begin{equation}\label{pre:dyad}
 \eqref{S}\quad\Longleftrightarrow\quad
 \sup_{S\in\D}\frac{1}{\mu(S)}
     \sum_{Q\subset S}\beta_Q^2\mu(Q)<\infty .
\end{equation}
Indeed, if $p\in Q$ and $2H\ell(Q)\le r\le4H\ell(Q)$, then
$B(x_Q,H\ell(Q))\subset B(p,r)$. For a fixed $p$ these intervals
of radii have bounded overlap. Thus for $4H\ell(S)<\diam E$ the
forward implication follows by integration and an application of
\eqref{S} at $(x_S,4H\ell(S))$.

Conversely, $B(p,r)\subset B(x_Q,H\ell(Q))$ whenever $p\in Q$ and
$\sigma\ell(Q)<r\le\ell(Q)$. At the smallest grid length at least
$R$, only a bounded number of cubes meet $B(x,R)\cap E$. Summing
over their descendants gives \eqref{S}. If $E$ is bounded, the first
few generations with lengths comparable to $\diam E$ contribute
$O(\mu(S))$ to the discrete sum. For the continuous estimate at
radii near $\diam E$, we cover $E$ by a bounded number of top cubes
of length comparable to a small fixed fraction of $\diam E$ and
use the uniform bound for $\beta$ at all remaining radii. The same
argument allows any fixed enlargement of the balls, provided we
also enlarge the test region when comparing the $\alpha_L$.

We will often need to compare coefficients near a tree with those
on the tree itself. Let $F_i$ be the union of the cubes of
$\mathcal T$ of length $r_i=\sigma^i\ell(S)$. Given $B_0,L\ge1$,
fix $a$ so that $(B_0+1+L)\sigma^a+C_0<H$. If $i\ge a$ and $p\in E$
is within $B_0r_i$ of $F_i$, choose a tree cube of length $r_i$
within $(B_0+1)r_i$ of $p$. Its ancestor $P$ lying $a$ generations
above it satisfies
\[
 B(p,Lr_i)\subset B(x_P,H\ell(P)).
\]
We may therefore compare the coefficients at $p$ with $\beta_P$
and $\alpha_H(P)$. In any one generation the points of an
$r_i$-separated family assigned to the same $P$ satisfy
$\sum_p r_i^s\lesssim\mu(P)$, by the lower mass bound on the disjoint
balls of radius $r_i/3$. Covering the neighborhood of $F_i$ by
$r_i$-balls gives the corresponding integral estimates. On the
first $a$ generations the uniform bounds for the coefficients suffice.

\subsection{Least squares in the horizontal variables}

The distance from $p=(z,t)$ to $P=(a+V)\times\R$ equals the
Euclidean distance from $z$ to $a+V$. Indeed, if $h$ is the
orthogonal displacement from $z$ to $a+V$, then $p(h,0)\in P$ and
$d(p,p(h,0))=|h|$. Projection onto the horizontal variables gives
the reverse inequality. For $x\in P$, left translation by $x^{-1}$
carries $m_P$ to Lebesgue measure on $V\times\R$, since for each
fixed $z$ it acts on the time coordinate by translation. Thus
$m_P(B(x,r))=c_k r^{k+2}$, with $c_k>0$ independent of the
direction of $V$.

\begin{lemma}[Covariance and comparison of fits]\label{cov}
Assume $k\ge1$. Let $B=B(x,r)$ with $x\in E$ and $r<\diam E$,
and let $\bar z_B$ and $\Sigma_B$ be the mean and covariance of
$z_p$ with respect to $\mu|_B/\mu(B)$. At least $k$ eigenvalues of
$\Sigma_B$ are $\ge c r^2$. A least squares plane has equation
$\Pi_B z=b_B=\Pi_B\bar z_B$, where $\Pi_B$ is the orthogonal
projection onto the span of eigenvectors corresponding to the $m$
smallest eigenvalues.
If two vertical fits on $B$ have root mean square errors $\le ur$,
their normal projections differ by $O(u)$ and their affine normal
residuals differ by $O_C(ur)$ throughout $B(x,Cr)$.
\end{lemma}
\begin{proof}
Let $0<\tau<1/10$. The part of $B$ within $\tau r$ of any
vertical plane of horizontal dimension $k-1$ can be covered by
$O(\tau^{-(k+1)})$ balls of radius $C\tau r$. Indeed, its nearest
points on the plane lie in $B(x,2r)$, and the plane has homogeneous
dimension $k+1$. The upper growth bound gives total mass
$O(\tau r^s)$ for this cover. For $\tau$ sufficiently small this is
at most $\mu(B)/2$, so the mean squared distance to the plane is at
least $\tau^2r^2/2$.

For a plane with equation $\Pi z=b$ the mean squared error is
$\tr(\Pi\Sigma_B)+|\Pi\bar z_B-b|^2$. Its minimum over offsets and
orthogonal projections of rank $m+1$ is the sum of the $m+1$
smallest eigenvalues of $\Sigma_B$. Hence the $(m+1)$st eigenvalue
in increasing order is at least $\tau^2r^2/(2(m+1))$. The analogous
minimization for rank $m$ gives the stated formula for $\Pi_B$.
Since $\Sigma_B\ge cr^2(I-\Pi_B)$ as quadratic forms, every rank
$m$ orthogonal projection $\Pi$ satisfies
\[
 \|\Pi-\Pi_B\|_{\rm HS}^2
 =2\tr(\Pi(I-\Pi_B))\le C r^{-2}\tr(\Pi\Sigma_B).
\]
In particular, if the root mean square error of $\Pi z=b$ is at
most $ur$, then for $p\in B(x,Cr)$,
\[
 |(\Pi z_p-b)-(\Pi_B z_p-b_B)|
 \le \|\Pi-\Pi_B\|\,|z_p-\bar z_B|+|\Pi\bar z_B-b|
 \lesssim_C ur .
\]
Comparing each fit with the minimizing one proves the claim. For
fits on two larger balls containing $B$, we may first restrict the
errors to $B$, at the expense of the corresponding volume and scale
ratios.
\end{proof}

When $k=0$ all normal projections are the identity. The exact formula
\begin{equation}\label{pre:axis}
 \int_B|z_p-a|^2\,d\mu(p)
 =\int_B|z_p-\bar z_B|^2\,d\mu(p)+\mu(B)|a-\bar z_B|^2
\end{equation}
gives the unique best axis and controls the separation of any two
fits by the sum of their root mean square errors.

\section{Approximation by constant multiples of plane measure}\label{sec:den}

The Jones numbers measure the mean square deviation from a plane.
In the singular integral estimates we also need to know how close
$\mu$ is to a constant multiple of measure on that plane. Following
Tolsa~\cite{Tolsa}, we measure the latter discrepancy by testing
against Lipschitz functions. It is important here that we can stop
at different depths on different branches of the tree.

\begin{lemma}\label{density}
Let $\mu$ be $s$-Ahlfors regular, $s=k+2$, $0\le k\le2n-1$, and let
$\mathcal T$ be a finite tree with top $S\in\D$. For
$\beta_Q=\beta_\mu(x_Q,H\ell(Q))$ with $H$ fixed and greater than
ten times the lattice diameter constant, we have
\[
 \sum_{Q\in\mathcal T}\alpha_L(Q)^2\mu(Q)
 \le C_L\left(\mu(S)+\sum_{Q\in\mathcal T}\beta_Q^2\mu(Q)\right).
\]
The constant also depends on the dimensions, the regularity and lattice
constants, and $H$. It is independent of the depth and shape of
$\mathcal T$.
\end{lemma}

\begin{proof}
We estimate the density on a ball by integrating the same smooth
cutoff against $\mu$ and against measure on a fitting plane. If the
two integrals are $M$ and $A$, the convex function $M^2/(M+A)$
allows us to sum the squared changes in density from one generation
to the next. The difficulty is that the plane also changes. We choose
the cutoffs so that their normal derivatives vanish on the fitting
planes. The resulting error in the telescoping sum is quadratic in
the displacement of the planes.

\medskip
\noindent\textit{Nets and cutoffs.}
Let $r_i=\sigma^i\ell(S)$. We leave the choice of $\sigma$ until the
absorption argument below. In the recurrences, $C$ is independent of
$\sigma$ and $C_\sigma$ may depend on it. We may assume
$M_1\ell(S)<\diam E$ for the fixed aperture $M_1$ chosen below.
Otherwise we discard the finitely many initial levels where this
fails. Their total contribution is $O_L(\mu(S))$, with dependence
on $M_1$ and the grid understood, and the remaining trees have
disjoint tops.

At each level $i$ let $\{p_u:u\in\mathcal N_i\}$ be a maximal
$r_i$-separated net in $E$, with the level included in the index
$u$. For a large fixed aperture $M$, let $P_u=(a_u+V_u)\times\R$
minimize the squared error at $(p_u,Mr_i)$. If $d(p_u,P_u)>r_i/4$,
we replace $P_u$ by the parallel plane through $p_u$. In this case
the lower mass bound on $B(p_u,r_i/8)$ gives
$\beta_\mu(p_u,Mr_i)\ge c_M>0$. Since the new plane lies within
$Mr_i$ of every point in the ball, its root mean square error is
still bounded by $C_M r_i\beta_\mu(p_u,Mr_i)$. We write
$\sigma_u=m_{P_u}$ for the measure on the resulting plane.

There are smooth nonnegative functions $\psi_u$ equal to one on
$B(p_u,3r_i)$, supported in $B(p_u,C_{\rm b}r_i)$, with uniformly bounded
derivatives in coordinates translated to $p_u$ and dilated to unit
scale, such that
\begin{equation}\label{den:normal}
 X_e\psi_u=0\quad\hbox{on }P_u\quad(e\perp V_u),
 \qquad X_e f(p)=\left.\frac{d}{da}f(p\cdot(ae,0))\right|_{a=0}.
\end{equation}
To construct $\psi_u$, choose $o_u\in P_u$ with $d(o_u,p_u)\le r_i/4$
and write $p=o_u\cdot(v,t)\cdot(h,0)$ with $v\in V_u$ and
$h\in V_u^\perp$. We take the product of a smooth cutoff in
$(v/r_i,t/r_i^2)$ and one in $h/r_i$ that is constant near zero.
The coordinate maps and their inverses have uniform bounds on compact
sets after rescaling. At $h=0$ the curve in \eqref{den:normal}
changes only $h$, whether or not $V_u^\perp$ is isotropic.

Put $\Psi_i=\sum_{u\in\mathcal N_i}\psi_u$ and
$\phi_u=\psi_u/D(\Psi_i)$, where $D$ is smooth, $D(t)\ge\max(t,1/2)$
for $t\ge0$ and $D(t)=t$ for $t\ge1$. Bounded overlap gives
\begin{equation}\label{den:partition}
 \Phi_i:=\sum_{u\in\mathcal N_i}\phi_u\le1,\quad
 \Phi_i=1\text{ if }\dist(p,E)<r_i,\quad
 \phi_u\ge c\text{ on }B(p_u,2r_i),\quad
 \Lip(\phi_u)\le C/r_i .
\end{equation}
Indeed, every point in the indicated tube lies within $2r_i$ of
a net point, so $\Psi_i\ge1$ there. The scaled derivatives of $\phi_u$
of each fixed order are uniformly bounded, which gives the Lipschitz
estimate by the group law on the unit ball.

Define
\[
 M_u=\int\phi_u\,\, d\mu,\quad A_u=\int\phi_u\,\, d\sigma_u,\quad
 c_u=M_u/A_u,\quad \lambda_u=\frac{M_u}{M_u+A_u},\quad
 H_u=\frac{M_u^2}{M_u+A_u}.
\]
Then $M_u\asymp A_u\asymp r_i^s$ by \eqref{den:partition} and the
choice of $P_u$. In particular $\lambda_u$ is uniformly separated from
zero and one. Define the reciprocal density and local discrepancy by
\[
 \eta_u=\frac{A_u}{M_u},\qquad
 d_u=\frac1{M_u}\sup_{\Lip(f)\le1/r_i}
 \left|\int f\phi_u\,\, d(\eta_u\mu-\sigma_u)\right|.
\]
We have $\eta_u\asymp1$ and $\lambda_u=(1+\eta_u)^{-1}$.
With $\mu-c_u\sigma_u$ in place of $\eta_u\mu-\sigma_u$ the same
normalized supremum equals $c_ud_u$. Since $\phi_u(\eta_u\mu-\sigma_u)$
has mass zero, we may subtract $f(p_u)$ from each test. This gives a
uniform bound for $d_u$.

\medskip
\noindent\textit{Changing the plane.}
Call $u\in\mathcal N_i$ and $v\in\mathcal N_{i+1}$ neighbors, written
$u\sim v$, if $d(p_u,p_v)\le 3C_{\rm b}r_i$. This includes every pair with
intersecting supports. For each $v$ there are at most $C$ neighboring
$u$, and $\sum_{v\sim u}M_v\le C M_u$. Set
$b_u=\beta_\mu(p_u,M_1r_i)$, with $M$ sufficiently large relative to
$C_{\rm b}$ and $M_1$ sufficiently large relative to $M$.
Here $b_u$ measures a mean square error, whereas $b_Q$ for a cube
at $k=0$ measures a horizontal diameter. We claim that changing the
plane in an integral of the cutoffs alone gives a quadratic error.
In the presence of a Lipschitz test we will only need a linear bound.
More precisely,
\begin{align}
 \sum_{v\sim u}\left|\int\phi_u\phi_v\,\, d(\sigma_u-\sigma_v)\right|
    &\le C_\sigma b_u^2 M_u, \label{den:switch2}\\
 \sum_{v\sim u}\left|\int f\phi_u\phi_v\,\, d(\sigma_u-\sigma_v)\right|
    &\le C_\sigma b_u M_u
 \quad\bigl(\Lip(f)\le 1/r_i,\ f(p_u)=0\bigr).
 \label{den:switch1}
\end{align}
When $b_u$ is bounded below by a positive constant depending on
$\sigma$, both bounds follow from the mass estimates and
$\sum_{v\sim u}M_v\lesssim M_u$. We may therefore assume $b_u$ is
sufficiently small. By translation and dilation we take $p_u=0$
and $r_i=1$.

We first compare all the planes whose cutoffs occur in either
partition on $B(0,10C_{\rm b})$, including those in the denominators.
For each such plane we compare its fit with the minimizer for $b_u$
on a ball centered at its own net point and of radius comparable
to its scale. By minimality and containment in $B(0,M_1)$ both
mean squared errors on this smaller ball are at most
$C_\sigma b_u^2$. The replacement criterion therefore rules out any
change to the minimizing fits. For $k\ge1$, Lemma~\ref{cov} bounds
the angle with $V_u$ and the distance of the horizontal affine parts
from $a_u+V_u$ on $B(0,10C_{\rm b})$ by $C_\sigma b_u$. When $k=0$,
\eqref{pre:axis} gives $|a_w-a_u|\le C_\sigma b_u$ for every index
$w$ under consideration.

We can thus parametrize a neighboring plane $P_v$ over $P_u$ by
\[
   p=(z,t)\longmapsto p\cdot(h(z),0),
   \qquad h(z)\in V_u^\perp .
\]
Here $h$ is affine on $a_u+V_u$ and
$|h(z)|+\|Dh\|\le C_\sigma b_u$ on the bounded region in question.
The central coordinate changes by a translation for fixed $z$.
Consequently the Jacobian for the two plane measures is
$\det(I+(Dh)^*Dh)^{1/2}=1+O_\sigma(b_u^2)$. For $k=0$
the displacement is the constant $a_v-a_u$ and the Jacobian is one.
If either endpoint contributes to the integrals, the whole segment
$p\cdot(th(z),0)$, $0\le t\le1$, lies in a fixed enlargement of
$B(0,C_{\rm b})$, by horizontal projection onto $a_u+V_u$ and the
bound on $h$.

At any point of this segment, and for a unit vector $e\perp V_u$,
each cutoff $\psi_w$ meeting the segment satisfies
$|X_e\psi_w|\le C_\sigma b_u$. Indeed, the distance to $P_w$ and the
length of the projection of $e$ onto $V_w$ are both $O_\sigma(b_u)$.
The estimate follows from \eqref{den:normal} and the scaled second
derivative bounds. Since it also applies to the cutoffs in the
denominators, the same bound holds for $\phi_u$ and $\phi_v$.
Integrating along the segment gives
\[
 |(\phi_u\phi_v)(p(h(z),0))-(\phi_u\phi_v)(p)|
 \le C_\sigma b_u|h(z)|\le C_\sigma b_u^2.
\]
A Lipschitz test $f$ as in \eqref{den:switch1} is bounded on this
region and changes by at most $|h(z)|$ along the segment. Together
with the Jacobian estimate, these bounds give \eqref{den:switch2}
and \eqref{den:switch1} after integration, summation over the at most
$C_\sigma$ neighbors and rescaling.

\medskip
\noindent\textit{Two consecutive levels.}
For $u\in\mathcal N_i$ and $v\in\mathcal N_{i+1}$ put
\begin{align*}
 M_{uv}&=\int\phi_u\phi_v\,\, d\mu,&
 A_{uv}&=\int\phi_u\phi_v\,\, d\sigma_v,\\
 G_u&=\int\phi_u(1-\Phi_{i+1})\,\, d\sigma_u,&
 D_u&=\sum_v(M_{uv}+A_{uv})(\lambda_v-\lambda_u)^2 .
\end{align*}
The sums here run over the entire net at level $i+1$. The identities
$\sum_v M_{uv}=M_u$ and
\begin{equation}\label{den:vol}
 A_u-\sum_v A_{uv}=G_u+O_\sigma(b_u^2 M_u)
\end{equation}
follow from \eqref{den:partition} and \eqref{den:switch2}. The finer
cutoffs sum to one on $E$ but may sum to less than one on $P_u$.
The term $G_u\ge0$ measures this deficit.

We now express the discrepancy at $u$ in terms of those at the
next level. For a test $f$ in the definition of $d_u$, normalized
by $f(p_u)=0$, we have
\begin{align*}
 \int f\phi_u\,\, d(\mu-c_u\sigma_u)
 &=\sum_v\int f\phi_u\phi_v\,\, d(\mu-c_v\sigma_v)\\
 &\quad+\sum_v(c_v-c_u)\int f\phi_u\phi_v\,\, d\sigma_v\\
 &\quad+c_u\sum_v\int f\phi_u\phi_v\,\, d(\sigma_v-\sigma_u)
       -c_u\int f\phi_u(1-\Phi_{i+1})\,\, d\sigma_u .
\end{align*}
Since $\Lip(f\phi_u)\le C/r_i$, the first sum is bounded by
$C\sigma\sum_{v\sim u}M_v d_v$. The second is at most
$C(M_u D_u)^{1/2}$ by Cauchy--Schwarz,
$|c_v-c_u|\le C|\lambda_v-\lambda_u|$ and
$\sum_v A_{uv}\lesssim M_u$. The third sum is controlled by
\eqref{den:switch1}, and the last term is bounded by $CG_u$.
Squaring, using $G_u\lesssim M_u$ and taking the supremum gives
\begin{equation}\label{den:rec}
 M_ud_u^2\le C(D_u+G_u)+C\sigma^2\sum_{v\sim u} M_vd_v^2
                          +C_\sigma b_u^2 M_u .
\end{equation}

To sum $D_u+G_u$ we use the supporting linear forms of the convex
function $M^2/(M+A)$, namely
$h_\lambda(M,A)=2\lambda M-\lambda^2(M+A)$.
At $(M_u,A_u)$ the maximizing parameter is $\lambda_u$, so
$H_u=h_{\lambda_u}(M_u,A_u)$. Expanding the difference of two such
forms gives
\begin{align*}
 h_{\lambda_v}(M_{uv},A_{uv})-h_{\lambda_u}(M_{uv},A_{uv})
 &=(M_{uv}+A_{uv})(\lambda_v-\lambda_u)^2\\
 &\quad+2(\lambda_v-\lambda_u)
          [M_{uv}-\lambda_v(M_{uv}+A_{uv})].
\end{align*}
The bracket equals $(1-\lambda_v)\int\phi_u\phi_v\,
\, d(\mu-c_v\sigma_v)$, whose absolute value is at most
$C\sigma M_vd_v$. Summing the terms with parameter $\lambda_u$
introduces $\lambda_u^2G_u$ with a positive sign by \eqref{den:vol}.
Since $\lambda_u$ is bounded away from zero, we obtain
\begin{align}
 D_u+cG_u
 &\le \sum_v h_{\lambda_v}(M_{uv},A_{uv})-H_u
    +C_\sigma b_u^2 M_u
    +C\sigma\sum_{v\sim u}|\lambda_v-\lambda_u|M_vd_v .
 \label{den:entropy}
\end{align}

\medskip
\noindent\textit{Localization and summation.}
Recall that $F_i$ is the union of the cubes of $\mathcal T$ at
scale $r_i$. To keep track of the boundary of these nested sets we
use the indices and cutoffs
\[
 I_i=\{u\in\mathcal N_i:\dist(p_u,F_i)\le A_*r_i\},\qquad
 w_i=\sum_{u\in I_i}\phi_u ,
\]
where $A_*\ge100C_{\rm b}$ is fixed. We call the indices in $I_i$
active and take $I_i$ empty after the last level. Since
$F_{i+1}\subset F_i$, for $\sigma$ sufficiently small every neighbor
$u\sim v$ of $v\in I_{i+1}$ belongs to $I_i$. Also,
$C_{\rm b}r_{i+1}<r_i$ puts $\supp\phi_v$ in the tube where
$\Phi_i=1$, so $w_i=1$ there. Even if $v$ is inactive, a single
neighbor in $I_i$ suffices to give $w_{i-1}=1$ on $\supp\phi_v$
when $i\ge1$, by the same triangle inequality one level higher.
In particular $w_{i+1}\le w_i$ on $E$ and
\begin{equation}\label{den:collar}
 \sum_{\substack{v\notin I_{i+1}\\
                    v\sim u\text{ for some }u\in I_i}}M_v
 \le\int(w_{i-1}-w_{i+1})\,\, d\mu,\qquad i\ge1 .
\end{equation}
Indeed, the cutoffs on the left sum to at most $1-w_{i+1}$ and
are supported where $w_{i-1}=1$. Summing the right side over
$i\ge1$ gives at most $C\mu(S)$ by telescoping, since regularity
gives $\int w_0\,\, d\mu\le C\mu(S)$.

Write $\mathcal H_i=\sum_{u\in I_i} H_u$ and
$\mathcal D_i=\sum_{u\in I_i}D_u$. The first term on the right of
\eqref{den:entropy}, summed in $u\in I_i$, satisfies
\begin{equation}\label{den:telescope}
 \sum_{u\in I_i}\sum_v h_{\lambda_v}(M_{uv},A_{uv})
 \le \mathcal H_{i+1}+2\int(w_i-w_{i+1})\,\, d\mu.
\end{equation}
The active indices contribute exactly $\mathcal H_{i+1}$ since
$w_i=1$ on their supports. Each remaining summand is bounded above by
$2M_{uv}$, and $w_iw_{i+1}=w_{i+1}$ on $E$.

The last term in \eqref{den:entropy} carries the full mass $M_v$,
even when the overlap mass $M_{uv}$ is arbitrarily small. To sum
this term we need the following bound, uniform in $\sigma$,
\begin{equation}\label{den:bridge}
 \sum_{v\in I_{i+1}}\sum_{u\sim v} M_v|\lambda_v-\lambda_u|^2
       \le C(\mathcal D_i+\mathcal D_{i-1})\qquad (i\ge1).
\end{equation}
To prove it, let $u'=u'(v)\in\mathcal N_i$ index a point nearest
$p_v$ and, for each $u\sim v$, let $a=a(u)\in\mathcal N_{i-1}$
index a point nearest $p_u$. All these indices are active. By \eqref{den:partition},
$\phi_{u'}\ge c$ on $\supp\phi_v$ and $\phi_a\ge c$ on the supports
of both $\phi_u$ and $\phi_{u'}$, provided $\sigma$ is sufficiently
small. Hence
\[
 M_{u'v}\ge cM_v,\qquad M_{au}\ge cM_u,\qquad M_{au'}\ge cM_{u'}.
\]
We split $\lambda_v-\lambda_u$ along the path $v,u',a,u$. After
squaring and summing, the first difference contributes at most
$C\mathcal D_i$, since $v$ has only boundedly many coarser neighbors.
For the last difference we use $\sum_{v\sim u}M_v\lesssim M_u$.
For the middle difference, each $u'$ admits only boundedly many
$u$ because $d(p_u,p_{u'})\le(3C_{\rm b}+1)r_i$, and
$\sum_{v:u'(v)=u'} M_v\lesssim M_{u'}$. Thus the last two differences
contribute at most $C\mathcal D_{i-1}$, proving \eqref{den:bridge}.

We can now sum the recurrences. Write
\[
 \mathcal A=\sum_i\sum_{u\in I_i}M_ud_u^2,\qquad
 \mathcal B=\sum_i\sum_{u\in I_i}b_u^2 M_u,\qquad
 \mathcal J=\sum_i\sum_{u\in I_i}(D_u+G_u).
\]
The initial level in all three sums is bounded by $C\mu(S)$.
In the last term of \eqref{den:entropy} the inactive neighbors
contribute at most $C\mu(S)$ by \eqref{den:collar} and bounded
overlap. For the active ones, Cauchy--Schwarz and \eqref{den:bridge}
give
\[
 \sum_{i\ge1}\sum_{v\in I_{i+1}}\sum_{u\sim v}
 M_v|\lambda_v-\lambda_u|d_v
 \le C\mathcal J^{1/2}\mathcal A^{1/2}.
\]
Thus summing \eqref{den:entropy} and \eqref{den:rec} and applying
\eqref{den:telescope} and \eqref{den:collar} yields
\begin{align*}
 \mathcal J&\le C\mu(S)+C_\sigma\mathcal B+
                       C\sigma\mathcal J^{1/2}\mathcal A^{1/2},\\
 \mathcal A&\le C\mu(S)+C_\sigma\mathcal B+C\mathcal J+C\sigma^2\mathcal A .
\end{align*}
Young's inequality bounds the mixed term by
$\mathcal J/2+C\sigma^2\mathcal A$. Substituting the resulting
bound for $\mathcal J$ into the second inequality, we can now fix
$\sigma$ small enough to absorb the terms in $\mathcal A$. This gives
\begin{equation}\label{den:conclusion}
 \mathcal A+\mathcal J\le C_\sigma(\mu(S)+\mathcal B).
\end{equation}

\medskip
\noindent\textit{Return to the lattice.}
The local comparison from Section~\ref{sec:pre} applies with
$B_0=A_*$ and $L=M_1$. For each $u\in I_i$ it gives an ancestor
$P\in\mathcal T$ a fixed number of generations above level $i$ with
$B(p_u,M_1r_i)\subset B(x_P,H\ell(P))$. Thus $b_u\le C\beta_P$,
and the $M_u$ assigned to each $P$ sum to at most $C\mu(P)$.
The initial levels for which the ancestor is unavailable contribute
at most $C\mu(S)$. We conclude that
$\mathcal B\lesssim\mu(S)+\sum_{P\in\mathcal T}\beta_P^2\mu(P)$.

To recover $\alpha_L(Q)$ for $Q\in\mathcal T$, we take the smallest
selected radius $r_i\ge2L\ell(Q)$. The initial generations for which
no such radius exists contribute at most $C_L\mu(S)$. A net point
$p_u$ nearest $x_Q$ at level $i$ is active, since the ancestor of
$Q$ at that level belongs to $\mathcal T$. Moreover $\phi_u\ge c$
on $B(x_Q,L\ell(Q))$. For a test $g$ defining $\alpha_L(Q)$ we can
therefore write $g=\phi_u[g/\max(\phi_u,c)]$. The bracket has
Lipschitz constant at most $C$ since $\|g\|_\infty\le C L\ell(Q)$.
Using $c_u\sigma_u$ as the comparison measure gives
\[
 \alpha_L(Q)\le C\ell(Q)^{-s-1}r_i M_ud_u
 \le C_{L,\sigma}d_u ,
\]
where $r_i<2L\ell(Q)/\sigma$. The cubes assigned to a given $u$
belong to a bounded number of generations, all lie in a fixed
enlargement of $B(p_u,r_i)$, and have total mass at most
$C_{L,\sigma}M_u$. Summing and applying \eqref{den:conclusion}
proves the lemma.
\end{proof}

\begin{corollary}\label{bw}
Condition \eqref{S} implies the vertical bilateral weak geometric lemma.
More precisely, for every $\varepsilon>0$ and every admissible $(x,R)$,
\[
 \int_{B(x,R)}\int_0^R
 \ind_{\{b\beta_E(p,r)>\varepsilon\}}\frac{dr}{r}\,d\mu(p)
 \lesssim_\varepsilon R^s ,
\]
where
\[
 b\beta_E(p,r)=\frac1r\inf_P\left(
 \sup_{q\in E\cap B(p,r)}d(q,P)+\sup_{q\in P\cap B(p,r)}d(q,E)\right)
\]
and an empty supremum is taken as zero.
\end{corollary}
\begin{proof}
Lemma~\ref{density} and the ball comparisons in Section~\ref{sec:pre}
give the square Carleson estimate for $\alpha_4$. If $\alpha_4(x,r)$
is sufficiently small, testing a near-minimizer $cm_P$ first with
$(r/2-d(x,\cdot))_+$ and then with $(2r-d(x,\cdot))_+$ shows that
$P$ meets $B(x,r/2)$ and $c$ is bounded above and away from zero.
For $0<\varepsilon<1$, suppose a point of $E\cap B(x,r)$ lies at
distance $>\varepsilon r$ from $P$, or a point of $P\cap B(x,r)$
lies at distance $>\varepsilon r$ from $E$. A tent of radius
$\varepsilon r/2$ centered there integrates to zero against one
measure and to at least a constant times $\varepsilon^{s+1}r^{s+1}$
against the other. Applying this observation with $\varepsilon/2$
gives $\alpha_4(x,r)\gtrsim\varepsilon^{s+1}$ whenever
$b\beta_E(x,r)>\varepsilon$. Chebyshev's inequality proves the claim.
\end{proof}

\begin{corollary}\label{den:net}
Fix $A_*\ge100 C_{\rm b}$ and $L\ge1$. With the preceding notation let
\[
 o_u(L)=
 \max_{\substack{q\in\mathcal N_i\\d(p_q,p_u)\le Lr_i}}
           |\eta_q-\eta_u|,\qquad u\in\mathcal N_i.
\]
For every tree as in Lemma~\ref{density},
\begin{align*}
 &\sum_i\sum_{u\in I_i}M_u
  \big(\alpha_L(p_u,r_i)^2+\beta_\mu(p_u,Lr_i)^2
                +d_u^2+o_u(L)^2\big)\\
 &\hspace{28mm}\lesssim_{A_*,L}
 \mu(S)+\sum_{Q\in\mathcal T}\beta_Q^2\mu(Q).
\end{align*}
The conclusion also holds with $\eta_u$ replaced by $c_u$ in $o_u$.
\end{corollary}
\begin{proof}
The first two terms follow from the aperture comparison in
Section~\ref{sec:pre} and Lemma~\ref{density}, and the third from
\eqref{den:conclusion}. To compare densities at two nearby points of
the same level, we connect both points to a common coarser one and
apply \eqref{den:conclusion} with $A_*$ enlarged to $2A_*+2L+10$.

Fix $t\ge1$ with $L\sigma^t\le1/4$. For $i\ge t$ let $a$ index a
point at level $i-t$ nearest $p_u$. For each $q$ in the maximum
defining $o_u(L)$, we join $a$ to $q$ through the points nearest
$p_q$ at levels $i-t+1,\ldots,i-1$. This includes the path to
$u$ itself. All indices along both paths are active in the enlarged
sets. For successive indices $v,w$ with $v$ coarser, the distance
from $p_v$ to any point of $\supp\phi_w$, in units of the coarser
radius, is at most $1+L\sigma^t+(1+C_{\rm b})\sigma<2$. Thus
$\phi_v\ge c$ on $\supp\phi_w$ and
\[
 M_w|\eta_v-\eta_w|^2
 \lesssim M_{vw}|\lambda_v-\lambda_w|^2\le D_v.
\]
The same comparison holds for $c_v,c_w$. Choosing a maximizer for
each $u$, we apply Cauchy--Schwarz along both paths and use
$M_u\lesssim M_w$. Each $v$ occurs only $O_{L,\sigma}(1)$ times,
since there are at most $t$ possible finer levels and all associated
$p_u$ lie within a fixed multiple of the radius at $v$. This proves
the estimate for $i\ge t$. The first $t$ levels contribute
$O_{L,\sigma}(\mu(S))$ by boundedness.
\end{proof}

\section{From square approximation to the transform}\label{sec:fwd}

Throughout this section we assume \eqref{S}, with $s=k+2$ and
$0\le k\le 2n-1$. Of the two conclusions of Proposition~\ref{prop:direct},
\eqref{H} follows from a geometric observation. For \eqref{R} we use
the $T1$ theorem. The main point is to choose the annular cutoffs so
that the linear term vanishes in the expansion about a vertical plane.
The two parts of $K_s$ require different moment conditions.

\subsection{Separation from products of higher horizontal dimension}

In each product model in \eqref{H}, the horizontal factor has
dimension strictly greater than $k$. As in
\cite[Lemma~3.13]{HJ}, this gives a quantitative separation.
For each $d\in\{k+1,k+2\}$ with nonempty comparison class there
exist $\varepsilon,c>0$ such that
\begin{equation}\label{fwd:separation}
 \mathfrak a_d(x,r)<\varepsilon\quad\Longrightarrow\quad
 \beta_\mu(x,r)\ge c
 \qquad (x\in E,\ 0<r<\diam E).
\end{equation}
If this were false, translation and dilation would give a sequence of
measures $\mu_l$ with $0\in\supp\mu_l$, uniform regularity at radii
less than one, $\mathfrak a_{d,\mu_l}(0,1)\to0$ and
$\beta_{\mu_l}(0,1)\to0$. After passing to a subsequence we may assume
that $\mu_l$ converges locally weakly to $\nu$ with $0\in\supp\nu$.
Each minimizing plane passes within distance one of the origin,
since its horizontal projection contains the horizontal barycenter
of $\mu_l$ on $B(0,1)$. We may thus assume that these planes converge
to a vertical $k$-plane $P$. Integrating their squared distance
functions against nonnegative cutoffs in $B(0,1)$ and passing to the
limit gives $\supp\nu\cap B(0,1)\subset P$.

The approximating products converge to $\nu$ inside $B(0,3)$ by the
Lipschitz discrepancy and the local mass bounds. Along a further
subsequence their isotropic directions $U_l$ converge to a $d$-plane
$U$. Write the horizontal projections of their supports as $a_l+U_l$
with $a_l\perp U_l$. Since $0\in\supp\nu$, these projections meet
every neighborhood of zero for all sufficiently large $l$, so
$a_l\to0$.
For $v_l\in U_l$ the product is invariant under
\[
 (z,t)\longmapsto (z+v_l,t+\tfrac12\omega(a_l,v_l)),
\]
by isotropy and the group law. Given a small $v\in U$, take $v_l\in U_l$ with $v_l\to v$.
Testing this invariance on functions supported in $B(0,1/2)$ and
passing to the limit shows that $\nu$ is locally invariant under
$(z,t)\mapsto(z+v,t)$. Hence $P$ contains $(v,0)$ for all small
$v\in U$, contrary to $d>k$. Integrating \eqref{fwd:separation} and
using \eqref{S} proves \eqref{H}.

\subsection{Local tests and comparison with plane measures}

For the annular decompositions we use the radii $r_i=2^{-i}$,
regardless of the ratio in the dyadic lattice. Fix
$\phi\in C_c^\infty((1/2,2))$ with $\sum_{i\in\mathbb Z}\phi(2^iu)=1$
for $u>0$. In each decomposition $f_i$ will denote the $i$th annular
operator applied to the constant function one. Both parts of the
kernel must satisfy the local estimate
\begin{equation}\label{fwd:local}
 \int_B\left|\sum_{i\in I}f_i\right|\, d\mu\lesssim\mu(B),
 \qquad B=B(x_*,R),\quad x_*\in E,
\end{equation}
for every finite interval $I\subset\mathbb Z$ such that $r_i\le R$
for $i\in I$. If $E$ is bounded, only a bounded number of scales
$r_i>2\diam E$ can contribute, since the kernels vanish unless
$d(p,q)\asymp r_i$. The upper growth bound controls the absolute
integral of each annular kernel uniformly in $i$. We may therefore
assume $R\le2\diam E$, so $\mu(B)\asymp R^s$, and discard the
scales $r_i\ge\diam E/(10L)$ for any fixed $L$.

For a sufficiently large fixed $L$ put
\[
 a_i(x)=\alpha_L(x,r_i)+\beta_\mu(x,Lr_i),\qquad x\in E.
\]
By \eqref{S}, Lemma~\ref{density} and the ball comparisons of
Section~\ref{sec:pre}, for each fixed $C$ we have
\begin{equation}\label{a-sum}
 \sum_{i:r_i\le R}\int_{B(x_*,CR)}a_i(x)^2\,d\mu(x)\lesssim_{C,L} R^s.
\end{equation}
The sum here and those below may omit the discarded scales.

We will need to use the same plane for both terms of $a_i(x)$.
For $Lr_i<\diam E$ let $P_{x,i}$ minimize the $\beta$ integral at
$(x,Lr_i)$. There is a density $c_{x,i}\asymp1$ such that
\begin{equation}\label{mod}
 \left|\int g\,d(\mu-c_{x,i}m_{P_{x,i}})\right|
 \lesssim_L a_i(x) r_i^{s+1}\Lip(g),\qquad
 \supp g\subset B(x,Lr_i/2).
\end{equation}
Indeed, suppose first that $a_i(x)$ is small. Testing with tent
functions shows that a nearly minimizing model for $\alpha_L(x,r_i)$
meets $B(x,r_i/4)$ and has density comparable to one. If the
discrepancy vanishes, compactness gives an exact model on the test
ball. To compare its plane with $P_{x,i}$, multiply the distance
to $P_{x,i}$ by a smooth cutoff equal to one on $B(x,2r_i)$ and
supported in $B(x,3r_i)$. The resulting function has Lipschitz
constant $O_L(1)$ since $P_{x,i}$ passes within $Lr_i$ of $x$.
Cauchy--Schwarz bounds its integral against $\mu$ by
$O_L(a_i(x)r_i^{s+1})$. The discrepancy estimate gives the same
bound for the integral of the distance over the model plane inside
$B(x,2r_i)$.

This part of the plane contains a horizontal disk of radius comparable
to $r_i$ with central sections of length $\gtrsim r_i^2$. The
orthogonal residual relative to $P_{x,i}$, restricted to the model
plane, is affine in the horizontal coordinates. Equivalence of norms
on affine maps therefore
bounds both the angle between the two planes and their horizontal
offset in units of $r_i$ by $O_L(a_i(x))$. For $k=0$ only the offset
occurs. As in the proof of Lemma~\ref{density}, we can now carry the
model plane to $P_{x,i}$ by a map $p\mapsto p(h(z_p),0)$ with $h$
normal to the first plane. The displacement on the relevant region
is $O_L(a_i(x)r_i)$ and the Jacobian differs from one by
$O_L(a_i(x)^2)$. This proves \eqref{mod} with the density of the
model. For $a_i(x)$ bounded away from zero, the size bound suffices
with $c_{x,i}=1$. To make the choice measurable in the small-error
case, we may take the ratio of the integrals of a fixed tent at
$(x,r_i)$ against $\mu$ and $m_{P_{x,i}}$. By \eqref{mod}, this
changes the density by at most $O_L(a_i(x))$.

We record also how the fits vary with the center and scale. Suppose
$|i-j|\le1$, $d(x,y)\le C r_i$, and $L$ is sufficiently large in
terms of $C$. The angle between $P_{x,i}$ and $P_{y,j}$, the
difference of the densities, and the difference of the affine normal
residuals on $B(x,C r_i)$ divided by $r_i$ are all bounded by
$C_L(a_i(x)+a_j(y))$. For the two geometric quantities this follows
from Lemma~\ref{cov} on a common ball when $k\ge1$. When $k=0$,
Cauchy--Schwarz compares each horizontal mean with the mean on that
ball. For the density estimate we apply \eqref{mod} to the same tent
for both fits and transport one plane to the other as above. If the
sum of the errors exceeds a fixed small threshold, the uniform
bounds suffice. All the support radii of our rescaled cutoffs can be
fixed before we choose $L$.

\subsection{The antisymmetric part}

Horizontal oddness forces the integral of each annular kernel over a
vertical plane to vanish at points of the plane. To control interactions
between distant scales we also need its first horizontal derivatives
to vanish there. This motivates the choice
\[
 \psi(u)=2\phi(u)-\phi(2u),\qquad
 K_i(z,t)=\psi(\rho(z,t)/r_i)\frac{z|z|^2}{\rho(z,t)^{s+3}},
 \qquad f_i(p)=\int K_i(q^{-1}p)\, d\mu(q).
\]
Then \(\sum_i\psi(2^i u)=1\) for \(u>0\), and the change of variable
\(v=2u\) gives
\begin{equation}\label{odd:moment}
 \int_0^\infty\psi(u)\,\frac{\, d u}{u^2}=0.
\end{equation}
When $k\ge1$ we prove the stronger estimate
\begin{equation}\label{odd:local}
 \int_B\left|\sum_{i\in I}f_i\right|^2\, d\mu\lesssim R^s.
\end{equation}
When $k=0$ the cubic numerator alone gives \eqref{fwd:local}.
Indeed, at level $i$ we cover $B\cap E$ by balls $D$ of radius
$r_i$ centered on a maximal $r_i$-separated net. In each $D$
there is an $x_D\in D\cap E$ with
$a_i(x_D)^2\le 2\mu(D)^{-1}\int_D a_i^2\, d\mu$.
Write $P_{x_D,i}=\{z_D\}\times\R$. On the support of $K_i$ we have
$|K_i(q^{-1}p)|\lesssim r_i^{-s-2}|z_p-z_q|^2$, so that
\[
 \int_D |f_i|\, d\mu
 \lesssim r_i^{-s-2}\iint_{(4D)^2}|z_p-z_q|^2\, d\mu(p)\, d\mu(q)
 \lesssim r_i^{-2}\int_{4D}|z_p-z_D|^2\, d\mu(p)
 \lesssim r_i^s a_i(x_D)^2 .
\]
Summing first over the balls, which have bounded overlap, and then
over $i$ gives \eqref{fwd:local} by \eqref{a-sum}. For the rest of
this subsection we assume $k\ge1$.

\paragraph{Cancellation on a plane.}
For an affine vertical plane \(P=(z_0+V)\times\R\), let
\[
 F_{P,i}(p)=\int K_i(q^{-1}p)\, d m_P(q).
\]
Integration in the central variable of \(q\) removes the central
translation in \(q^{-1}p\). Thus \(F_{P,i}(p)=G_{V,i}(b)\), where
\[
 b=\operatorname{proj}_{V^\perp}(z_p-z_0),\qquad
 G_{V,i}(b)=\int_{V\times\R} K_i(b+z,t)\, d z\, d t .
\]
Horizontal oddness gives \(G_{V,i}(0)=0\). To see why the choice of
\(\psi\) gives \(DG_{V,i}(0)=0\) as well, observe that
differentiating the kernel in a horizontal Euclidean direction
yields two terms of the form
\[
 A(z,t)\psi(\rho/r_i)+D(z,t)(\rho/r_i)\psi'(\rho/r_i),
\]
where \(A,D\) are homogeneous of degree \(-s-1\).
Polar integration on \(V\times\R\), of homogeneous dimension \(s\),
leaves the radial factors in \eqref{odd:moment} and
\(\int_0^\infty\psi'(u)\, d u/u=\int_0^\infty\psi(u)\, d u/u^2\),
both zero. Differentiating twice and rescaling give
\(\|D^2G_{V,i}\|_\infty\lesssim r_i^{-2}\), uniformly in \(V\).
Consequently
\begin{equation}\label{odd:plane}
 |F_{P,i}(p)-F_{P,i}(p')|
 \lesssim \frac{d(p,p')}{r_i}
       \frac{d(p,P)+d(p',P)}{r_i}.
\end{equation}

The distance of the center to its own fitted plane enters the
pointwise estimate for \(f_i\). We include it in the coefficients
\[
 b_i(p)=a_i(p)+r_i^{-1}d(p,P_{p,i}),\qquad
 B_i=\left(\int_{B(x_*,C_1R)} b_i^2\, d\mu\right)^{1/2},
\]
where \(C_1\) is a sufficiently large fixed constant. The planes
can be chosen measurably by taking a Borel orthonormal eigenbasis
for the horizontal covariance matrix. The additional term preserves
the square estimate
\begin{equation}\label{odd:b}
 \sum_{i\in I} B_i^2\lesssim R^s .
\end{equation}
Indeed, at level \(i\) we cover \(B(x_*,C_1R)\cap E\) by balls \(D\)
of radius \(r_i\) centered on a separated net in \(E\). As before,
we take \(x_D\in E\cap D\) with
\(a_i(x_D)^2\le 2\mu(D)^{-1}\int_D a_i^2\, d\mu\).
The comparison of nearby fits gives on \(E\cap D\)
\[
 d(p,P_{p,i})\le d(p,P_{x_D,i})
       +C r_i\big(a_i(p)+a_i(x_D)\big).
\]
By minimality of \(P_{x_D,i}\), the integral over \(D\) of the
square of the first term is at most \(C r_i^{s+2}a_i(x_D)^2\).
After division by \(r_i^2\), bounded overlap and \eqref{a-sum} on
an enlarged ball give \eqref{odd:b}.

For \(p,p'\in E\) and \(d(p,p')\le C_2 r_i\), where \(C_2\) is a
fixed geometric constant small compared with \(L\), we claim
\begin{equation}\label{odd:osc}
 |f_i(p)|\lesssim b_i(p),\qquad
 |f_i(p)-f_i(p')|\lesssim
      \frac{d(p,p')}{r_i}\big(b_i(p)+b_i(p')\big).
\end{equation}
The first bound follows from \eqref{mod} at \(p\), since the kernel
has Lipschitz constant \(O(r_i^{-s-1})\) in \(q\) and
\(|G_{V,i}(b)|\lesssim |b|/r_i\) by the first derivative bound.
For the second bound we compare both integrals with integrals
against the same measure \(c_{p,i}m_{P_{p,i}}\). As a function
of \(q\), the kernel difference has Lipschitz constant
\(O(r_i^{-s-2}d(p,p'))\) and is supported in \(B(p,Lr_i/2)\).
This follows by translating \(p\) to zero, dilating to unit scale
and using bounded mixed derivatives of the smooth annular kernel
in exponential coordinates. On fixed bounded sets the Euclidean
coordinate differences are bounded by a constant times the group
distance. Thus \eqref{mod} controls the error of this comparison, while
\eqref{odd:plane} controls the difference on the model plane. In
the latter estimate the comparison of nearby fits bounds
\(d(p',P_{p,i})\) by
\(d(p',P_{p',i})+C r_i(a_i(p)+a_i(p'))\).

\paragraph{Averages of the finer term.}
For the finer term we exploit the cancellation of the kernel
against a cutoff at a larger scale. Fix \(j\ge h\) and \(x\in E\).
Let \(g\) be smooth, supported in \(B(x,C_3r_h)\), and suppose
that its rescaling
\(u\mapsto g(x\delta_{r_h}u)\) has bounded Euclidean \(C^2\) norm.
All constants here are fixed before choosing \(L\).
For \(D=B(x,C_4 r_h)\) with \(C_4\) sufficiently large we have
\begin{equation}\label{odd:fine}
 \left|\int g f_j\, d\mu\right|
 \lesssim\frac{r_j}{r_h}
       \left(r_h^s a_h(x)+\int_D\sum_{\ell=h}^j b_\ell(p)\, d\mu(p)\right).
\end{equation}
By antisymmetry, \(K_j(u^{-1})=-K_j(u)\), so
\[
 2\int g f_j\, d\mu
 =\iint [g(p)-g(q)]K_j(q^{-1}p)\, d\mu(q)\, d\mu(p).
\]
The factor \(g(p)-g(q)\) gives a gain of \(r_j/r_h\), which we
retain through two changes of measure. The outer variable \(p\)
lies in \(D\). For fixed \(p\) the inner integrand is supported in
\(B(p,C r_j)\) and has Lipschitz constant at most
\(C(r_j/r_h)r_j^{-s-1}\) in \(q\). By \eqref{mod}, replacing the inner
measure by \(c_{p,j}m_{P_{p,j}}\) introduces an error bounded by
\(C(r_j/r_h)a_j(p)\). We next translate this plane parallel to
itself so that it passes through \(p\). The additional error is
at most \(C(r_j/r_h)d(p,P_{p,j})/r_j\). Indeed, in coordinates
centered at \(p\), the two integrals differ by a horizontal Euclidean
translation of length \(d(p,P_{p,j})\) with the central variable
held fixed. After rescaling by \(r_j\), the integrand and its first
Euclidean derivatives have size \(O(r_j^{-s}r_j/r_h)\) on a fixed
compact set. For translations longer than \(r_j\), the size bound
on each integral suffices.

For a linear horizontal \(k\)-plane \(V\) put
\[
 A_V(p)=\int_{V\times\R}[g(p)-g(pu)]K_j(u^{-1})\, d m_{V\times\R}(u).
\]
The preceding replacements give \(c_{p,j} A_{V_{p,j}}(p)\), with
\(V_{p,j}\) the direction of the horizontal part of \(P_{p,j}\).
The same rescaled derivative estimate gives
\[
 |A_V(p)|\lesssim r_j/r_h,\qquad
 |A_V(p)-A_{V'}(p)|\lesssim(r_j/r_h)
       \|\operatorname{proj}_V-\operatorname{proj}_{V'}\|.
\]
For the second inequality we rotate \(V\) onto \(V'\), leaving the
central variable fixed. Rotations in the principal two-planes give
an orthogonal map whose distance to the identity is at most a constant
times \(\|\operatorname{proj}_V-\operatorname{proj}_{V'}\|\).
We can therefore replace \(c_{p,j} A_{V_{p,j}}(p)\) by
\(c_{x,h}A_{V_{x,h}}(p)\). Telescoping the directions and densities
from \(j\) down to \(h\) at \(p\) and then comparing the fits at
\(p\) and \(x\) at level \(h\) bounds the error by
\[
 C(r_j/r_h)\left(a_h(x)+\sum_{\ell=h}^j a_\ell(p)\right).
\]

Now the plane and the density are independent of \(p\). To change
the outer measure we use the facts that \(A_V\) is supported in
\(D\) and that \(\Lip(A_V)\lesssim (r_j/r_h)/r_h\). To check the
latter estimate, work in coordinates at scale \(r_h\). For
\(\rho(u)\lesssim r_j\), the group law shows that right multiplication
by the rescaled \(u\) differs from the identity by \(O(r_j/r_h)\) in
\(C^1\) on the relevant compact set. The \(C^2\) bound on the rescaled
\(g\) gives the same \(C^1\) estimate for \(g(p)-g(pu)\) as a
function of \(p\). Hence \eqref{mod} allows us to replace \(\mu\)
in the outer integral by \(c_{x,h}m_{P_{x,h}}\) with error
\(O((r_j/r_h)r_h^s a_h(x))\).
The resulting integral is zero, since \(P_{x,h}\) is a left coset of
\(V_{x,h}\times\R\) and its measure is invariant under right translations
by elements of that subgroup. This proves \eqref{odd:fine}.

\paragraph{Summation.}
Let \(0\le\chi\le1\) be a smooth cutoff equal to one on \(B\),
supported in \(B(x_*,2R)\), with bounded \(C^2\) norm at scale \(R\).
For \(i<j\) we choose \(h=\lfloor(i+j)/2\rfloor\) to balance the
gain \(r_h/r_i\) from \eqref{odd:osc} with the gain \(r_j/r_h\) from
\eqref{odd:fine}. We write \(\chi=\sum_Q g_Q\) on \(E\) using a
smooth partition at radius \(r_h\). For this, take bumps centered on
a maximal \(r_h\)-separated net, equal to one on the balls of radius
\(3r_h/2\) and supported in the balls of radius \(2r_h\). If \(S\)
is their sum, multiplying each bump by \(\chi\) and a smooth function
of \(S\) equal to \(1/S\) for \(S\ge1\) gives the desired functions
\(g_Q\). Bounded overlap and the group law give the uniform \(C^2\)
bounds after rescaling required in \eqref{odd:fine}.

In the net ball corresponding to \(Q\), choose \(x_Q\) with
\(a_h(x_Q)^2\) at most twice its average there. The balls
\(D_Q=B(x_Q,C_4r_h)\) still have bounded overlap. Increasing \(C_4\)
if needed allows us to apply \eqref{odd:fine} at \(x_Q\), and
\(\sum_Q r_h^s a_h(x_Q)^2\lesssim B_h^2\) for the terms meeting
the cutoff.

Write \(v_Q=\mu(D_Q)^{-1}\int_{D_Q} f_i\, d\mu\).
By \eqref{odd:osc} and bounded overlap,
\[
 \sum_Q\int_{D_Q}|f_i-v_Q|^2\, d\mu
     \lesssim (r_h/r_i)^2 B_i^2,\qquad
 \sum_Q r_h^s |v_Q|^2\lesssim B_i^2 .
\]
In the integral of \(g_Q f_i\cdot f_j\), we write \(f_i=(f_i-v_Q)+v_Q\).
The first term is controlled by Cauchy--Schwarz and the preceding
oscillation estimate. For the constant term we apply \eqref{odd:fine}
to \(g_Q\), followed by Cauchy--Schwarz in \(Q\). Summing gives
\[
 \left|\int\chi f_i\cdot f_j\, d\mu\right|
 \lesssim \frac{r_h}{r_i} B_i B_j
          +\frac{r_j}{r_h} B_i\sum_{\ell=h}^j B_\ell .
\]
For \(j-i=d\) the sum of these bounds over \(i\) is at most
\(C(1+d)2^{-d/2}\sum_{i\in I}B_i^2\). The diagonal is bounded by
\eqref{odd:osc}. Summing in \(d\) and applying \eqref{odd:b} proves
\eqref{odd:local}, hence \eqref{fwd:local} by Cauchy--Schwarz.

\subsection{The part invariant under inversion}

For the symmetric part we localize a primitive in the central
variable and then differentiate. The same argument works for every
$k$, including $k=0$. With $T=\partial_t$, we use the signed partition
\[
 \widetilde\xi(u)=2\phi(2u)-\phi(u),\qquad
 \sum_j\widetilde\xi(2^ju)=1,\qquad \int_0^\infty\widetilde\xi(u)\,du=0 .
\]
Put
\[
 M(z,t)=\frac{Jz}{2(1-s)}\rho(z,t)^{1-s},\quad
 M_j=M\,\widetilde\xi(\rho/r_j),\quad
 F_j(p)=\int M_j(q^{-1}p)\,d\mu(q),\quad f_j=TF_j.
\]
Since $TM=4tJz/\rho^{s+3}$, the $TM_j$ sum to the symmetric part
of the kernel away from the origin, and each $TM_j$ is invariant
under inversion. In particular $f_j$ now denotes the contribution
of this part alone. Differentiating the cutoff along with the
primitive will allow us to use cancellation in the central variable.

For a vertical plane $P=(z_0+V)\times\R$, let $F_{P,j}$ denote
the integral defining $F_j$ with $m_P$ in place of $\mu$. This
function is independent of $t_p$ and vanishes on $P$ by horizontal
oddness. Its first normal derivatives vanish there as well. Indeed,
as in the calculation leading to \eqref{odd:moment}, differentiating
$M_j$ in a horizontal direction gives homogeneous factors of degree
$1-s$ multiplied by $\widetilde\xi(u)$ or $u\widetilde\xi'(u)$,
where $u=\rho/r_j$. The radial integrals are now multiples of
$\int\widetilde\xi(u)\,du$ and $\int u\widetilde\xi'(u)\,du$,
both zero. When $V=\{0\}$, the substitution $u=2\sqrt{|t|}/r_j$
gives the same conclusion. Scaling bounds the second horizontal
derivatives uniformly, so
\begin{equation}\label{prim}
 TF_{P,j}=0,\qquad |F_{P,j}(p)|\lesssim d(p,P)^2.
\end{equation}

Write $\|g\|_{l,x,r}$ for the Euclidean $C^l$ norm of
$u\mapsto g(x\delta_r u)$ on a fixed ball of radius $C_5$ about zero,
where $C_5$ is large enough for the cutoffs and supports below.
For $x\in E$, $r=r_j$, $P=P_{x,j}$ and $c=c_{x,j}$,
\begin{equation}\label{primalpha}
 r^{-2}\|F_j-cF_{P,j}\|_{l,x,r}+\|f_j\|_{l,x,r}
       \lesssim_l a_j(x).
\end{equation}
In rescaled input coordinates each derivative of the kernel is
smooth and supported in a fixed compact set. As $M_j$ has size
$O(r^{2-s})$, \eqref{mod} gives the first bound. Differentiating
in time costs $r^{-2}$, and $TF_{P,j}=0$ gives the second.

We will apply the following almost orthogonality estimate to the
part of $f_j$ left after subtracting the plane approximation.

\begin{lemma}\label{fwd:bessel}
Let $D$ range over a family of balls centered on $E$, with
geometrically decreasing radii $r_D<\diam E$ and uniformly bounded
overlap of any fixed dilates at each level. Suppose $b_D$ is supported
in $C D$, has integral zero against $\mu$, and satisfies
\[
 \|b_D\|_\infty+r_D\Lip(b_D)\le r_D^{-s/2}.
\]
Then for every finitely supported scalar sequence $(u_D)$,
\[
 \left\|\sum_D u_D b_D\right\|_{L^2(\mu)}^2
 \lesssim \sum_D |u_D|^2.
\]
The constant depends on the fixed dilation, the overlap bounds,
the ratio of radii and the regularity constants.
\end{lemma}
\begin{proof}
For $r_{D'}=\lambda r_D\le r_D$, the cancellation of $b_{D'}$
allows us to subtract from $b_D$ its value at the center of $D'$.
The Lipschitz bound then gives
\[
 |\langle b_D,b_{D'}\rangle|
 \lesssim \lambda^{1+s/2}\ind_{\{C D\cap C D'\ne\varnothing\}} .
\]
For a fixed pair of levels, each $C D'$ meets only boundedly many
$C D$, whereas each $C D$ meets at most $O(\lambda^{-s})$ balls
$C D'$ by the mass bounds. Schur's test gives an operator norm of
$O(\lambda)$ for this block of the Gram matrix. These bounds are
summable over the differences of the levels.
\end{proof}

At each level $j\in I$ let $D$ run over the balls of radius $r_j$
centered on a maximal $r_j$-separated net. As in the antisymmetric
case, we choose a smooth nonnegative partition $\{\theta_D\}$ with
$\supp\theta_D\subset 2D$ and uniformly bounded rescaled derivatives
of every fixed order. We require the sum to equal one on a
neighborhood of $E$, so its central derivative vanishes on $E$.
For the integral over $B$, we need only retain the balls with
$2D\cap B\ne\varnothing$. Choosing $x_D\in D\cap E$ with
$a_D^2:=a_j(x_D)^2\le 2\mu(D)^{-1}\int_D a_j^2\, d\mu$ and using
\eqref{a-sum} gives
\begin{equation}\label{fwd:patchsum}
 \sum_D r_j^s a_D^2\lesssim R^s ,
\end{equation}
where $j$ in a sum over $D$ is the level of that ball.
Put $P_D=P_{x_D,j}$ and $c_D=c_{x_D,j}$. On $B\cap E$ we have the
exact decomposition
\begin{align*}
 \sum_{j\in I}f_j
 &=\sum_D T(\theta_D F_j)
   =\sum_D H_D+\sum_D c_D(T\theta_D)F_{P_D,j},\\
 H_D&=T\big[\theta_D(F_j-c_DF_{P_D,j})\big].
\end{align*}
The first equality uses $\sum_D T\theta_D=0$ at each level, and the
second uses \eqref{prim}. The last sum has $L^1(\mu)$ norm bounded by
\[
 C\sum_D r_j^{-2}\int_{2D}d(p,P_D)^2\, d\mu(p)
 \lesssim \sum_D r_j^s a_D^2\lesssim R^s .
\]
For the first sum, \eqref{primalpha} gives
$\|H_D\|_\infty+r_j\Lip(H_D)\lesssim a_D$.
The advantage of differentiating the entire localized primitive
is that $\int H_D\, d m_{P_D}=0$ by integration in the central variable.
This yields a second factor of $a_D$ when we use \eqref{mod} to
compute the mean against $\mu$,
\[
 e_D:=\int H_D\, d\mu,\qquad |e_D|
  \lesssim r_j^s a_D^2 .
\]
To remove this mean, let $\zeta_D$ be a nonnegative smooth cutoff
supported in $2D$, equal to one on $D$ before normalization, and
normalized so that $\int\zeta_D\, d\mu=1$. Then
$\|\zeta_D\|_\infty+r_j\Lip(\zeta_D)\lesssim r_j^{-s}$ and
\eqref{fwd:patchsum} bounds the $L^1(\mu)$ norm of
$\sum_D e_D\zeta_D$ by $O(R^s)$. Since $a_D\lesssim1$, Lemma~\ref{fwd:bessel} applied
componentwise to $(H_D-e_D\zeta_D)/(C r_j^{s/2}a_D)$, omitting the
zero terms, gives
\[
 \left\|\sum_D(H_D-e_D\zeta_D)\right\|_{L^2(\mu)}^2
 \lesssim\sum_D r_j^s a_D^2\lesssim R^s .
\]
Cauchy--Schwarz on $B$ now gives \eqref{fwd:local} for the symmetric
part.

\subsection{The metric \texorpdfstring{$T1$}{T1} theorem and annular truncations}

Let $S_I$ be a scalar component of either finite sum of annular
operators. Bounded overlap of the annuli and the uniform derivative
bounds for the rescaled kernels give the standard size and Lipschitz
estimates for the kernel $K_I$ of $S_I$, independently of $I$. Since $S_I^*=\pm S_I$,
the two tests below reduce to the same estimate. For each ball
$B=B(x_*,R)$ centered on $E$ we have
\begin{equation}\label{fwd:weaktest}
 \int_B \big(|S_I\ind_{2B}|+|S_I^*\ind_{2B}|\big)\, d\mu
 \lesssim \mu(B).
\end{equation}
Indeed, when $p\in B$ and $r_i\le R/4$ the annular kernel at $p$
is supported in $2B$ as a function of the input, so \eqref{fwd:local}
applies. The kernels for $r_i>16R$ vanish on $B\times 2B$.
Only boundedly many scales remain, each controlled by the size bound.

Suppose first that $E$ is unbounded. We verify the hypotheses of
the $T1$ theorem on spaces of homogeneous type
\cite[Theorem~1.18]{DH}. The kernel regularity gives, for $p\in B$,
\[
 |S_I\ind_{E\setminus 2B}(p)-S_I\ind_{E\setminus 2B}(x_*)|
 \lesssim \sum_{l\ge1}
 \frac{R\mu(B(x_*,2^{l+1}R))}{(2^lR)^{s+1}}\lesssim1 .
\]
This and \eqref{fwd:weaktest} give uniform BMO bounds for $S_I1$
and $S_I^*1$. If $u$ is supported in $B$, $\|u\|_\infty\le1$ and
$|u(p)-u(q)|\le(d(p,q)/R)^\delta$ with $0<\delta<1$, then
\[
 |S_Iu(p)-u(p)S_I\ind_{2B}(p)|
 \lesssim R^{-\delta}\int_{2B}d(p,q)^{\delta-s}\, d\mu(q)
 \lesssim_\delta1\qquad(p\in B).
\]
Pairing with another normalized bump on $B$ and using
\eqref{fwd:weaktest} gives weak boundedness. For the normalized
quasimetric $d^s$, ball volumes are comparable to the radius and
the regularity exponents are divided by $s$. Each finite sum is bounded a priori by
Schur's test. The quantitative $T1$ theorem makes this bound
independent of $I$.

If $D_0=\diam E<\infty$, we embed $E$ in an unbounded regular space
by taking copies of $E$ indexed by a maximal $D_0$-separated net on
a vertical $k$-plane. We keep the original distance within each copy
and set the distance between points in distinct copies equal to ten
times the distance between their indices. The sum of the copy
measures is $s$-regular. Indeed, for $R>20D_0$ a ball of radius $R$
meets a number of copies comparable to $(R/D_0)^s$, by separation,
covering and the volume formula on the plane. For smaller radii the
claim follows from ADR condition and $\mu(E)\asymp D_0^s$.

The kernel acting separately on each copy and vanishing between
copies satisfies the same standard estimates up to constants, since
distinct copies are separated by at least ten diameters. A ball
meeting several copies contains each of them in full, so
\eqref{fwd:weaktest} follows by summing the tests on the individual
copies. For a ball meeting a single copy only the restriction of
the input to that copy contributes. The unbounded case therefore
applies and gives the desired bound on restriction to $E$.

Finally, given $0<\varepsilon<M$, we sum over the indices with
$\varepsilon\le r_i\le M$. Away from the two endpoint annuli the
partition identities give precisely the sharply truncated kernel.
For the symmetric part this follows by differentiating the locally
finite partition of the primitive. The difference is supported
where $d(p,q)\asymp\varepsilon$ or $d(p,q)\asymp M$, with pointwise
bound $C d(p,q)^{-s}$. Upper growth and Schur's test give uniform
bounds for the two errors, including the case of comparable endpoints.
Combining the components proves \eqref{R} and completes the proof of
Proposition~\ref{prop:direct}.\qed
\section{Antisymmetric tests and flat subballs}\label{sec:seed}

\subsection{The pairing with the constant function}

The antisymmetric part of the Riesz kernel factors as
\[
 \mathcal K(p,q)=\tfrac12\big(K_s(q^{-1}p)-K_s(p^{-1}q)\big)
      =(z_p-z_q)J(p,q),\qquad
 J(p,q)=\frac{|z_p-z_q|^2}{d(p,q)^{s+3}} .
\]
The factor $J(p,q)$ is symmetric and nonnegative. This factorization
will give both a quadratic form for testing the transform and a sign
condition at points of contact with a vertical half-space. Since the
truncation annuli are symmetric in $p,q$, the truncated operator with kernel
$\mathcal K$ is half the difference of the truncated Riesz transform
and its componentwise adjoint at the same radii. In this section we
need only the uniform $L^2$ bound for the annular truncations of
$\mathcal K$. Condition \eqref{H} enters when we rule out product
tangents in the proof of Proposition~\ref{prop:seed}.

For $d(p,p')\le d(p,q)/2$, smoothness and homogeneity give
\[
 |\mathcal K(p,q)-\mathcal K(p',q)|+
 d(p,q)|J(p,q)-J(p',q)|\lesssim d(p,p')d(p,q)^{-s-1}.
\]
As the inner radius tends to zero and the outer radius to infinity,
the truncated operators converge in the weak operator topology to
an operator $T_\mu$. Indeed, for compactly supported Lipschitz
functions $f,g$, antisymmetry allows us to replace $f(q)g(p)$ in the
pairing by $\tfrac12(f(q)g(p)-f(p)g(q))$. The gain of one power of
$d(p,q)$ makes the integral absolutely convergent by the upper growth
bound. Density and uniform boundedness then give convergence for all
$f,g\in L^2(\mu)$.

To pair $T_\mu 1$ with a compactly supported Lipschitz function $g$
of zero $\mu$-mean, we first restrict the input to a large ball.
The resulting limit admits the following local approximation.
\begin{equation}\label{pair}
 \Lambda_\mu(g)=\lim_{U\to\infty}
      \langle T_\mu\ind_{B(0,U)},g\rangle,\qquad
 |\Lambda_\mu(g)-\langle T_\mu\ind_D,g\rangle|
        \lesssim (r/R)\|g\|_1 .
\end{equation}
Here $\supp g\subset B(a,r)$ and $D$ is any bounded Borel set
containing $B(a,R)$ with $R\ge 2r$. Since $\int g\,d\mu=0$, we may
subtract $\mathcal K(a,q)$ from the kernel in the integral over
$D^c$. The bound
$r\int_{B(a,R)^c}d(a,q)^{-s-1}\,d\mu(q)\lesssim r/R$ gives both
the existence of the limit and the estimate in \eqref{pair}.
For a vector-valued test we sum the pairings of corresponding
components.

\subsection{Energy-normalized tests for positive horizontal dimension}

Suppose $k\ge1$. The weight $J$ defines the energy
\[
 \E_D(f)=\tfrac12\iint_{D^2}|f(p)-f(q)|^2J(p,q)\,d\mu(p)d\mu(q),
 \qquad \E=\E_E .
\]
Although $J(p,q)$ vanishes when $z_p=z_q$, this energy controls
the oscillation on every ball $B=B(x,r)$ centered on $E$ with
$r<\diam E$. More precisely, writing $f_B=\mu(B)^{-1}\int_B f\,d\mu$,
we have
\begin{equation}\label{poin}
 \int_B |f-f_B|^2\,d\mu\lesssim r\E_B(f).
\end{equation}
The point is that a thin tube around a vertical fiber contains
only a small fraction of the mass of $B$. Indeed, for $p\in B\cap E$
and $0<\lambda<1$, every $w\in B$ with $|z_w-z_p|<\lambda r$ lies
within $\lambda r$ of a point on the fiber through $p$ in $B(p,3r)$.
The metric on this fiber is $2|t-u|^{1/2}$. Thus $O(\lambda^{-2})$
balls of radius $C\lambda r$ cover the tube in $B$, and its mass is
$O(\lambda^{s-2}r^s)$. Since $s>2$, we can fix $\lambda$ so small
that for any $p,q\in B\cap E$ the complement in $B$ of the two tubes
has mass $\gtrsim r^s$. At every point $w$ of this complement,
$J(p,w),J(q,w)\gtrsim r^{-s-1}$. Estimating $f(p)-f(q)$ through
$f(w)$ and averaging in $w$ gives
\[
 |f(p)-f(q)|^2\lesssim r\int_B
 \big(|f(p)-f(w)|^2J(p,w)+|f(q)-f(w)|^2J(q,w)\big)\,d\mu(w).
\]
Integration in $p,q$ and division by $2\mu(B)$ give \eqref{poin}.

For fixed $A>1$ set
\[
 \Theta_A(Q)=\mu(Q)^{-1/2}\sup_g|\Lambda_\mu(g)|,
\]
where the tests are scalar Lipschitz functions of zero mean supported
in $B(x_Q,A\ell(Q))$ with $\|g\|_2^2+\ell(Q)\E(g)\le1$.
In Section~\ref{sec:pos} we will need to test against the height
above a fitting plane. The normalization by $\E(g)$ allows us to do
so without a uniform bound on the Lipschitz constant of the
normalized height.

\begin{lemma}\label{theta}
For $k\ge1$ and every top $S$,
$\sum_{Q\subset S}\Theta_A(Q)^2\mu(Q)\lesssim_A\mu(S)$.
\end{lemma}
\begin{proof}
For each cube $Q$ in a finite subfamily of the descendants of $S$,
choose an admissible test $g_Q$. We first prove a Bessel inequality
uniform in this choice. For $\ell(P)=t\ell(Q)$, $t\le1$, write
$B_P=B(x_P,A\ell(P))$. If $A\ell(P)<\diam E$, the cancellation of
$g_P$, the bound $\|g_P\|_2\le1$ and \eqref{poin} give
\[
 |\langle g_Q,g_P\rangle|^2
 \le\int_{B_P}|g_Q-(g_Q)_{B_P}|^2\,d\mu
 \lesssim_A\ell(P)\E_{B_P}(g_Q).
\]
For fixed $Q$, bounded overlap of the balls $B_P$ at this level
and $\ell(Q)\E(g_Q)\le1$ bound the sum over $P$ by $C_A t$.
Conversely, for fixed $P$, at most $O_A(1)$ of the balls $B_Q$
at the prescribed level meet $B_P$. Cauchy--Schwarz in the sum
over $Q$ therefore yields
\[
 \sum_P\left|\sum_Q c_Q\langle g_Q,g_P\rangle\right|^2
 \lesssim_A t\sum_Q|c_Q|^2.
\]
The resulting bounds $O_A(\sqrt t)$ for the blocks of the Gram
matrix are summable in the difference of the two levels. This gives
$\sum_Q|\langle f,g_Q\rangle|^2\lesssim_A\|f\|_2^2$.
If $E$ is bounded, the finitely many levels with $A\ell(Q)\ge\diam E$
can be treated separately by bounded overlap and $\|g_Q\|_2\le1$.

Now take $D=B(x_S,C_A\ell(S))$, with $C_A$ large enough that
$B(x_Q,2A\ell(S))\subset D$ for every $Q\subset S$. Applying the
Bessel inequality to each component of $T_\mu\ind_D$ bounds the sum
of the squared pairings by $C_A\mu(S)$. In passing from these pairings
to $\Lambda_\mu(g_Q)$, the error in \eqref{pair} is bounded by
$C_A\sqrt{\mu(Q)}\,\ell(Q)/\ell(S)$. The squares of these errors
sum to $O_A(\mu(S))$ by geometric summation over the generations.
Since the tests can be chosen independently, taking the supremum
first over the tests and then over finite subfamilies proves the lemma.
\end{proof}

\subsection{Flat subballs in all dimensions}

We return to the full range $k\ge0$. Following the reflectionless
measure method of Jaye and Nazarov \cite{JN}, we pass to a tangent
on which the transform of the constant function is constant in the
weak sense. At a point of contact with a vertical half-space, the
normal component of the kernel has a fixed sign. This forces the
next tangent to lie in the bounding hyperplane. We can repeat the
argument inside successively smaller vertical subgroups unless the
support becomes invariant under all horizontal translations in the
subgroup. In that case the product classes of Hoffman and Jaye
\cite[Sections~2.8 and 3.2]{HJ} enter the proof.

\begin{proof}[Proof of Proposition~\ref{prop:seed}]
Write $B_r=B(0,r)$, $D_{a,r}(p)=\delta_{1/r}(a^{-1}p)$ and
$\nu_{a,r}=r^{-s}(D_{a,r})_\#\nu$. Homogeneity and \eqref{pair} give
\[
 \Lambda_{\nu_{a,r}}(g)=r^{-s}\Lambda_\nu(g\circ D_{a,r}).
\]
A measure with the above growth and truncation bounds is called
reflectionless for $\mathcal K$ if $\Lambda_\nu(g)=0$ for every
compactly supported Lipschitz $g$ of zero $\nu$-mean.

\paragraph{Compactness and the first tangent.}
Suppose that for some $\varepsilon>0$ the conclusion of
\eqref{seedcondition} fails for every uniform choice of
$c_\varepsilon$, with fixed ADR, operator and
\eqref{H} bounds. Translating and rescaling the balls for which
$c_\varepsilon=1/j$ fails gives measures $\mu_j$ with
$0\in\supp\mu_j$ and $\diam(\supp\mu_j)>1$. For $\mu_j$, no
subball of $B_1$ of radius $r\ge 1/j$ satisfies \eqref{seedcondition}.

The common upper growth bound gives a locally weakly convergent
subsequence, with limit $\mu_\infty$. Each point of $\supp\mu_\infty$
is a limit of points of $\supp\mu_j$, since every open ball about
it has positive $\mu_j$-mass for all large $j$. The uniform lower
bound gives the converse, so in particular $0\in\supp\mu_\infty$.
By slightly enlarging and shrinking balls about these points, we
obtain the ADR inequalities for $\mu_\infty$ with the original
constants for all radii less than one. The upper growth bound still
holds at every radius. The same argument applies to subsequent
limits on any range of radii for which the bounds hold eventually.

To pass the uniform truncation estimates to the limit, we replace
the cutoff of an annulus with fixed radii $0<a<b$ by the continuous average
\[
 \int_0^1 \ind_{\{a+u/N<d(p,q)<b-u/N\}}\,du ,
 \qquad 2/N<b-a .
\]
Averaging preserves the operator norm bound. For compactly
supported continuous inputs and tests, the integrals with this
cutoff converge by weak convergence of the product measures.
Dominated convergence as $N\to\infty$ recovers the sharp annular
cutoff, and the bound extends to $L^2$ by density.

We also need continuity of $\Lambda$. Suppose $\nu_j\to\nu$ locally
weakly under the same bounds, and $g_j\to g$ uniformly with
$\int g_j\,d\nu_j=0$, common compact support and uniformly bounded
Lipschitz constants. Then $\Lambda_{\nu_j}(g_j)\to\Lambda_\nu(g)$.
Indeed, \eqref{pair} allows us to restrict both variables to a large
ball whose boundary is $\nu$-null. On the square of this ball,
antisymmetrization replaces $g_j(p)$ by $(g_j(p)-g_j(q))/2$. The
contribution of $d(p,q)<h$ is therefore $O(h)$ uniformly in $j$.
Away from the diagonal we may pass to the limit with a continuous
cutoff. Letting $h$ tend to zero and then the radius of the ball
to infinity proves the claim. For a given test $g$ of zero
$\nu$-mean, the required approximants are
\[
 g_j=g-\frac{\int g\,d\nu_j}{\int\psi\,d\nu_j}\psi ,
 \qquad 0\le\psi\in\mathrm{Lip}_c,\qquad \int\psi\,d\nu>0 .
\]
In particular, every nonzero weak limit of reflectionless measures
with these bounds is reflectionless.

We obtain our first reflectionless measure by blowing up at a
Lebesgue point $a\in\supp\mu_\infty\cap B_{1/4}$ of
$f=T_{\mu_\infty}\ind_{B_1}$. Such points exist by local doubling.
Along a sequence $\lambda_j\downarrow0$ we have
$(\mu_\infty)_{a,\lambda_j}\to\nu$ locally weakly. This tangent
contains zero in its support and is $s$-ADR with the original
constant at every radius. For a test $g$ of zero $\nu$-mean,
let $g_j$ be the corrected tests above for $(\mu_\infty)_{a,\lambda_j}$,
all supported in a fixed $B_M$. Their pullbacks have zero
$\mu_\infty$-mean, so we can subtract $f(a)$ in the local pairing
over $B_1$. By \eqref{pair} and the scaling identity,
\[
 |\Lambda_{(\mu_\infty)_{a,\lambda_j}}(g_j)|
 \lesssim_M\|g_j\|_\infty
 \left(\lambda_j^{-s}\int_{B(a,M\lambda_j)}
        |f-f(a)|\,d\mu_\infty+\lambda_j\right)\longrightarrow0 .
\]
Continuity of the pairing shows that $\nu$ is reflectionless.
The same holds for every further tangent at any support point,
and each such tangent retains the global ADR bounds.

\paragraph{Contact with a vertical half-space.}
Let $\nu$ be globally regular and reflectionless, with
$0\in F=\supp\nu$. Suppose that $h(p)=e\cdot z_p\ge0$ on $F$
for some horizontal unit vector $e$. To compare the normal component
of the transform at two scales, we use the tent function
$\phi_r(p)=(1-d(0,p)/r)_+/\int(1-d(0,q)/r)_+\,d\nu(q)$.
Thus $\|\phi_r\|_\infty\lesssim r^{-s}$ and
$\Lip(\phi_r)\lesssim r^{-s-1}$. Write
\[
 A_U(r)=\frac12\iint_{B_U^2}
 (h(p)-h(q))J(p,q)(\phi_r(p)-\phi_r(q))\,d\nu(q)\,d\nu(p).
\]
For $U>2r$,
\[
 \left|A_U(r)+\int_{B_U\setminus B_{2r}}h(q)J(0,q)\,d\nu(q)\right|
 \lesssim 1 .
\]
Indeed, the integral over $B_{2r}^2$ is bounded in absolute value
by $C\Lip(\phi_r)r\nu(B_{2r})$. In the remaining integral we may
take $p\in B_r$ and $q\notin B_{2r}$ by symmetry. Replacing
$\mathcal K(p,q)$ by $\mathcal K(0,q)$ incurs an error of at most
$Cr\int_{B_{2r}^c}\rho(q)^{-s-1}\,d\nu(q)\lesssim1$.
The normal component of the latter kernel is $-h(q)J(0,q)$.

For $0<r<1$, reflectionlessness applied to the mean-zero test
$\phi_r-\phi_1$ gives $A_U(r)-A_U(1)\to0$ as $U\to\infty$.
The integrals over $B_U\setminus B_2$ cancel in the difference.
Since $h(q)J(0,q)\ge0$ on $F$, we obtain
\[
 \int_{B_2\setminus B_{2r}}h(q)J(0,q)\,d\nu(q)\lesssim1,
 \qquad
 \int_{B_2\setminus\{0\}}h(q)J(0,q)\,d\nu(q)<\infty .
\]
If $h(q)>\delta r$ for some $q\in F\cap B_r$, $0<\delta<1$, then
$|z_p|\ge h(p)>3\delta r/4$ on $F\cap B(q,\delta r/4)$.
By the lower mass bound on this ball, the annulus
$3\delta r/4\le\rho(p)\le2r$ contributes at least $c\delta^{s+3}$
to the last integral. For fixed $\delta$ this is impossible at
arbitrarily small radii by integrability. Thus
\[
 \lim_{r\downarrow0}r^{-1}\sup_{F\cap B_r}h=0.
\]
Consequently every tangent at zero is supported in $\{h=0\}$.

\paragraph{Descent inside a vertical subgroup.}
Suppose we have reached a tangent $\nu$ with
$0\in F=\supp\nu\subset V\times\R$ and $\dim V=l>k$.
The tangent vector to the horizontal flow in a direction $v\in V$
at $p$ is $X_v(p)=(v,\tfrac12\omega(z_p,v))$. Consider a Euclidean
ball in $(V\times\R)\setminus F$ touching $F$ at $p$. Suppose its
normal at $p$ has nonzero scalar product with some $X_v(p)$.
If $G$ denotes the squared Euclidean distance to the center of
this ball minus its squared radius, then $G\ge0$ on $F$, $G(p)=0$
and, uniformly on compact subsets of $V\times\R$,
\[
 G(p\,\delta_r(z,t))=r\,X_zG(p)+O(r^2).
\]
Every tangent at $p$ is therefore supported in the half-space
$X_zG(p)\ge0$ of $V\times\R$. Since the linear functional
$z\mapsto X_zG(p)$ is nonzero on $V$, the contact argument places
a further tangent at zero in $(V\cap\ker X_{(\cdot)}G(p))\times\R$.
We have reduced the horizontal dimension by one.

In the absence of such a contact, every horizontal flow in a
direction $v\in V$ preserves $F$. To see this, let $b(u)=b(0)(uv,0)$
with $b(0)\in F$ and set $D(u)=\dist_{\rm Eucl}(b(u),F)^2$.
At each $u$, choose a nearest point $p_u\in F$. If $b(u)\notin F$,
the exterior ball centered at $b(u)$ and tangent at $p_u$ gives
$(b(u)-p_u)\cdot X_v(p_u)=0$. The identity is immediate if
$b(u)\in F$. Using $p_u$ as a competitor at $u+h$ gives, for
almost every $u$,
\[
 D'(u)\le
 2(b(u)-p_u)\cdot(X_v(b(u))-X_v(p_u))\le C_vD(u).
\]
Since $D$ is locally Lipschitz and $D(0)=0$, Gronwall's inequality
gives $D(u)=0$ for $u\ge0$. Replacing $v$ by $-v$ gives the assertion
for $u<0$. If $V$ is nonisotropic, there exist $v,w\in V$ with
$\omega(v,w)\ne0$. The commutator
\[
 (av,0)(bw,0)(-av,0)(-bw,0)=(0,ab\,\omega(v,w))
\]
gives every central translation. This would imply $F=V\times\R$,
whose Hausdorff dimension $l+2$ exceeds $s$.

\paragraph{The isotropic obstruction.}
It remains to consider an isotropic $V$ for which all horizontal
flows preserve $F$. These flows act by ordinary translations on
$V\times\R$, so $F=V\times T_0$ for a nonempty closed set
$T_0\subset\R$. Each nonempty horizontal slice is an isometric
copy of $V$, whence $k<l\le s=k+2$.

At this stage we know that the support is a product. To obtain a
product \emph{measure}, consider first the metric Hausdorff measure
$\pi=\mathcal H^s|_F$. By ADR, $\pi$ is comparable to $\nu$ and
in particular locally finite. It is invariant under horizontal
translations in $V$, since these are isometries preserving $F$.
For every bounded Borel set $B\subset\R$, the measure
$A\mapsto\pi(A\times B)$ is therefore a translation-invariant
Radon measure on $V$. By uniqueness of Haar measure it equals
$c_B\,dz_V$, where $dz_V$ denotes Euclidean Lebesgue measure on
$V$. Evaluating on a fixed box of unit volume shows that
$B\mapsto c_B$ defines a locally finite measure $\lambda$ on the
line. Hence
\[
 \pi=dz_V\otimes\lambda .
\]
The comparison class in \eqref{H} requires the original ADR
constant. To retain it, write $\nu=f\pi$ and choose a differentiation
point $p$ of $f$ with $0<f(p)<\infty$. For every fixed $M>0$,
\[
 \|\nu_{p,r}-f(p)\pi_{p,r}\|_{\mathrm{TV}(B_M)}
 =r^{-s}\int_{B(p,Mr)}|f-f(p)|\,d\pi\longrightarrow0 .
\]
Since each $\pi_{p,r}$ is invariant under horizontal translations
in $V$, the same is true of any tangent $\nu_*$ of $\nu$ at $p$.
The Haar measure argument gives $\nu_*=dz_V\otimes\lambda_*$,
and as a tangent of $\nu$ this measure has the original ADR bounds
at every scale. This covers both possibilities $l=k+1$ and $l=k+2$,
including $k=0$.

We now show that such a tangent contradicts \eqref{H} for the
original sequence $\mu_j$. A finite succession of tangents can
be realized as a single weak limit of rescalings of a subsequence
of $\mu_j$. Indeed, for any fixed center in the limiting support
we may choose centers in the approximating supports converging to
it. At each fixed scale the corresponding rescalings converge by
continuity of the group operations and dilations on compact sets.
At each step we first fix the new scale, then approximate the
rescaled measure by a member of the preceding sequence. Diagonalizing
over a countable dense family of compactly supported tests gives
rescalings $\widetilde\mu_j\to\nu_*$ whose scales in the original
normalized coordinates tend to zero. In particular, their support
diameters tend to infinity.

Fix $0<h<1/2$. The discrepancies of $\widetilde\mu_j$ from $\nu_*$
tend to zero uniformly for $x\in B_1$ and $h\le r\le1$. Indeed, the
tests are uniformly bounded and equicontinuous, with support in $B_4$,
and $r^{-s-1}\le h^{-s-1}$. Compactness in the uniform norm and
the common mass bound on $B_4$ give the asserted uniform convergence.
The product $\nu_*$ is an admissible competitor for $\mathfrak a_l(x,r)$
at every such center and radius. Thus, for all sufficiently large
$j$ depending on $h$, the left side of \eqref{H} on $B_1$ is at least
\[
 \widetilde\mu_j(B_1)\log(1/h)\gtrsim\log(1/h).
\]
The bound in \eqref{H} is invariant under normalized rescaling,
whereas this lower bound tends to infinity as $h\downarrow0$.

\paragraph{Transfer of the flat ball.}
Starting with $V=\R^{2n}$, we can therefore lower the horizontal
dimension until we reach a tangent $\nu$ supported in a vertical
$k$-plane $P$. For every $y\in\supp\nu$ and $r>0$ we have
\[
 \sup_{p\in\supp\nu\cap\overline B(y,r)}d(p,P)<\varepsilon r.
\]
The strict inequality on the closed ball lets us pass back through
the chain of tangents. Indeed, suppose $\nu_{a,r_j}\to\nu'$ and
the inequality holds for $\nu'$ at $(y,r)$. Choose
$y_j\in\supp\nu_{a,r_j}$ tending to $y$. If the inequality fails on
$\overline B(y_j,r)$ along a subsequence, there are points
in these balls whose distance to $P$ is at least $\varepsilon r$.
Their limit along a further subsequence belongs to
$\supp\nu'\cap\overline B(y,r)$ and contradicts the strict bound. Pulling back the ball
and the plane gives a ball of radius $r_jr$ with the same relative
error. Its closed double lies in any prescribed neighborhood of $a$
for all sufficiently large $j$.

Repeating this argument back to the Lebesgue point in $B_{1/4}$
gives a ball of fixed positive radius centered on $\supp\mu_\infty$
whose closed double lies in $B_1$. By the same support convergence,
for all large $j$ we obtain a ball of that same radius centered on
$\supp\mu_j$, still with its doubled ball inside $B_1$ and satisfying
the required flatness bound. Its radius exceeds $1/j$, so
\eqref{seedcondition} holds for $\mu_j$ with $c_\varepsilon=1/j$
in $B_1$, contrary to the choice of $\mu_j$.
\end{proof}

\section{Height estimates in positive horizontal dimension}\label{sec:pos}

Throughout the proof of Proposition~\ref{prop:positive} we assume that
$k\ge1$, $s=k+2$, the truncations of $\mathcal K$ are uniformly
bounded on $L^2(\mu)$, and \eqref{seedcondition} holds.
The main question is how to recover the height $\beta_Q$ from the
action of $\mathcal K$ on the tests of Section~\ref{sec:seed}.
Suppose that the measure is close to a constant multiple of plane
measure on a large ball about $Q$, yet all these pairings are small
compared with $\beta_Q$. After rescaling the height by $\beta_Q$, we
will obtain a nonzero limit on a vertical subgroup. The limiting
equation forces this function to be affine, whereas the choice of a
least squares plane makes it orthogonal to every affine function of the
horizontal coordinates. Compare the use of rescaled heights in the
cylinder argument of \cite[Section~4]{HJ}.

To control the growth of the rescaled heights, we first restrict
attention to cubes whose ancestors satisfy a suitable bound.
Fix $\gamma=1/4$ and a large constant $D>1$. Given a top cube $S$
with $H\ell(S)<\diam E$, we call $Q\subset S$ dominant if
\begin{equation}\label{domin}
 \beta_Q\ge D(\ell(Q)/\ell(S))^\gamma,\qquad
 \beta_U\le D(\ell(U)/\ell(Q))^\gamma\beta_Q
             \quad(Q\subset U\subset S).
\end{equation}
As before, $\subset$ allows equality. We will choose $D$ in terms of
the lattice alone. The last part of the proof shows how to sum over
the cubes that fail \eqref{domin}.

\subsection{Affine rigidity on vertical subgroups}

Let $W=V\times\R$ with $\dim V=k\ge1$ and $s=k+2$. Write
$B_R^W=W\cap B(0,R)$, and let $dp$ and $dq$ denote integration
against Haar measure $m_W$. The operator that arises in the limit is
\[
 L\psi(p)=\operatorname{pv}\int_W(\psi(p)-\psi(q))J(p,q)\,dq,
 \qquad J(p,q)=\frac{|z_p-z_q|^2}{d(p,q)^{s+3}}.
\]
For $\psi\in C_c^\infty(W)$ the principal value exists and is locally
bounded. Indeed, $J(p,pw)=J(p,pw^{-1})$, and
$\psi(pw)+\psi(pw^{-1})-2\psi(p)=O(\rho(w)^2)$ locally uniformly
in $p$ as $w\to0$. Homogeneity and smoothness off the diagonal give
\[
 |J(p,q)-J(0,q)|\lesssim \rho(p)\rho(q)^{-s-2}
 \qquad(2\rho(p)\le\rho(q),\ q\ne 0).
\]
It follows by cancellation that $L\psi(q)=O_\psi(\rho(q)^{-s-2})$
at infinity whenever $\int_W\psi\,dm_W=0$.

\begin{lemma}\label{liouv}
Suppose $0<\gamma<1$ and $v\in L^2_{\rm loc}(m_W)$ satisfies
\[
 \|v\|_{L^2(B_R^W)}\le C R^{s/2+1+\gamma}\quad (R\ge1),\qquad
 \int_W vL\psi\,dm_W=0
 \quad\left(\psi\in C_c^\infty(W),\ \int_W\psi\,dm_W=0\right).
\]
Then $v(p)=b+\langle a,z_p\rangle$ for $m_W$-almost every $p\in W$.
\end{lemma}

\begin{proof}
We adapt the Euclidean argument by iterated differences in
\cite[Section~2]{RS}. Two features of the equation matter here.
The test functions have mean zero, so localizing the equation leaves
an undetermined constant. Also, $J(p,q)$ vanishes when $p$ and $q$
differ only in their central coordinates. To estimate a difference
in any direction, we will compare both values with those on a ball
displaced in a single horizontal direction in $V$. This argument
works even when $\omega$ vanishes identically on $V$.

Left translations $v(p)\mapsto v(gp)$, $g\in W$, preserve the
equation. Averaging in $g$ against a smooth approximate identity
therefore gives smooth solutions converging to $v$ in
$L^2_{\rm loc}(m_W)$. To justify the interchange of integrals, observe
that $gB_R^W\subset B_{R+\rho(g)}^W$. For $\rho(g)\le1$ the growth
bound on $v$ and the decay of $L\psi$ bound the tail of the pairing
by a constant times $\sum_{j\ge0}2^{j(\gamma-1)}$, uniformly in $g$.
The averages satisfy the same growth bound up to a fixed factor.
We can treat real and imaginary parts separately.

Since each difference will lower the growth exponent, we consider
a smooth real solution $u$ with
$\|u\|_{L^2(B_R^W)}\le M R^{s/2+\lambda}$ for $R\ge1$ and
$\lambda<2$. The estimate needed for the iteration is the following
Caccioppoli inequality, for which we adapt the cutoff and tail
estimates of \cite[Theorem~1.4]{DKP}.
\begin{equation}\label{liouv-energy}
 \iint_{(B_R^W)^2}|u(p)-u(q)|^2J(p,q)\,dp\,dq
 \le C_\lambda M^2 R^{s+2\lambda-1},\qquad R\ge1.
\end{equation}
Let $\chi_R$ be a smooth cutoff equal to one on $B_{8R}^W$, supported
in $B_{16R}^W$, with $0\le\chi_R\le1$. For $u_R=\chi_Ru$ we have on
$B_{2R}^W$
\[
 Lu_R=c_R+g_R,\qquad
 g_R(p)=\int_W(1-\chi_R(q))u(q)[J(p,q)-J(0,q)]\,dq
\]
for some constant $c_R$. In fact, if $\psi$ is a mean-zero test
supported in $B_{2R}^W$, symmetry and the equation for $u$ give
\[
 \int_W(Lu_R)\psi\,dm_W
 =-\int_W(1-\chi_R)uL\psi\,dm_W=\int_W g_R\psi\,dm_W,
\]
so $Lu_R-g_R$ is constant as a distribution on $B_{2R}^W$.
Subtracting $J(0,q)$ in the definition of $g_R$ makes the integral
absolutely convergent and gives
\[
 \|g_R\|_{L^\infty(B_{2R}^W)}
 \lesssim R\sum_{j\ge3}(2^jR)^{-s-2}
                  \int_{B_{2^{j+1}R}^W}|u|\,dm_W
 \lesssim_\lambda M R^{\lambda-1}.
\]
We can now determine $c_R$ by averaging $Lu_R-g_R$ against a single
test of integral one. Let $\varphi\in C_c^\infty(B_1^W)$ be nonnegative
with integral one and put $\varphi_R=R^{-s}\varphi\circ\delta_{1/R}$.
Since $\|L\varphi_R\|_{L^\infty(B_{16R}^W)}\lesssim R^{-s-1}$
by homogeneity, we obtain
\[
 |c_R|\le\left|\int_W u_RL\varphi_R\,dm_W\right|
            +\|g_R\|_{L^\infty(B_{2R}^W)}
 \lesssim_\lambda M R^{\lambda-1}.
\]
Let $\eta_R$ be the dilation of a fixed smooth cutoff, supported in
$B_{2R}^W$ and equal to one on $B_R^W$. The bounds
$J(p,q)\le d(p,q)^{-s-1}$ and
$|\eta_R(p)-\eta_R(q)|\lesssim\min\{1,d(p,q)/R\}$ imply
\[
 \sup_{p\in W}\int_W|\eta_R(p)-\eta_R(q)|^2J(p,q)\,dq\lesssim R^{-1}.
\]
We pair $Lu_R$ with $\eta_R^2 u_R$ and symmetrize. By the identity
$(a-b)(h^2a-l^2b)=(ha-lb)^2-ab(h-l)^2$ and the inequality
$2|ab|\le a^2+b^2$, we have
\begin{align*}
 &\frac12\iint_{W^2}|(\eta_Ru_R)(p)-(\eta_Ru_R)(q)|^2J(p,q)\,dp\,dq\\
 &\hspace{15mm}\le
 \|Lu_R\|_{L^\infty(B_{2R}^W)}\|u_R\|_{L^1(B_{2R}^W)}
       +C R^{-1}\|u_R\|_2^2
 \lesssim_\lambda M^2R^{s+2\lambda-1}.
\end{align*}
Since $\eta_Ru_R=u$ on $B_R^W$, this proves \eqref{liouv-energy}.

We turn to the difference $\Delta_g u(p)=u(gp)-u(p)$ for a fixed
$g\in W$. Left translation by $g$ can move points of $B_R^W$ a
distance of order $\sqrt R$. Indeed, for $p\in B_R^W$,
\[
 d(p,gp)=\rho(p^{-1}gp)
 =\rho\bigl(z_g,t_g+\omega(z_g,z_p)\bigr)\le C_g\sqrt R.
\]
Let $a_R=(1+C_g)\sqrt R$. For a unit vector $e\in V$ the ball
$D_p=W\cap B(p(4a_Re,0),a_R/2)$ has measure comparable to $a_R^s$.
Every $q\in D_p$ satisfies $|z_p-z_q|,|z_{gp}-z_q|\ge2a_R$ and
$d(p,q),d(gp,q)\le6a_R$. Thus $J(p,q),J(gp,q)\gtrsim a_R^{-s-1}$
on this ball. Comparing $u(p)$ and $u(gp)$ with $u(q)$ and averaging
over $D_p$, we find
\[
 |\Delta_g u(p)|^2\lesssim a_R\int_{D_p}
 \left(|u(p)-u(q)|^2J(p,q)+|u(gp)-u(q)|^2J(gp,q)\right)dq .
\]
For $R$ sufficiently large depending on $g$, all the points in
this estimate lie in $B_{2R}^W$. Integration in $p$, the change of
variables $p\mapsto gp$ in the second term, and \eqref{liouv-energy}
give
\[
 \|\Delta_g u\|_{L^2(B_R^W)}^2
 \lesssim a_R\iint_{(B_{2R}^W)^2}|u(p)-u(q)|^2J(p,q)\,dp\,dq
 \lesssim_{g,\lambda} M^2 R^{s+2\lambda-1/2}.
\]
The original growth bound gives the same estimate for the remaining
$R\ge1$ after increasing the constant. In particular $\Delta_g u$
solves the same equation with growth exponent $\lambda-1/4$.
Iteration gives, for every integer $N\ge1$,
\[
 \|\Delta_g^Nu\|_{L^2(B_R^W)}
 \le C_{g,\lambda,N} M R^{s/2+\lambda-N/4}.
\]
For $N>4(s/2+\lambda)$ the right side tends to zero as $R\to\infty$.
By smoothness, $\Delta_g^Nu=0$ everywhere for each $g\in W$.

In exponential coordinates, $h\mapsto(ha,hb)p$ is a Euclidean line
of direction $(a,b+\omega(a,z_p)/2)$. As $(a,b)$ ranges over
$V\times\R$, these directions exhaust the tangent space. Dividing
$\Delta_{(ha,hb)}^Nu(p)=0$ by $h^N$ and letting $h\to0$ shows that
all ordinary directional derivatives of order $N$ vanish. Hence $u$
is a polynomial. If $u$ is nonzero and has highest weighted degree
$j$, then $R^{-j}u\circ\delta_R$ converges on $B_1^W$ to a nonzero
polynomial. The growth bound forces $j\le\lambda<2$. The central
coordinate has weight two, so $u$ is affine in the horizontal
coordinates and independent of the central coordinate.

This applies to the smooth averages of $v$ with $\lambda=1+\gamma$.
On every ball the functions of this form constitute a closed
finite-dimensional subspace of $L^2$, so the conclusion passes to $v$.
\end{proof}

\subsection{Passage from varying supports to a plane}

The next proposition quantifies the alternative described at the
start of the section. On a dominant cube with small positive height,
either a test detects that height or the measure stays a definite
distance from every constant multiple of plane measure.

\begin{proposition}\label{improve}
There exist $A>1$ and $a,b,\tau_*>0$, depending only on the fixed data,
such that if $Q$ is dominant and $0<\beta_Q\le\tau_*$, then
\[
 \Theta_A(Q)\ge b\beta_Q\qquad\text{or}\qquad \alpha_A(Q)\ge a .
\]
\end{proposition}
\begin{proof}
Suppose the conclusion fails. For each $j$ there is a counterexample
$Q_j\subset S_j$ with $A=j$ and $a=b=\tau_*=1/j$. The measures may
vary with $j$, but all the bounds in the hypotheses are uniform.
We translate $x_{Q_j}$ to the origin and dilate by $1/(H\ell(Q_j))$,
multiplying the measure by the $s$th power of this factor. Write
$\mu_j$ for the resulting measure and
$\delta_j=\beta_{\mu_j}(0,1)=\beta_{Q_j}$. In these coordinates
$H\ell(Q_j)=1$. Since $0<\delta_j\le 1/j$, the lower bound
$(D/\delta_j)^4$ in \eqref{domin} for the rescaled radius of the top
tends to infinity. Thus the original ADR inequalities hold on any
fixed bounded range of radii for all sufficiently large $j$.

The two failed alternatives give information of different kinds.
First, $\alpha_j(Q_j)<1/j$ provides models $c_jm_{P_j}$ such that
\[
 \left|\int f\,d(\mu_j-c_jm_{P_j})\right|
 \le \frac{2\Lip(f)}{jH^{s+1}}
 \quad\text{if }\supp f\subset B(0,j/H).
\]
Testing with tents at the origin of arbitrarily small fixed radii
shows that $d(0,P_j)\to0$. A unit tent then bounds the densities
$c_j$ above and away from zero. By compactness of the Grassmannian
and continuity of the plane integrals in horizontal coordinates,
we may therefore pass to a subsequence for which
\[
 \mu_j\rightharpoonup\nu=c\,m_W,\qquad c>0,\qquad W=V\times\R .
\]
Second, $\Theta_j(Q_j)<\delta_j/j$ implies that on each fixed
compact set the following bound holds uniformly over Lipschitz
tests $g$ supported there with zero $\mu_j$-mean,
\begin{equation}\label{normtest}
 |\Lambda_{\mu_j}(g)|/\delta_j
 \le o(1)\big(\|g\|_{L^2(\mu_j)}^2+\E_j(g)\big)^{1/2}.
\end{equation}
Here $\E_{j,B}$ and $\E_j$ denote the local and full energies for
$\mu_j$, summed over components for vector-valued functions. For the
scaling in \eqref{normtest}, let $\lambda=H\ell(Q_j)$ in the original
coordinates. Pulling back $g$ by $p\mapsto
\delta_{1/\lambda}(x_{Q_j}^{-1}p)$ multiplies both its squared $L^2$
norm and its pairing by $\lambda^s$, and its energy by
$\lambda^{s-1}$. Since $\mu_j(Q_j)\asymp H^{-s}$ in the rescaled
coordinates, the asserted bound follows from the normalization in
the definition of $\Theta_j$.

Let $\Pi_R,b_R$ describe the least squares fit to $\mu_j$ on
$B_R=B(0,R)$ as in Lemma~\ref{cov}. We normalize the height at
radius one by setting
\[
 v_j(p)=\delta_j^{-1}(\Pi_1 z_p-b_1).
\]
We need a growth estimate for this same height on larger balls.
For $1\le R\le 4\delta_j^{-2}$ let $U$ be the first ancestor with
$H\ell(U)\ge 2R$ in rescaled units. The lower bound for the top
radius guarantees its existence for large $j$. The center of $U$
lies within $C_0\ell(U)$ of zero, so its enlarged ball contains
$B_R$. Moreover $H\ell(U)<2R/\sigma$. Using the plane fitted to
the enlarged ball as a competitor on $B_R$ and applying \eqref{domin},
we get
\[
 \beta_{\mu_j}(0,R)\le (H\ell(U)/R)^{(s+2)/2}\beta_U
 \lesssim_{D,\sigma}\delta_j R^\gamma.
\]
Lemma~\ref{cov} compares the fits at consecutive dyadic radii,
\[
 \|\Pi_R-\Pi_{2R}\|+R^{-1}|b_R-b_{2R}|
       \lesssim\delta_j R^\gamma .
\]
For $1\le R\le\delta_j^{-2}$, let $R'$ be the smallest dyadic
radius at least $R$. Summing the preceding bounds from $1$ to $R'$
gives
\[
 \sup_{p\in B_R}|(\Pi_1z_p-b_1)-(\Pi_{R'}z_p-b_{R'})|
 \lesssim\delta_j R^{1+\gamma}.
\]
Together with the bound for the fit on $B_{R'}$ and the upper mass
estimate, this yields
\begin{equation}\label{heightgrowth}
 \begin{aligned}
 \int_{B_R}|v_j|^2\,d\mu_j&\lesssim R^{s+2+2\gamma}
 &&(1\le R\le\delta_j^{-2}),\\
 \int_{\rho\ge T}|v_j|\rho^{-s-2}\,d\mu_j
       &\lesssim T^{\gamma-1}+\delta_j &&(T\ge 2).
 \end{aligned}
\end{equation}
For the second inequality, each dyadic annulus of radius $r$ with
$2r\le\delta_j^{-2}$ contributes $O(r^{\gamma-1})$ by
Cauchy--Schwarz. On the remaining annuli the elementary bound
$|v_j|\le (1+\rho)/\delta_j$ gives a total of $O(\delta_j)$.

The projected kernel involves the difference $v_j(p)-v_j(q)$,
since the constant $b_1$ cancels. Let $g$ be a Lipschitz test
supported in $B_h$, $h\ge1$, with zero $\mu_j$-mean. Projecting
\eqref{pair} and antisymmetrizing on $B_T^2$ gives, for $T\ge 2h$,
\begin{equation}\label{project}
 \begin{aligned}
 \frac{\Pi_1\Lambda_{\mu_j}(g)}{\delta_j}
 &=\mathcal R_{j,T}(g)+\tfrac12\iint_{B_T^2}
        (v_j(p)-v_j(q))(g(p)-g(q))J(p,q)\,d\mu_j^2,\\
 |\mathcal R_{j,T}(g)|
 &\lesssim T^{-1}\int |g v_j|\,d\mu_j+
       h(T^{\gamma-1}+\delta_j)\|g\|_{L^1(\mu_j)} .
 \end{aligned}
\end{equation}
Here $d\mu_j^2=d\mu_j(p)d\mu_j(q)$. In the integral over $B_T^c$
involving $v_j(q)$, the zero mean of $g$ allows us to subtract
$J(0,q)$ and apply \eqref{heightgrowth}. The term involving
$v_j(p)$ is bounded using $\int_{B_T^c}J(p,q)\,d\mu_j(q)\lesssim T^{-1}$.

To pass to the limit in this identity we first prove, for each fixed
$h$, the local energy bound
\begin{equation}\label{localen}
 \sup_{j\ {\rm large}}\E_{j,B_h}(v_j)<\infty .
\end{equation}
This is where it matters that \eqref{normtest} controls tests in
terms of their energy. We can use the height itself as a test after
localizing and subtracting a suitable constant. For a component $u$
of $v_j$, let $\chi$ be a cutoff equal to one on $B_h$, supported
in $B_{2h}$, with $\Lip(\chi)\lesssim1/h$. Put
$w=u-\int\chi^2u\,d\mu_j/\int\chi^2\,d\mu_j$ and $g=\chi^2w$.
Then $g$ has zero mean and
$\|w\|_{L^2(B_{4h})}+\|g\|_2\lesssim_h1$.

Write $Y=\E_{j,B_{4h}}(\chi w)$. Expanding the difference of the
product $g=\chi(\chi w)$ and using
$\sup_p\int|\chi(p)-\chi(q)|^2J(p,q)\,d\mu_j(q)\lesssim1/h$
gives $\E_j(g)\lesssim_h 1+Y$. The same bound covers interactions
with $B_{4h}^c$ since $g$ is supported in $B_{2h}$.
In the component of \eqref{project} corresponding to $u$ we take
$T=4h$ and use the identity
\[
 (w(p)-w(q))(g(p)-g(q))
 =|\chi(p)w(p)-\chi(q)w(q)|^2-w(p)w(q)|\chi(p)-\chi(q)|^2 .
\]
After integration against $J\,d\mu_j^2$ on $B_{4h}^2$, the last
term is $O_h(1)$ by the same cutoff estimate. The remainder in
\eqref{project} is also $O_h(1)$. Thus \eqref{normtest} gives
$Y\lesssim_h 1+o(1)\sqrt{1+Y}$, which proves \eqref{localen}.

By \eqref{heightgrowth} and duality, a further subsequence satisfies
$v_j\mu_j\rightharpoonup v\nu$ locally for some $v\in L^2_{\rm loc}(\nu)$.
To retain the normalization of $v_j$ in the limit, we need convergence
of the second moments as well. We claim that
\begin{equation}\label{strong}
 |v_j|^2\mu_j\rightharpoonup |v|^2\nu .
\end{equation}
We approximate the heights on all the varying supports by means
over a fixed family of balls. Given $h$ and $0<\eta<1/10$, take a
finite separated $\eta$-net $\{w_l\}$ in $W\cap\overline B_{h+1}$
and continuous nonnegative cutoffs $\zeta_l$ supported in
$B(w_l,2\eta)$, with sum one near $W\cap\overline B_h$. By weak
convergence and the lower mass bound, their sum equals one on
$\supp\mu_j\cap B_h$ for all large $j$. Let $D_l=B(w_l,4\eta)$.
The $\mu_j$-means $a_{j,l}$ of $v_j$ on $D_l$ converge to the
$\nu$-means $a_l$ of $v$ there. Indeed $\nu(\partial D_l)=0$ by the
ball volume formula on $W$, and the contribution of a thin boundary
strip to the first moments is arbitrarily small by Cauchy--Schwarz
and the local second moment bound. Hence
$u_{j,\eta}=\sum_l a_{j,l}\zeta_l$ converges uniformly to
$u_\eta=\sum_l a_l\zeta_l$ for fixed $\eta$.

The centers $w_l$ need not belong to $\supp\mu_j$. To apply
\eqref{poin}, we choose $w_{j,l}\in\supp\mu_j\cap B(w_l,\eta)$
and set $D'_{j,l}=B(w_{j,l},5\eta)$. Since $D_l\subset D'_{j,l}$,
the squared error on $D_l$ can only increase if we use the mean on
$D'_{j,l}$ in place of $a_{j,l}$. Jensen's inequality and \eqref{poin}
now give
\[
 \int_{B_h}|v_j-u_{j,\eta}|^2\,d\mu_j
 \le\sum_l\int_{D_l}|v_j-a_{j,l}|^2\,d\mu_j
 \lesssim \eta\sum_l\E_{j,D'_{j,l}}(v_j)
 \lesssim_h\eta.
\]
The last inequality follows from \eqref{localen}, since the
$D'_{j,l}$ have bounded overlap and lie in $B_{h+2}$.
The same estimate holds for $v-u_\eta$ on $B_h$ with respect to
$\nu$. Indeed, its squared $L^2$ norm is the supremum of
$\int(2f\cdot(v-u_\eta)-|f|^2)\,d\nu$ over continuous vector fields
compactly supported in $B_h$, and we may pass to the limit for each
such $f$. For any scalar $f\in C_c(B_h)$ we conclude that
\[
 \limsup_j\left|\int f|v_j|^2\,d\mu_j-\int f|v|^2\,d\nu\right|
 \lesssim_h \|f\|_\infty\sqrt\eta .
\]
Here the squares of the continuous approximants converge against
$f$, and Cauchy--Schwarz bounds both approximation errors.
Letting $\eta\downarrow0$ proves \eqref{strong}.

We next identify the equation satisfied by $v$. Given a smooth
compactly supported mean-zero test $\psi$ on $W$, we extend it
smoothly to the group with compact support and correct its
$\mu_j$-mean by subtracting a multiple of a fixed bump of positive
limiting integral. The corrections tend to zero in $C^1$, and the
test norms in \eqref{normtest} are bounded by upper growth.
In \eqref{project}, the contribution from $d(p,q)<\eta$ is
$O_T(\sqrt\eta)$ by \eqref{localen}, Cauchy--Schwarz and the uniform
Lipschitz bound on the tests. Away from the diagonal the product
integrals converge by weak convergence and the uniform local bounds
on total variation. Here we use continuous cutoffs and the fact that
$\nu(\partial B_T)=0$. The local energies of $v$ are finite by lower
semicontinuity, first with continuous cutoffs away from the diagonal
and then by exhaustion. Thus for $\supp\psi\subset B_h^W$ and $T>2h$,
letting $j\to\infty$ and then removing the diagonal cutoff gives
\[
 \left|\frac{c^2}{2}\iint_{(B_T^W)^2}
 (v(p)-v(q))(\psi(p)-\psi(q))J(p,q)\,dp\,dq\right|
 \lesssim_{\psi,h}T^{\gamma-1}.
\]
Let $L_T$ denote the operator $L$ with the principal value integral
restricted to $q\in B_T^W$. By symmetry the double integral on the
left, including the factor $1/2$ but omitting $c^2$, equals
$\int_{B_T^W}v L_T\psi\,dm_W$. To justify this identity one may
truncate at $d(p,q)>\varepsilon$ and use the symmetric second
difference of $\psi$ near its support. On $B_T^W$ we have
$|L_T\psi-L\psi|\lesssim T^{-1}|\psi|$. On $W\setminus B_T^W$,
the decay of $L\psi$ and the limiting growth bound in
\eqref{heightgrowth} give $\int |vL\psi|\,dm_W\lesssim_\psi
T^{\gamma-1}$ over that region. Letting $T\to\infty$ yields
$\int_W vL\psi\,dm_W=0$. By Lemma~\ref{liouv} each component of
$v$ is affine in the horizontal coordinates.

It remains to use the choice of the fitting plane at scale one.
The normal equations and the normalization of $v_j$ give
\[
 \int_{B_1}v_j\,d\mu_j=0,\qquad
 \left\|\int_{B_1}v_j\otimes z_p\,d\mu_j\right\|\le\delta_j,\qquad
 \int_{B_1}|v_j|^2\,d\mu_j=1 .
\]
For the middle estimate, $\Pi_1\Sigma_{B_1}=\Pi_1\Sigma_{B_1}\Pi_1$,
and its trace times $\mu_j(B_1)$ is $\delta_j^2$. Since
$\nu(\partial B_1)=0$, the first two relations pass to the limit
and make $v$ orthogonal on $B_1$ to every affine function of the
horizontal coordinates. In particular $v$ vanishes there. But
\eqref{strong} and the last relation give $\int_{B_1}|v|^2\,d\nu=1$,
a contradiction.
\end{proof}

\subsection{Proof of Proposition~\ref{prop:positive}}
Fix $D$ large enough that $D^{-2}\sum_{l\ge1}\sigma^{2\gamma l}<1/4$.
For a finite tree $\mathcal T$ rooted at $S$ with $H\ell(S)<\diam E$,
write $B(\mathcal T)=\sum_{Q\in\mathcal T}\beta_Q^2\mu(Q)$.
Summing over generations, we see that cubes failing the first
inequality in \eqref{domin} contribute at most $C_D\mu(S)$. If the
second inequality fails at an ancestor $U$ lying $l$ generations
above $Q$, then $\beta_Q^2\mu(Q)\le
D^{-2}\sigma^{2\gamma l}\beta_U^2\mu(Q)$. Since every intermediate
ancestor is in the tree, summing over $U$ and $l$ bounds the total
contribution of these cubes by $B(\mathcal T)/4$.

For the dominant cubes with $\beta_Q\le\tau\le\tau_*$ we use
Proposition~\ref{improve}. The two alternatives bound $\beta_Q^2$
by $b^{-2}\Theta_A(Q)^2$ and $a^{-2}\tau^2\alpha_A(Q)^2$,
respectively. Lemmas~\ref{theta} and \ref{density} therefore give
\[
 B(\mathcal T)\le C\mu(S)+\tfrac14B(\mathcal T)
   +C_Aa^{-2}\tau^2(\mu(S)+B(\mathcal T))
   +C\sum_{Q\in\mathcal T:\,\beta_Q>\tau}\mu(Q).
\]
With $A,a,b$ fixed, we choose $\tau$ so that the coefficient of the
third term is at most $1/4$. Starting at a cube $S$ with $\beta_S\le\tau$
and $H\ell(S)<\diam E$, we stop each chain just before its first cube
with $\beta_Q>\tau$. On the resulting tree the last sum vanishes,
so the preceding estimate gives
\begin{equation}\label{run}
 \sum_{Q\ {\rm before\ exit}}
   \big(\beta_Q^2+\ind_{\{\alpha_A(Q)\ge a\}}\big)\mu(Q)\le C_*\mu(S).
\end{equation}
Indeed, the bound for $\beta_Q^2$ holds at every finite depth.
Lemma~\ref{density} then bounds the sum of the indicators, and
monotone convergence gives \eqref{run}.

It remains to count the cubes with $\beta_P>\tau$. We use the flat
subball property to find a much flatter descendant of each such $P$.
Any chain starting at that descendant and reaching an exit must pass
through several intermediate values of $\beta$. This will allow us
to use \eqref{run} to locate a large pairing on most of the chains
that exit.

Fix an integer $N>2C_*$, a number $0<d_0<\tau C_1^{-N-2}$ and an
integer $h$ with $D\sigma^{\gamma h}<d_0$. Every cube $P$ with
$H\ell(P)<\diam E$ has a descendant $S$ within a fixed number $M_0$
of generations for which $\beta_S\le d_0 C_1^{-h}$ and
$\mu(S)\ge c\mu(P)$. In fact, \eqref{seedcondition} applied to
$B(x_P,c_0\ell(P))$ gives a ball $B(y,r)$. Let $S$ be the largest
cube containing $y$ of length at most $r/(2H+2C_0)$. Its enlarged
ball lies in $B(y,r)$ and $H\ell(S)\gtrsim_{H,\sigma}r$. Thus the
uniform distance bound in \eqref{seedcondition} and upper regularity
give $\beta_S\lesssim_{H,\sigma}\varepsilon$. We choose $\varepsilon$
small enough to obtain the stated bound on $\beta_S$. The lower
bound on $r/\ell(P)$ gives both the generation bound and the mass
estimate. Since $\beta_Q\le C_1\beta_{\widehat Q}$, all cubes in the
first $h$ generations below $S$ have $\beta_Q\le d_0$.

On each chain from $S$ to a first exit, mark a cube whenever its
$\beta$ exceeds $d_0$ and all preceding values on the chain.
The first marked value is at most $C_1d_0$, and each subsequent
one is at most $C_1$ times its predecessor. By our choice of $d_0$
there are at least $N$ marked cubes strictly before the exit.
Each is dominant relative to $S$ by the choice of $h$ and the
record property. If none satisfies $\Theta_A\ge b d_0$, then
all satisfy $\alpha_A\ge a$ by Proposition~\ref{improve}. By
\eqref{run} the points of $S$ on chains of this kind that reach
an exit have measure at most $C_*\mu(S)/N$. Their complement $X_P$
in $S$ has mass at least $c\mu(P)/2$. Every chain through $X_P$
that exits has a cube with $\Theta_A\ge bd_0$ strictly between
$S$ and the exit.

We apply this construction to the cubes $P$ with $\beta_P>\tau$
in a top $S_0$ with $H\ell(S_0)<\diam E$. For a fixed $x$, group
the cubes $P$ for which $x\in X_P$ by generation modulo $M_0+1$.
Within each class, the next such cube lies strictly below the
descendant $S$ chosen for the preceding cube. Since the next cube
has $\beta>\tau$, the chain must have exited by then. We have
therefore found a cube containing $x$ with $\Theta_A\ge bd_0$
strictly between each consecutive pair. The open intervals of
generations so obtained are disjoint within each class. Hence
\[
 \sum_{\substack{P\subset S_0\\\beta_P>\tau}}\ind_{X_P}(x)
 \le (M_0+1) \bigg(\ind_{S_0}(x)+
 \sum_{\substack{Q\subset S_0\\\Theta_A(Q)\ge b d_0}}\ind_Q(x) \bigg).
\]
Integrating and applying Lemma~\ref{theta} gives
\[
 \sum_{\substack{P\subset S_0\\\beta_P>\tau}}\mu(P)
 \lesssim\mu(S_0)+(b d_0)^{-2}
       \sum_{Q\subset S_0}\Theta_A(Q)^2\mu(Q)
 \lesssim\mu(S_0).
\]
The estimate for $B(\mathcal T)$ now applies to the full tree below
$S_0$ to any finite depth, with a bound independent of the depth.
This proves \eqref{S} by \eqref{pre:dyad}, with the initial generations
for bounded supports handled as in Section~\ref{sec:pre}.

\section{A lower bound on a finite block of scales}\label{sec:fourier}

If $E$ were parametrized by time, we could study its horizontal
displacement by taking the Fourier transform of a single function
of $t$. For a general $2$-ADR measure several points of $E$ may
have the same time coordinate. We apply the Fourier estimate to
the mean displacement at nearby times. The variance about this
mean also contributes to the left side of \eqref{block}. We will
show that the last scale alone controls its contribution over the
whole block.

We keep the notation of Proposition~\ref{prop:block}, with $k=0$,
$s=2$, $r_j=\sigma^j$ and $h=r_L$. All estimates in this section
are uniform in the integer $L\ge1$. Recall that
\[
 P_j(z,t)=-\frac{Jz}{2\rho(z,t)}\xi(\rho(z,t)/r_j),\qquad
 \kappa_j=TP_j,\qquad
 Z_L(x)=\int\sum_{j=0}^{L-1}\kappa_j(y^{-1}x)\,d\mu(y).
\]
The cutoff $\xi$ is supported in $(0,1)$, its dilates sum to one
on $(0,\infty)$, and $\int_0^\infty\xi(u)\,du=0$.
To identify the linear term in the horizontal variable, set
\[
 p_j(t)=-\tfrac14|t|^{-1/2}\xi(2\sqrt{|t|}/r_j),\qquad
 k_j=p_j',\qquad K=\sum_{j=0}^{L-1}k_j .
\]
We extend these functions by zero at the origin. Then
$D_zP_j(0,t)=p_j(t)J$ and $D_z\kappa_j(0,t)=k_j(t)J$, where $D_z$
denotes ordinary differentiation at fixed $t$. In particular,
\begin{equation}\label{fb:bounds}
\begin{gathered}
 \int_{\R} p_j(t)\,dt=-\tfrac{r_j}{2}\int_0^\infty\xi(u)\,du=0,
 \qquad \int_{\R} k_j(t)\,dt=0,\\
 \|p_j\|_1\lesssim r_j,\qquad
 \|k_j\|_1\lesssim r_j^{-1},\qquad
 \|k_j'\|_\infty+\|D_z^3\kappa_j\|_\infty\lesssim r_j^{-5}.
\end{gathered}
\end{equation}
The bounds follow by scaling, since $p_j(t)=r_j^{-1}p_0(t/r_j^2)$ and
$\kappa_j(z,t)=r_j^{-2}\kappa_0(z/r_j,t/r_j^2)$.

\subsection{A one-dimensional Fourier estimate}

For $U\in L^2(\R;\R^{2n})$ set
\[
 \mathcal E_r(U)=r^{-4}\iint_{|t-u|\le r^2}|U(t)-U(u)|^2\,dt\,du .
\]
\begin{lemma}\label{fb:line}
For every $U\in L^2(\R;\R^{2n})$ we have
\begin{equation}\label{fb:lineest}
 \sum_{j=0}^{L-1}\mathcal E_{r_j}(U)
 \lesssim \|K*U\|_2^2+\|U\|_2^2+\mathcal E_{h/4}(U).
\end{equation}
\end{lemma}
\begin{proof}
With the Fourier transform defined using the phase $-it\zeta$,
the Fourier multiplier of the quadratic form $\mathcal E_r$ is
\[
 m_r(\zeta)=r^{-4}\int_{-r^2}^{r^2}|e^{iu\zeta}-1|^2\,du
 \asymp r^{-2}\min\{1,r^4|\zeta|^2\}.
\]
The comparison follows from
$1-\sin w/w\asymp\min(1,w^2)$. Summing separately on the two sides of
$r_j^2|\zeta|=1$ gives
$\sum_{j=0}^{L-1}m_{r_j}(\zeta)\lesssim\min(|\zeta|,h^{-2})$.

To compare this sum with $|\widehat K|^2$, it is useful to restore
the scales omitted from the block. The partition identity gives
$\sum_{j\in\mathbb Z}p_j=-\frac14|t|^{-1/2}$ in the sense of
tempered distributions, since $\sum_j|p_j(t)|\lesssim |t|^{-1/2}$
for $t\ne0$. The Fourier transform of $|t|^{-1/2}$ is a nonzero
multiple of $|\zeta|^{-1/2}$ \cite[Chapter~V]{Stein}. After
differentiation in $t$, we estimate the large scales directly
and keep the derivative on the Fourier side for the small scales.
By \eqref{fb:bounds},
\begin{align*}
 \big|\widehat K(\zeta)-c\,i\operatorname{sgn}(\zeta)|\zeta|^{1/2}\big|
 &\le \sum_{j<0}\|k_j\|_1
       +|\zeta|\sum_{j\ge L}\|p_j\|_1
 \lesssim 1+h|\zeta|,\qquad c\ne0 .
\end{align*}
Thus $|\widehat K(\zeta)|^2\gtrsim |\zeta|$ on
$C_1\le|\zeta|\le c_1 h^{-2}$, for $C_1$ large and $c_1>0$ small,
both fixed. For $|\zeta|<C_1$ the sum of the multipliers is bounded.
For $|\zeta|\ge c_1 h^{-2}$ one has $m_{h/4}(\zeta)\gtrsim h^{-2}$.
These estimates also cover the case of an empty intermediate interval.
Integration against $|\widehat U|^2$ and Plancherel's theorem now give
\eqref{fb:lineest}.
\end{proof}

\subsection{Proof of Proposition~\ref{prop:block}}
We work under the assumptions $0\in E$, $\diam E>100$ and
$\alpha_{64}(0,1)\le c_*h^{13}$. Recall that $B_R=B(0,R)$.
We smooth in time at scale $\varepsilon$ and bound the horizontal
displacement by $\eta$, where
\[
 \varepsilon=h^6/100,\qquad \eta=h^3/100.
\]
The powers of $h$ are chosen so that $h^{13}\varepsilon^{-2}$
and $h^{-5}(\varepsilon+\eta^2)$ are both $O(h)$. The first
quantity occurs in the estimate for the projected density and
the second in the linearization of the kernel.

\medskip
\noindent\emph{Control of the projected density.}
Let $\mu_0=\mu|_{B_{32}}$ and choose $\varphi\in C_c^\infty((-1,1))$
nonnegative, of integral one. Set
\[
 \varphi_\varepsilon(t)=\varepsilon^{-1}\varphi(t/\varepsilon),
 \qquad g(t)=\int\varphi_\varepsilon(t-t_x)\,d\mu_0(x).
\]
For $c_*$ sufficiently small there is $c\asymp1$ such that
\begin{equation}\label{fb:projection}
 \sup_{x\in E\cap B_{40}}|z_x|\le\eta,
 \qquad
 \sup_{|t|\le12}|g(t)-c|\lesssim c_* h,\qquad
 c/2\le g(t)\le 2c\quad (|t|\le12).
\end{equation}
Indeed, choose $c\,\delta_{a_0}\otimes dt$ with discrepancy at
most $2c_*h^{13}$ on $B_{64}$. For $x\in E\cap B_{40}$ and
$u=\min(1,|z_x-a_0|/2)$, the tent function $(u-d(x,\cdot))_+$
vanishes on the comparison axis. Its integral against $\mu$ is at
least a constant times $u^3$ by lower regularity. Since $0\in E$,
this gives
$|a_0|+\sup_{E\cap B_{40}}|z_x|\lesssim c_*^{1/3}h^{13/3}$.
The unit tent at zero then gives $c\asymp1$. To estimate $g(t)$ for
$|t|\le12$, let $\psi$ be a smooth cutoff supported in $B_{40}$ and
equal to one on $B_{32}$. The test function
$x\mapsto\psi(x)\varphi_\varepsilon(t-t_x)$ has Lipschitz constant
$O(\varepsilon^{-2})$, since
$|t_x-t_y|\le d(x,y)^2/4+|z_y|d(x,y)/2$.
By the horizontal bound, every point of either support in $B_{40}$
with $|t_x|\le13$ already lies in $B_{32}$. The two integrals of
the test function are therefore $g(t)$ and $c$, and their difference
is $O(c_*h^{13}\varepsilon^{-2})$. This proves \eqref{fb:projection}.

\medskip
\noindent\emph{Displacement and variance.}
Let $a$ be the mean of $z$ with respect to $\mu_0$, put $v(x)=z_x-a$,
and write
\[
 \mathcal A=\int |v|^2\,d\mu_0
 =\inf_{a'\in\R^{2n}}\int_{B_{32}}|z-a'|^2\,d\mu .
\]
For $|t|\le12$ define
\[
 d\mathbb P_t(x)=g(t)^{-1}\varphi_\varepsilon(t-t_x)\,d\mu_0(x),
 \quad V(t)=\int v\,d\mathbb P_t,\quad
 \mathcal V(t)=\int |v-V(t)|^2\,d\mathbb P_t .
\]
Thus $V(t)$ and $\mathcal V(t)$ are the mean and variance of $v$
under the probability measure $\mathbb P_t$. We extend them by zero
outside $[-12,12]$. Fubini's theorem and \eqref{fb:projection} give
\begin{equation}\label{fb:energy}
 \int (|V|^2+\mathcal V)\,dt\lesssim\mathcal A .
\end{equation}
For $|t|,|u|\le12$, expansion of the square gives
\begin{equation}\label{fb:var}
 \iint|v(x)-v(y)|^2\,d\mathbb P_t(x)d\mathbb P_u(y)
 =|V(t)-V(u)|^2+\mathcal V(t)+\mathcal V(u).
\end{equation}
The last two terms record exactly how much the mean square
displacement decreases when we replace $v$ by its averages.

To apply Lemma~\ref{fb:line} locally, choose a smooth cutoff
$0\le\chi\le1$ supported in $(-4,4)$ and equal to one on $[-2,2]$.
If $x\in E\cap B_1$, $y\in E$, $d(x,y)<r=r_j$ with $0\le j<L$, and
$|t-t_x|,|u-t_y|\le\varepsilon$, then
\[
 |t|\le1,\qquad
 |t-u|\le r^2/4+2\varepsilon+\eta^2/2\le r^2,\qquad |u|\le2.
\]
In the double integral defining $\int_{B_1}D_r\,d\mu$ we insert
the factors $\varphi_\varepsilon(t-t_x)$ and
$\varphi_\varepsilon(u-t_y)$ and integrate in $t,u$. Each factor
has integral one. The inequalities above allow us to enlarge the
domain to $x,y\in B_{32}$, $|t|\le1$, $|t-u|\le r^2$. On this
domain $\chi(t)=\chi(u)=1$. By \eqref{fb:projection} and
\eqref{fb:var},
\[
 \int_{B_1}D_r\,d\mu
 \lesssim \mathcal E_r(\chi V)+r^{-2}\int_{-2}^2\mathcal V(t)\,dt .
\]
Consequently
\begin{equation}\label{fb:upper}
 \sum_{j=0}^{L-1}\int_{B_1}D_{r_j}\,d\mu
 \lesssim \sum_{j=0}^{L-1}\mathcal E_{r_j}(\chi V)
       +h^{-2}\int_{-2}^2\mathcal V(t)\,dt .
\end{equation}

The variance term in \eqref{fb:upper} has the same weight
$h^{-2}$ as at the last scale. We can therefore estimate it by
reversing the comparison at that scale alone. In fact, if
$|t|\le6$ and $|t-u|\le h^2/16$, then any $x\in\supp\mathbb P_t$,
$y\in\supp\mathbb P_u$ satisfy $x\in B_8$ and
\[
 d(x,y)^4\le(2\eta)^4+
 16(h^2/16+2\varepsilon+\eta^2/2)^2<h^4.
\]
Restricting the time integrations to this smaller domain, we obtain
\begin{align*}
 \int_{B_8}D_h\,d\mu
 &\gtrsim h^{-4}\int_{|t|\le6}\int_{|t-u|\le h^2/16}
       |V(t)-V(u)|^2\,du\,dt
       +h^{-2}\int_{-2}^2\mathcal V(t)\,dt .
\end{align*}
To estimate the differences of $\chi V$, we use
$|\chi(t)V(t)-\chi(u)V(u)|\le|V(t)-V(u)|+
C|t-u||V(u)|$ on this domain. Since
$h^{-4}\int_{|s|\le h^2/16}s^2\,ds\lesssim h^2$, we obtain from
\eqref{fb:energy}
\begin{equation}\label{fb:terminal}
 \mathcal E_{h/4}(\chi V)+h^{-2}\int_{-2}^2\mathcal V(t)\,dt
 \lesssim\int_{B_8}D_h\,d\mu+h^2\mathcal A .
\end{equation}

\medskip
\noindent\emph{Recovering the one-dimensional convolution.}
In view of Lemma~\ref{fb:line} and \eqref{fb:terminal}, it remains
to control $\|K*(\chi V)\|_2$ by the transform on the original
measure and the error at the largest scale. For $|t|\le8$ put $\mathcal Z(t)=\int Z_L\,d\mathbb P_t$.
Then $\supp\mathbb P_t\subset B_8$, and replacing $\mu$ by $\mu_0$
in $Z_L$ does not change these averages because
$\supp\kappa_j\subset B_1$ for $j\ge0$. For $x,y\in E\cap B_{32}$
with $|t-t_x|,|u-t_y|\le\varepsilon$, we claim
\begin{align}
 &\left|\sum_{j=0}^{L-1}\kappa_j(y^{-1}x)-J(v(x)-v(y))K(t-u)\right|
 \notag\\
 &\hspace{18mm}\lesssim h^{-5}(\eta^2+\varepsilon)|v(x)-v(y)|
 \lesssim h|v(x)-v(y)| .\label{fb:error}
\end{align}
To prove this, first hold the central coordinate of $y^{-1}x$
fixed. Since $\kappa_j$ is odd in the horizontal variable, its
Taylor expansion at zero has no constant or quadratic term. The
cubic remainder is bounded by $C r_j^{-5}|z_x-z_y|^3$. In the linear
term, replacing the central coordinate by $t-u$ introduces an error
at most $C r_j^{-5}(2\varepsilon+\eta^2/2)|z_x-z_y|$ by
\eqref{fb:bounds}. The claim follows from \eqref{fb:projection} and
$\sum_{j=0}^{L-1}r_j^{-5}\lesssim h^{-5}$.

We now insert $\int_{\R}\varphi_\varepsilon(u-t_y)\,du=1$ in
$\mathcal Z(t)$ and integrate the linear term in \eqref{fb:error}
first in $x,y$. Only $|u|\le9$ contributes to this term, since $K$
is supported in $[-1/4,1/4]$. We obtain on $[-8,8]$
\[
 \mathcal Z=J\big[V(K*g)-K*(gV)\big]+\mathcal R,\qquad
 \|\mathcal R\|_{L^2(-8,8)}\lesssim h\mathcal A^{1/2}.
\]
Indeed, \eqref{fb:error} bounds $|\mathcal R(t)|$ by
\[
 Ch\left(\mu_0(B_{32})\int|v|\,d\mathbb P_t
                    +\int|v|\,d\mu_0\right).
\]
The stated $L^2$ estimate follows from Cauchy--Schwarz, upper
regularity and \eqref{fb:energy}. To isolate $K*V$ we write
$g=c+(g-c)$. The constant disappears from $K*g$ because $\int K=0$,
and the bound $\|g-c\|_{L^\infty(-12,12)}\lesssim h$ offsets the
factor $h^{-1}$ in $\|K\|_1\lesssim h^{-1}$. Young's inequality gives
\[
 \|K*g\|_{L^\infty(-8,8)}\lesssim1,\qquad
 \|K*((g-c)V)\|_{L^2(-8,8)}\lesssim\mathcal A^{1/2}.
\]
Since $J$ is an isometry and $c\asymp1$, the formula for $\mathcal Z$
and Jensen's inequality imply
\begin{equation}\label{fb:recover}
 \|K*V\|_{L^2(-8,8)}^2
 \lesssim\int_{-8}^8|\mathcal Z(t)|^2\,dt+\mathcal A
 \lesssim\int_{B_8}|Z_L|^2\,d\mu+\mathcal A .
\end{equation}
It remains to commute $\chi$ past convolution with $K$. The first
absolute moment satisfies $\int|u||K(u)|\,du\lesssim
\sum_{j=0}^{L-1}r_j\lesssim1$, so
\[
 \|K*(\chi V)-\chi(K*V)\|_2
 \le \|\chi'\|_\infty\left(\int |u||K(u)|\,du\right)\|V\|_2
 \lesssim\mathcal A^{1/2}.
\]
Applying \eqref{fb:lineest} to $\chi V$ in \eqref{fb:upper}, with
\eqref{fb:terminal} and \eqref{fb:recover} for the resulting terms, gives
\[
 \sum_{j=0}^{L-1}\int_{B_1}D_{r_j}\,d\mu
 \lesssim \int_{B_8}|Z_L|^2\,d\mu+\mathcal A+\int_{B_8}D_h\,d\mu .
\]
This is \eqref{block}, with a constant independent of $L$.

\section{Summing the block estimates on a tree}\label{sec:tree}

In passing from \eqref{block} to Proposition~\ref{prop:tree} we
encounter a difficulty specific to the symmetric kernel. Its integral
over two overlapping pieces of the measure need not vanish. To exploit
the cancellation in the central variable, we would like both measures
in this integral to project to Lebesgue measure in time, at least
approximately. We therefore keep track of the reciprocal density
along with the partial transform. A suitable Bellman function puts
the \emph{square} of a density ratio in the linear term for the
transform. Symmetrizing this term allows us to distribute the two
density factors between the two variables.

\subsection{Stopping and local errors}

Let $S$ be the top of a finite tree $\mathcal T$ of depth $N$ as in
Proposition~\ref{prop:tree}. We use the kernels $P_j,\kappa_j$ of
Section~\ref{sec:intro} at radii $r_j=\sigma^j\ell(S)$ and write
\[
 Y_i=\sum_{0\le j<i}\kappa_j*\mu,\qquad Y_0=0 .
\]
These sums include the contribution of $\mu$ outside $S$. We shall
use the two bounds
\begin{equation}\label{tr:uniform}
 \left\|\sum_{j=l}^{b-1}\kappa_j*(f\mu)\right\|_2\le C\|f\|_2,\qquad
 |Y_i(p)-Y_i(q)|\le C_D\,d(p,q)/r_i
 \quad(d(p,q)\le D r_i).
\end{equation}
For the first bound, the kernel of the sum differs from the
corresponding truncation of $K_2^{\rm e}$ only on a bounded number
of annuli of fixed ratio at each end. Regularity bounds the integral
of the absolute difference in each variable, so the estimate follows
from Schur's test and \eqref{R}$_{\rm e}$. The second bound follows by
summing the Lipschitz estimates $C_D/r_j$ for the individual terms.

We first stop the tree to keep the partial sums bounded. For $p\in S$
we average $Y_N=Y_i+(Y_N-Y_i)$ over $B(p,r_i)$. The second estimate
in \eqref{tr:uniform} bounds the oscillation of $Y_i$ there. The
tail depends only on $\mu|_{B(p,2r_i)}$, so the first estimate and
Cauchy--Schwarz bound its average absolute value by a constant.
Restricting the input of $Y_N$ to $B(x_S,(C_0+3)\ell(S))$ leaves
these averages unchanged. Denoting the resulting function by
$Y_N^{\rm loc}$ and the centered maximal operator by $\mathcal M_\mu$,
we obtain
\[
 \max_{0\le i\le N}|Y_i(p)|\le C+\mathcal M_\mu(|Y_N^{\rm loc}|)(p),
 \qquad \|Y_N^{\rm loc}\|_2\le C\mu(S)^{1/2}.
\]
The maximal inequality allows us to fix $M_*$ so that the exceptional
set $\{p\in S:\max_{0\le i\le N}|Y_i(p)|>M_*\}$ has measure at most
$\mu(S)/2$. We remove the maximal tree cubes contained in this set,
together with their descendants. On each removed subtree we restart
the sums at its top and repeat the construction. Since the sum of
the top masses over all iterations is at most $2\mu(S)$, it suffices
to prove \eqref{treebound} on the retained part of each tree.

We now write $\mathcal T$ for the retained tree with top $S$. We use
the notation of Section~\ref{sec:den} for the nets, partitions,
fitted axes, masses $M_u,A_u$, ratios $\eta_u=A_u/M_u$, discrepancies
$d_u$, sets $F_i,I_i$ and cutoffs $w_i$. We fix $A_*>100(C_{\rm b}+10)$
and call an index $u\in I_i$ active. Set
\[
 X_u=M_u^{-1}\int\phi_uY_i\,d\mu,\qquad
 B=\sum_{Q\in\mathcal T}\beta_Q^2\mu(Q),\qquad B_*=B+\mu(S).
\]
Each retained cube at level $i$ contains a point where $|Y_i|\le M_*$.
It follows from \eqref{tr:uniform} that $|Y_i|\le M_*+C$ within any
fixed multiple of $r_i$ of $F_i$. In particular, the averages $X_u$
are uniformly bounded for active $u$. All fixed apertures below are
independent of the block length $L$ and of the parameter $\Lambda$
introduced later.

For a sufficiently large fixed $D$ write
\[
 \alpha_u^*=\alpha_D(p_u,r_i),\quad
 \beta_u^*=\beta_\mu(p_u,Dr_i),\quad
 \Omega_u=\operatorname{osc}_{E\cap B(p_u,Dr_i)}Y_i .
\]
Here the oscillation is the supremum of $|Y_i(p)-Y_i(q)|$ over
pairs in the indicated set. The following estimate holds also if
we enlarge the individual apertures by different fixed factors.
\begin{equation}\label{tr:errors}
 \sum_i\sum_{u\in I_i}M_u
 \big((\alpha_u^*)^2+(\beta_u^*)^2+d_u^2+o_u(D)^2+\Omega_u^2\big)
 \le C_D B_* .
\end{equation}
Corollary~\ref{den:net} gives all but the last term. Since
$\kappa_j=TP_j$, the integral of $\kappa_j(y^{-1}p)$ in $y$ against
any axis measure vanishes for every $p$. For $p,q\in B(p_u,Dr_i)$
and $j<i$ the function
$y\mapsto\kappa_j(y^{-1}p)-\kappa_j(y^{-1}q)$ is supported in
$B(p_u,D'r_j)$. A mixed derivative estimate at scale $r_j$ bounds
its Lipschitz constant by $C_D\sigma^{i-j}r_j^{-3}$. Hence
\[
 \Omega_u\le C_D\sum_{j<i}\sigma^{i-j}\alpha_{D'}(p_u,r_j).
\]
For each active $u$ choose a tree cube of level $i$ within
$(A_*+1)r_i$ of $p_u$. At level $j<i$ we may replace
$\alpha_{D'}(p_u,r_j)$ by the coefficient at the ancestor of this
cube, with a fixed enlargement of the aperture. For fixed $i,j$,
the sum of $M_u$ over the indices assigned to any one ancestor is
bounded by a constant times its mass. Thus Cauchy--Schwarz with weights
$\sigma^{i-j}$ and Lemma~\ref{density} give \eqref{tr:errors}.
The estimate also controls the squared oscillations of $(X,\eta)$
among neighboring indices at the same level, since $X_u$ is a
local average of $Y_i$.

We next isolate the effect of the boundary of the tree. In each
block let $b=i+L$. For a sufficiently large fixed $D_0$, we exclude
$u\in I_i$ from the interior estimates if $B(p_u,D_0r_i)$ contains
an inactive net point of some level $i\le j\le b$. To make use of the factor $\Lambda$ in \eqref{tr:master}, we need
a lower bound for $V_X$ in terms of the weighted sum of Jones numbers.
We will prove
\begin{equation}\label{tr:boundary}
 \sum_i\sum_{u\ {\rm excluded}} M_u\le C_L\mu(S).
\end{equation}
Indeed, by nesting we can fix $g$ so large that $w_{i-g}=1$ on
$B(p_u,(D_0+2)r_i)\cap E$ whenever $i\ge g$. If $p_v$ is an inactive
point as above at level $j$, then
$1-w_b\ge1-w_j\ge\phi_v\ge c$ on $B(p_v,r_j)\cap E$.
Since $r_j\ge\sigma^L r_i$, the lower mass bound gives
$M_u\le C\sigma^{-2L}\int_{B(p_u,(D_0+2)r_i)}
(w_{i-g}-w_b)\,d\mu$. The balls have bounded overlap at each level,
and the sum of the differences $w_{i-g}-w_b$ telescopes. The first
$g$ levels contribute at most $C_g\mu(S)$. The same argument allows
us to set aside any fixed number of initial levels.

Here and below a patch consists of a net cutoff and a fixed
enlargement of its ball. Once we have written an identity using the
full partitions, we estimate the patches meeting its support as
follows. At each level $i\le j\le b$ we assign each contributing
patch to one active $u\in I_i$ within a fixed multiple of $r_i$.
Such an index exists because every term involves a level $i$ cutoff
or its value at a nearby point. We choose $D_0$ large enough to
include all the neighboring net points needed in each estimate.
A patch is interior if its assigned index was not excluded.

For the remaining patches, \eqref{tr:uniform} bounds $Y_i$ in the
neighborhood of $p_u$ under consideration. Each further summand is
bounded, so $|Y_j|\le C(1+L)$ there throughout the block. In particular
the normalized coefficients below are bounded by $C_{\Lambda,L}$
even on these patches. At each level $j$ the patches assigned to $u$
have total mass $O(M_u)$ by bounded overlap. Thus \eqref{tr:boundary}
bounds their total contribution, summed over all excluded indices and
all blocks, by $C_{\Lambda,L}\mu(S)$.

For an interior patch $D'$ at level $j\in[i,b]$ with center $p_{D'}$
put
\[
 \omega_{i,D'}=\max_{u,u'}\big(|X_u-X_{u'}|+|\eta_u-\eta_{u'}|\big),
 \qquad
 e_{D',b}^2=\frac1{M_{D'}}\sum_{v} M_v d_v^2 .
\]
The maximum is over level $i$ centers within a fixed multiple of
$r_i$ of $p_{D'}$. The sum is over level $b$ centers within a fixed
multiple of $r_j$ of $p_{D'}$. We take both multiples large enough
to include every cutoff used below. For each integer $0\le t\le L$,
\begin{equation}\label{tr:offset}
 \sum_i\sum_{\substack{D'\ {\rm interior}\\j=i+t}} M_{D'}
 \left((\alpha_{D'}^*)^2+(\beta_{D'}^*)^2+
       \omega_{i,D'}^2+e_{D',b}^2\right)\le C B_* .
\end{equation}
The constant is independent of $t$ and $L$. Indeed, the level $j$
patches near each level $i$ center have total mass $O(r_i^2)$,
so \eqref{tr:errors} controls the term with $\omega_{i,D'}$.
For the term with $e_{D',b}$ we reverse the order of summation.
Each level $b$ center belongs to only boundedly many of the enlarged
level $j$ balls, and \eqref{tr:errors} applies again.

\subsection{Weights and the convexity inequality}

Let $\Lambda\ge1$ and define
\[
 U_u=e^{\Lambda|X_u|^2},\qquad U_Q=e^{\Lambda|Y_i(x_Q)|^2}
 \quad(\ell(Q)=r_i),\qquad
 B_\Lambda=\sum_{Q\in\mathcal T} U_Q\beta_Q^2\mu(Q).
\]
The uniform bound on $X_u$ would give a comparison constant
exponential in $\Lambda$. To absorb the density term later we need a
constant independent of both $\Lambda$ and $L$. This is where we first
use the small horizontal oscillation of the tree.

Choose a fixed $g$ so large that $(D+A_*+2C_0)\sigma^g<H-C_0$,
increasing $D$ first to cover the apertures used below. For $j\ge g$
each enlarged patch near $F_j$ then lies in $B(x_A,H\ell(A))$
for an ancestor $A$ at level $j-g$ of a nearby tree cube. Since
$b_A\le\tau$, the horizontal diameter of $E$ in this ball is at
most $C\tau r_j$. The bound $|\kappa_j(z,t)|\le C r_j^{-3}|z|$
on the support of the kernel gives $|\kappa_j*\mu|\le C\tau$ on
$E$ in the patch.

Consider points $p,q\in E$ at distance $O(r_i)$ from each other,
with $p$ within $O(r_i)$ of $F_i$ and $q$ within $O(r_{i'})$ of
$F_{i'}$, where $i'\ge i$. For $i\ge g+N_0$ the terms of
$Y_i(p)-Y_{i'}(q)$ with $j<i-N_0$ contribute at most $C\sigma^{N_0}$
by the Lipschitz bounds. The remaining terms contribute at most
$C(N_0+i'-i)\tau$ by the preceding estimate and the nesting of the
$F_j$. Both bounds persist under averaging against the cutoffs.

Fix $a$ with $\sigma^a(H+C_0)<1$. For $i'-i\le L+a+2g$, we can
therefore make the ratio of any two such weights lie between $1/2$
and $2$ by first taking $N_0$ large depending on $\Lambda$ and then
$\tau$ small depending on $\Lambda,L$. Indeed the arguments of the
weights stay in a fixed ball. We treat the initial levels separately,
as in \eqref{tr:boundary}. In particular,
\begin{equation}\label{tr:weighted}
 \sum_j\sum_{u\in I_j}U_u M_u(\beta_u^*)^2
 \le C B_\Lambda+C_\Lambda\mu(S).
\end{equation}
To obtain \eqref{tr:weighted}, we bound $\beta_u^*$ by $C\beta_A$
using the ball inclusion above, compare $U_u$ with $U_A$ and sum
the masses assigned to $A$ by bounded overlap. Only the second
constant in \eqref{tr:weighted} depends on $\Lambda$.

We now choose a Bellman function that controls the increments of
both $X_u$ and $\eta_u$ (see \cite{VV} for the general method).
Fix $0<a_0<a_1$ with $a_0\le\eta_u\le a_1$. For an integer
$d\ge a_1/a_0$ let $p=d+2$ and choose $A$ so that
$A\eta^{-p}\ge4$ throughout this interval. Set
\begin{equation}\label{tr:bellman}
 \mathcal F(X,\eta)=\eta^2\exp(A\eta^{-p}/p+\Lambda |X|^2).
\end{equation}
For $r=\eta'/\eta$ and $\Delta X=X'-X$, $\Delta\eta=\eta'-\eta$,
\begin{equation}\label{tr:convex}
 \frac{\mathcal F(X',\eta')-\mathcal F(X,\eta)
 -\mathcal F_\eta(X,\eta)\Delta\eta
 -r^2\mathcal F_X(X,\eta)\cdot\Delta X}{\mathcal F(X,\eta)}
 \ge \Lambda r^2|\Delta X|^2+(r-1)^2 .
\end{equation}
Indeed, if we use $e^u\ge1+u$ for the quotient of exponentials,
the difference between the left and right sides is bounded below by
\[
 \frac{A\eta^{-p}}p\big(r^{-d}-r^2+p(r-1)\big)
 =\frac{A\eta^{-p}}p(r-1)^2
       \left(\sum_{l=1}^{d}(d-l+1)r^{-l}-1\right)\ge0
\]
since $r\le d$. Moreover $0<-\mathcal F_\eta\le C e^{\Lambda|X|^2}$
with $C$ independent of $\Lambda$.

Write $\mathcal F(u)=\mathcal F(X_u,\eta_u)$ and use the same
convention for derivatives. In the following four sums the indices
are $i\ge0$, $u\in I_i$, $v\in\mathcal N_{b}$ with $b=i+L$,
and $M_{uv}=\int\phi_u\phi_v\,d\mu$. Define
\begin{align*}
 V_X&=\sum M_{uv}U_u|X_v-X_u|^2,&
 V_\eta&=\sum M_{uv}U_u|\eta_v-\eta_u|^2,\\
 D_X&=\sum M_{uv}\frac{\eta_v^2}{\eta_u^2}
              \mathcal F_X(u)\cdot(X_v-X_u),&
 D_\eta&=\sum M_{uv}\mathcal F_\eta(u)(\eta_v-\eta_u).
\end{align*}
Summing \eqref{tr:convex} gives
\begin{equation}\label{tr:master}
 c\Lambda V_X+c V_\eta+D_X+D_\eta\le C_{\Lambda,L}\mu(S).
\end{equation}
To see the telescoping in this estimate, observe that
$\sum_v M_{uv}=M_u$ for every active $u$. In the other direction
$\sum_{u\in I_i}M_{uv}=M_v$ for active $v$, since $w_i=1$ on
$\supp\phi_v$. The corresponding values of $\mathcal F$ thus
telescope in steps of $L$. For inactive $v$ meeting the support of
$w_i$, we have $\mathcal F(v)\le C_{\Lambda,L}$ and the total mass
of the corresponding pairs is at most
$\sum_i\int(w_i-w_b)\,d\mu\lesssim L\mu(S)$. The lower bound $c>0$
on the left of \eqref{tr:master} is independent of $\Lambda,L$.

\subsection{The lower bound for the transform variance}

We claim that
\begin{equation}\label{tr:variance}
 V_X\ge c_1 L B_\Lambda-C_\Lambda B_*
                  -C_{\Lambda,L}\tau^2 B_*-C_{\Lambda,L}\mu(S),
\end{equation}
with $c_1>0$ independent of $\Lambda,L$. Suppose $Q$ has depth
$j+a$. For each $p\in Q$ our choice of $a$ ensures that
$B(x_Q,H\ell(Q))\subset B(p,r_j)$, so the axis through $p$ gives
$\beta_Q^2\le C D_{r_j}(p)$. In the block starting at $i$ we count
the cubes of depths $j+a$ for $i\le j<b$. Apart from the initial
levels each cube occurs in exactly $L$ blocks. To apply \eqref{block}
we cover $F_i$ by the balls $B_u=B(p_u,r_i)$ with
$\dist(p_u,F_i)\le 2r_i$. Any fixed dilates of these balls have
bounded overlap at level $i$.

On balls with $\alpha_{64}(p_u,r_i)>c_*\sigma^{13L}$ we keep the
original Jones numbers. In the contribution of $B_u$ we integrate
$U_Q\beta_Q^2$ only over $Q\cap B_u$. Since $\beta_Q\le C\tau$ and
the cubes at a given level are disjoint, the sum over these balls
and all starting levels is bounded by
\[
 C_\Lambda L\tau^2\sum_{i,u\ {\rm as\ above}} M_u
 \le C_{\Lambda,L}\tau^2 B_*
\]
by \eqref{tr:errors}. The initial levels, including those with
$100r_i\ge\diam E$, contribute at most $C_{\Lambda,L}\mu(S)$.
For each remaining ball we use $\beta_Q^2\le C D_{r_j}$ on $Q$
and $U_Q\le2U_u$ whenever $Q\cap B_u\ne\varnothing$ in the block.
After translation and dilation, \eqref{block} bounds the contribution
of this ball by
\begin{equation}\label{tr:three}
 C U_u\left[
 \int_{8B_u}|Y_b-Y_i|^2\,d\mu+
 r_i^{-2}\inf_c\int_{32B_u}|z-c|^2\,d\mu+
 \int_{8B_u}D_{r_b}\,d\mu\right].
\end{equation}
The middle term sums to at most $C_\Lambda B_*$ by \eqref{tr:errors}.
For the other two terms we shall need the local errors in replacing
$Y_j$ by its averages. Set
\[
 E_j(p)=\sum_{v\in\mathcal N_j}\phi_v(p)|Y_j(p)-X_v|^2,\qquad
 G_j=E\cap\{p:\dist(p,F_j)<40r_j\}.
\]
Then
\begin{equation}\label{tr:end}
 \sum_j\int_{G_j}(E_j+D_{r_j})\,d\mu\le C B_*,
 \qquad \sup_{j,p\in E}(E_j(p)+D_{r_j}(p))\le C .
\end{equation}
Indeed, $|Y_j-X_v|\le\Omega_v$ on $E\cap\supp\phi_v$.
On each net ball we estimate the integral of $D_{r_j}$ by
subtracting the same minimizing horizontal constant $c$ from both
variables. The inequality $|z-w|^2\le2|z-c|^2+2|w-c|^2$ and the
mass upper bound give $CM_v(\beta_v^*)^2$ on this ball. Summing
by \eqref{tr:errors} gives the first estimate in \eqref{tr:end}.
The pointwise bound follows from \eqref{tr:uniform} and growth.

The last integral in \eqref{tr:three} is over a subset of $G_i$,
whereas \eqref{tr:end} controls the sum of the integrals of $D_{r_b}$
over $G_b$. Since the sets $G_j$ decrease,
$\sum_i\mu(G_i\setminus G_b)\le L\mu(G_0)\lesssim L\mu(S)$.
Thus we can enlarge $G_b$ to $G_i$ for both $D_{r_b}$ and $E_b$
at the expense of an additional $CL\mu(S)$ before weighting.

For $p\in8B_u\cap E$ we have
\[
 |Y_b-Y_i|^2(p)\le 3\sum_{u',v}\phi_{u'}(p)\phi_v(p)|X_v-X_{u'}|^2
                  +3 E_i(p)+3 E_b(p),
\]
where $u',v$ are at levels $i,b$. Each contributing $u'$ is active,
and $U_u\le2U_{u'}$ outside the initial levels. After integration
and summation, bounded overlap thus gives $C V_X$ for the double
sum, with $C$ independent of $\Lambda,L$. The estimates for $E_i$
and $E_b$ now give \eqref{tr:variance}.

\subsection{The density term}

Only a lower bound for $D_\eta$ is needed in \eqref{tr:master}.
We will show that
\begin{equation}\label{tr:eta}
 D_\eta\ge -C_2 L B_\Lambda-C_\Lambda B_*-C_{\Lambda,L}\mu(S)
\end{equation}
where $C_2$ is independent of $\Lambda,L$. Define
\[
 W_u=-\mathcal F_\eta(u),\quad W_i(p)=\sum_{u\in I_i}W_u\phi_u(p),
 \quad \Sigma_j=\sum_{v\in\mathcal N_j}\phi_v\sigma_v,\quad
 \nu_b=\sum_{v\in\mathcal N_b}\eta_v\phi_v\mu .
\]
All three sums are locally finite. Recall that $0\le W_u\le C U_u$.
Since $M_u\eta_u=A_u$, the contribution of level $i$ to $D_\eta$ is
\[
 D_{\eta,i}=\sum_{u\in I_i} W_u A_u-\int W_i\,d\nu_b .
\]
We first compare $\nu_b$ with $\Sigma_b$. For an interior patch
$v$ at level $b$ we have $\sum_{u\in I_i}\phi_u=1$ on $\supp\phi_v$,
since $C_{\rm b}\sigma<1$. Thus when estimating differences of
$W_i$ there, we can subtract the same coefficient from every
$W_u$. The Lipschitz bounds for the cutoffs give
$\Lip(W_i|_{\supp\phi_v})\le C_\Lambda\omega_{i,v}/r_i$.
Extending the restriction with this bound and using the definition
of $d_v$ gives
$\left|\int W_i\phi_v\,d(\eta_v\mu-\sigma_v)\right|
\le C_\Lambda\sigma^L M_v\omega_{i,v}d_v$.
By \eqref{tr:offset} and \eqref{tr:boundary}, the total error in
replacing $\nu_b$ by $\Sigma_b$ is at most
$C_\Lambda B_*+C_{\Lambda,L}\mu(S)$.

We can now compare the axis measures one level at a time. The first
difference is
\begin{align*}
 \sum_{u\in I_i} W_u A_u-\int W_i\,d\Sigma_{i+1}
 &=\sum_{u\in I_i} W_u\int\phi_u(1-\Phi_{i+1})\,d\sigma_u\\
 &\quad+\sum_{u\in I_i,v\in\mathcal N_{i+1}} W_u
          \int\phi_u\phi_v\,d(\sigma_u-\sigma_v).
\end{align*}
The first term is nonnegative, and \eqref{den:switch2} bounds
the second from below by $-C\sum_{u\in I_i}U_u M_u(\beta_u^*)^2$.
For $i<j<b$ the successive differences take the form
\begin{align*}
 \int W_i\,d(\Sigma_j-\Sigma_{j+1})
 &=\int W_i(1-\Phi_{j+1})\,d\Sigma_j\\
 &\quad+\sum_{D'\in\mathcal N_j,v\in\mathcal N_{j+1}}
           \int W_i\phi_{D'}\phi_v\,d(\sigma_{D'}-\sigma_v).
\end{align*}
Here we used $\Phi_j=1$ on $\supp\phi_v$. Again the first term
is nonnegative. In the second term we write $W_i$ as the sum of
$W_i(p_{D'})$ and its variation from this value. On each interior
patch the weight comparison gives $W_i(p_{D'})\le C U_{D'}$, so
\eqref{den:switch2} applies to the constant part. On $\supp\phi_{D'}$
the level $i$ partition sums to one, and the variation has Lipschitz
constant at most $C_\Lambda\omega_{i,D'}/r_i$. Applying
\eqref{den:switch1} to the variation, we obtain the following
bound for the absolute value of the sum over $v$ at $D'$.
\[
 C U_{D'}M_{D'}(\beta_{D'}^*)^2+
 C_\Lambda \sigma^{j-i}M_{D'}\omega_{i,D'}\beta_{D'}^* .
\]
The first term sums to at most $C L B_\Lambda+C_{\Lambda,L}\mu(S)$
by \eqref{tr:weighted}, since each level occurs at most $L$ times.
For the second term \eqref{tr:offset} and the summability of
$\sigma^{j-i}$ give $C_\Lambda B_*$. Including the excluded patches
by \eqref{tr:boundary} proves \eqref{tr:eta}. In particular the terms
containing $1-\Phi$ have a favorable sign, so the coefficient of
$L B_\Lambda$ is independent of $\Lambda$.

\subsection{Changing both measures in the transform term}

The factor $\eta_v^2/\eta_u^2$ in $D_X$ will allow us to use
$\nu_b$ in both variables of the kernel. Our aim is to show that
for every $\varepsilon>0$,
\begin{equation}\label{tr:X}
 D_X\ge -\varepsilon V_\eta-C_{\Lambda,\varepsilon} B_*
                 -C_{\Lambda,L}\tau B_*-C_{\Lambda,L}\mu(S).
\end{equation}
Set
\[
 \mathbf A_i(p)=\sum_{u\in I_i}\phi_u(p)\,\mathbf A_u,\qquad
 \mathbf A_u=\mathcal F_X(u)/\eta_u^2,\qquad
 H_b(p)=\sum_{v\in\mathcal N_b}\eta_v^2\phi_v(p).
\]
As in the preceding subsection, the partition identity on $E$
gives $|\mathbf A_i(p)-\mathbf A_i(q)|\le
C_\Lambda\omega_{i,D'}d(p,q)/r_i$ for $p,q\in E$ in the enlargement
of an interior patch $D'$ at level $j\ge i$.

We begin by undoing the averages in $D_X$. When replacing $X_v$
by $Y_b(p)$, the identity $\int\phi_v(Y_b-X_v)\,d\mu=0$ allows us
to subtract $\mathbf A_i(p_v)$ from $\mathbf A_i(p)$ in the error.
The bound on differences thus gives at most
$C_\Lambda\sigma^L M_v\omega_{i,v}\Omega_v$ on each interior patch.
Similarly, when replacing $X_u$ by $Y_i(p)$, we can subtract
$\eta_u^2$ from $H_b$ in the error. Since
$|\eta_v^2-\eta_u^2|\le C|\eta_v-\eta_u|$, Young's inequality bounds
this second error by
$\varepsilon V_\eta+C_{\Lambda,\varepsilon}\sum_{i,u\in I_i}M_u\Omega_u^2$.
In view of \eqref{tr:errors}, \eqref{tr:boundary} and
\eqref{tr:offset}, it remains to estimate
\begin{equation}\label{tr:pair0}
 \sum_i\sum_{j=i}^{b-1}
 \iint \mathbf A_i(p)\cdot\kappa_j(q^{-1}p)H_b(p)\,d\mu(p)d\mu(q).
\end{equation}

To compare $H_b(p)\,d\mu(p)d\mu(q)$ with $d\nu_b(p)d\nu_b(q)$
we expand the two level $b$ partitions. Since
$\kappa_j(q^{-1}p)=\kappa_j(p^{-1}q)$ we may interchange $(p,v)$
and $(q,w)$ in the resulting sum. Writing $\mathbf A_p=\mathbf A_i(p)$
and $\mathbf A_q=\mathbf A_i(q)$, we find that the symmetrized
coefficient of $\phi_v(p)\phi_w(q)$ in the difference is
\begin{equation}\label{tr:sym}
 \tfrac14(\mathbf A_p+\mathbf A_q)(\eta_v-\eta_w)^2+
 \tfrac14(\mathbf A_p-\mathbf A_q)(\eta_v^2-\eta_w^2).
\end{equation}
We localize $p$ by the level $j$ partition. On an interior patch
$D'$ write $r=r_j$, $\beta=\beta_{D'}^*$ and $\alpha=\alpha_{D'}^*$.
The support of the kernel puts $p$ and $q$ in a fixed enlargement
of the same patch. For the pairs in this enlargement we have
\begin{align}
 \sup|\kappa_j(q^{-1}p)|&\le C\tau r^{-2},&
 \iint|\kappa_j(q^{-1}p)|\,d\mu(p)d\mu(q)&\le C M_{D'}\beta ,
 \label{tr:size}\\
 |\eta_v-\eta_w|&\le C_L(\alpha+\beta).
 \label{tr:ratios}
\end{align}
In \eqref{tr:size} both variables lie in $E$ and we omit the initial
levels. The supremum bound follows from the horizontal diameter
estimate. The integral bound follows from Cauchy--Schwarz and
$|\kappa_j(q^{-1}p)|\le C r^{-3}|z_p-z_q|$.

To prove \eqref{tr:ratios}, we normalize $r=1$ and let $a$ be the
minimizing horizontal constant on the enlarged ball. Since
$\delta=r_b/r_j\ge\sigma^L$, Jensen's inequality and lower regularity
give $|a_v-a|\le C_L\beta$ for every fit at level $b$ in this
enlargement. If the fit was replaced, the same bound follows from
the positive lower bound on the Jones number of the smaller ball
and ball inclusion. For sufficiently small $\alpha$, a comparison
axis through $a'$ with discrepancy at most $2\alpha$ has density
$c\asymp1$ and satisfies $|a'-a|\lesssim\alpha+\beta$. The density
bounds follow by testing with tents at the center. For the distance
estimate we test with a cutoff times $z-a$ and apply Cauchy--Schwarz
and the lower mass bound. When $\alpha=0$ the same argument applies
by passage to a minimizing sequence. Testing with $\phi_v$ and
moving the comparison axis to $a_v$ in the smooth cutoff gives
$|M_v-c A_v|\le C_L(\alpha+\beta)M_v$. Thus $\eta_v$ and $\eta_w$
are both within $C_L(\alpha+\beta)$ of $1/c$. For larger $\alpha$,
\eqref{tr:ratios} follows directly from the uniform bounds on the
ratios.

In the first term of \eqref{tr:sym}, \eqref{tr:ratios} gives the
square of the approximation error, leaving us free to use the
supremum bound in \eqref{tr:size}. In the second, the difference
$\mathbf A_p-\mathbf A_q$ already gives decay in $j-i$, so we use
only boundedness of the ratios and the integral bound in
\eqref{tr:size}. The sum of the two contributions on $D'$ is at most
\[
 C_{\Lambda,L}\tau M_{D'}(\alpha^2+\beta^2)
   +C_\Lambda\sigma^{j-i} M_{D'}\omega_{i,D'}\beta .
\]
By \eqref{tr:offset} the first term sums to at most
$C_{\Lambda,L}\tau B_*$, and the geometric factor in the second
gives $C_\Lambda B_*$. Together with \eqref{tr:boundary}, these
are precisely the errors allowed in \eqref{tr:X}.

\subsection{Comparison with Lebesgue measure in time}

With $\nu_b$ in both variables, each summand of \eqref{tr:pair0}
takes the form $\int\mathbf A_i\cdot T F_{j,b}\,d\nu_b$, where
$F_{j,b}=P_j*\nu_b$. We wish to keep the derivative on the entire
localized primitive. Since the level $j$ partition sums to one
in a neighborhood of $E$, we have $\sum T\phi_{D'}=0$ there.
We can therefore write the integral as
\begin{align}
 &\sum_{D'\in\mathcal N_j}\mathbf A_i(p_{D'})\cdot
           \int T(\phi_{D'}F_{j,b})\,d\nu_b \notag\\
 &\quad+\sum_{D'\in\mathcal N_j}
  \int(\mathbf A_i-\mathbf A_i(p_{D'}))\cdot
                 T(\phi_{D'}F_{j,b})\,d\nu_b .\label{tr:product}
\end{align}
The second line benefits from the oscillation estimate for
$\mathbf A_i$ on $E$. We also have
\[
 \int |T(\phi_{D'}F_{j,b})|\,d\nu_b\le C M_{D'}\beta .
\]
Indeed the term with $T\phi_{D'}$ is controlled by
$|T\phi_{D'}|\lesssim r^{-2}$ and
$|P_j(q^{-1}p)|\le C r^{-1}|z_p-z_q|$, and the term with
$TF_{j,b}$ by \eqref{tr:size} and $\nu_b\le C\mu$. Thus the
second line of \eqref{tr:product} contributes at most
$C_\Lambda\sigma^{j-i} M_{D'}\omega_{i,D'}\beta$ per interior patch.

For the first line, where the coefficient is constant on each patch,
we will use cancellation in time to prove
\begin{equation}\label{tr:key}
 \left|\int T(\phi_{D'}F_{j,b})\,d\nu_b\right|
 \le C M_{D'}\sigma^{b-j}\beta e_{D',b}
          + C_L\tau M_{D'}(\alpha^2+\beta^2).
\end{equation}
The key point is that the constant multiplying $\sigma^{b-j}$
is independent of $L$. If $\alpha$ exceeds a threshold $c_L>0$
to be chosen below, the horizontal diameter bound gives
$C\tau M_{D'}$, which suffices for \eqref{tr:key}. We may thus
assume $\alpha\le c_L$. A left translation takes the minimizing axis
on the enlarged ball to $\{0\}\times\R$ and the center of that ball
to a point with time coordinate zero. We then rescale to $r=1$,
dividing the measures by $r^2$. On returning to the original scale,
the left side of \eqref{tr:key} acquires a factor $r^2\asymp M_{D'}$.
In these normalized coordinates, on the fixed region of integration,
\begin{equation}\label{tr:small}
 |z|\le C\tau\ \text{on }E,\qquad
 \int |z|^2\,d\mu\le C\beta^2,\qquad \beta\le C\tau .
\end{equation}
The first bound follows from the diameter estimate because the
minimizing constant is a mean.

Write $\phi=\phi_{D'}$. Choose a fixed bounded open interval $I$
containing the time coordinates of all pairs in the support of
$\phi(p)P_0(q^{-1}p)$, as well as the supports in time of the
linearizations on the axis. Here $P_0$ denotes the primitive at
unit scale. In both variables we can replace the rescaled $\nu_b$ by
a finite sum $\nu=\sum_{v\in\mathcal V}\eta_v\phi_v\mu$. We take
$\mathcal V$ to consist of all level $b$ centers in a fixed ball
large enough to include the centers of every cutoff meeting the
region of integration or $\{0\}\times I$. In this way we retain
each cutoff in full. The apertures were chosen so that these
centers, their neighboring cutoffs and their fitting balls lie in
the enlarged ball defining $\alpha,\beta$, and so that every index
in $\mathcal V$ occurs in $e_{D',b}$. The measure $\nu$ has total
mass bounded independently of $L$.

Let $\lambda$ be the projection of $\nu$ onto the time axis and let
$\mathcal L^1$ denote Lebesgue measure there. We claim that
\begin{equation}\label{tr:projection}
 \Delta=\sup_{\substack{f\in C_c^1(I)\\\|f\|_{C^1}\le1}}
     \left|\int f\,d(\lambda-\mathcal L^1)\right|
 \le C\delta e_{D',b}+C_L\beta^2,\qquad \delta=\sigma^{b-j}.
\end{equation}
We compare $\lambda$ first with the projections of the cutoff
measures on their own axes and then with those on the common axis.
For each test in \eqref{tr:projection} these comparisons give
\begin{align*}
 \left|\int f\,d\lambda-\sum_{v\in\mathcal V}\int f(t)\phi_v(a_v,t)\,dt\right|
 &\le C\delta\sum_{v\in\mathcal V}M_vd_v\le C\delta e_{D',b},\\
 \left|\sum_{v\in\mathcal V}\int f(t)
              \big(\phi_v(a_v,t)-\phi_v(0,t)\big)\,dt\right|
 &\le C_L\beta^2 .
\end{align*}
For the first bound, the time coordinate is Lipschitz on the
bounded region under consideration, with a constant independent of
$L$. Extending $f(t)$ with the same Lipschitz bound, we can apply
the definition of $d_v$ and then Cauchy--Schwarz. For the second
bound, recall that $|a_v|\le C_L\beta$ by the proof of
\eqref{tr:ratios}. At this scale each cutoff $\psi_w$ in the
partition satisfies $X_e\psi_w(a_w,t)=0$ in every horizontal
direction. Since $X_e=\partial_e+\tfrac12\omega(z,e)T$, comparison
of the ordinary derivatives at $(a_w,t)$ and $(0,t)$ gives
\[
 |D_z\psi_w(0,t)|\le C_L|a_w|\le C_L\beta .
\]
Differentiating the quotient defining $\phi_v$ gives the same
bound at $(0,t)$. Taylor's formula with the second derivative bound
now gives $|\phi_v(a_v,t)-\phi_v(0,t)|\le C_L\beta^2$. There are
at most $C_L$ cutoffs to sum.

To finish the comparison, we check that
$\sum_{v\in\mathcal V}\phi_v(0,t)=1$ for $t\in I$.
The comparison axis lies within $C(\alpha+\beta)$ of the central
axis by the proof of \eqref{tr:ratios}. Each point of the comparison
axis over $I$ is within $C\alpha^{1/3}$ of $E$, as one sees by
testing with a tent in the enlarged ball and using $c\asymp1$.
We can make the sum of these distances less than $\sigma^L/2$
by choosing $c_L$ and then $\tau$ sufficiently small. The desired
identity follows from \eqref{den:partition}, proving
\eqref{tr:projection}. Only the first comparison contributed to
the coefficient of $\delta e_{D',b}$, which is therefore independent
of $L$.

To identify the time tests in \eqref{tr:key}, write $p=(z,t)$,
$q=(w,u)$ and set
\[
 \mathcal L(t,u)=\partial_t\big[\phi(0,t)D_zP_0(0,t-u)\big].
\]
At level $j$ the horizontal derivative estimate for the cutoffs
holds also after differentiation in time, since \eqref{den:normal}
holds along the entire axis. At this scale the estimate reads
$|D_z\phi(0,t)|+|D_zT\phi(0,t)|\le C\beta$. Taylor's formula and
the horizontal oddness of $P_0$ at each fixed time give
\begin{align*}
 &\partial_t\!\left[\phi(z,t)
        P_0\big(z-w,t-u-\tfrac12\omega(w,z)\big)\right]
   =\mathcal L(t,u)(z-w)+\mathcal R(p,q),\\
 &|\mathcal R(p,q)|
   \le C\big[(|z|+|w|)^3+\beta |z|(|z|+|w|)\big].
\end{align*}
The shift in time is quadratic, and both the primitive and its
time derivatives vanish at horizontal coordinate zero. This accounts
for the cubic order of the first error. By \eqref{tr:small} the
integral of the remainder against $\nu\otimes\nu$ is $O(\tau\beta^2)$.
The linear part has cancellation in both variables,
\[
 \int\mathcal L(t,u)\,dt=0,\qquad \int\mathcal L(t,u)\,du=0 .
\]
The first follows from compact support and differentiation. The
second uses $\int D_zP_0(0,t)\,dt=0$ from \eqref{fb:bounds}.
Interchanging the variables in the term containing $w$, we obtain
\[
 \iint \mathcal L(t,u)(z-w)\,d\nu(p)d\nu(q)
 =\int\left[\int(\mathcal L(t,u)-\mathcal L(u,t))\,d(\lambda-\mathcal L^1)(u)\right]
                         z\,d\nu(z,t).
\]
The functions of $u$ in brackets are supported compactly in $I$
and have uniformly bounded $C^1$ norms. Since $\int |z|\,d\nu\le C\beta$,
the right side is bounded by
$C\beta\Delta\le C\delta\beta e_{D',b}+C_L\tau\beta^2$.
Restoring the scale proves \eqref{tr:key}.

We now sum \eqref{tr:product}. The two lines give decay from
opposite ends of the block, and
$\sum_{j=i}^{b-1}(\sigma^{j-i}+\sigma^{b-j})\le 2/(1-\sigma)$.
By \eqref{tr:offset} these terms contribute at most $C_\Lambda B_*$
in total. The remaining interior terms are bounded by
$C_{\Lambda,L}\tau B_*$ and \eqref{tr:boundary} bounds the terms
from excluded patches by $C_{\Lambda,L}\mu(S)$. Together with
\eqref{tr:pair0}--\eqref{tr:sym} this proves \eqref{tr:X}.

\subsection{Proof of Proposition~\ref{prop:tree}}
With $\varepsilon=c/2$ we substitute \eqref{tr:variance},
\eqref{tr:eta} and \eqref{tr:X} into \eqref{tr:master}. Since
$0<\tau\le1$, we obtain
\[
 (c c_1\Lambda-C_2)L B_\Lambda+\tfrac c2 V_\eta
 \le C_\Lambda B+C_{\Lambda,L}\tau B+C_{\Lambda,L}\mu(S).
\]
We first fix $\Lambda$ so that $c c_1\Lambda-C_2\ge2$ and then
take $L>C_\Lambda+1$. These choices allow us to fix $N_0$ in the
weight comparison. Finally we choose $\tau$ small enough for all the
preceding estimates and for $C_{\Lambda,L}\tau\le1/2$. The constants
on the right are uniform as $\tau$ decreases. Since $B\le B_\Lambda$,
we can absorb both terms containing $B$, obtaining $B\le C\mu(S)$
on the retained tree. Summing over the tops from the initial stopping
argument proves \eqref{treebound} on the original tree.

\section{Packing the cubes of large horizontal oscillation}\label{sec:exit}

We continue to assume $k=0$ and $s=2$. To prove Proposition~\ref{prop:exit},
we must control the cubes on which the horizontal oscillation $b_Q$
exceeds the threshold in \eqref{treebound}. The flat subball property
allows us to start a new tree inside each such cube. Before a chain
can leave this tree, $b_Q$ must exceed its previous maximum many
times. We shall see that at each of these scales either the discrepancy
$\alpha_A$ is large or a Lipschitz test detects the oscillation
through the antisymmetric part of the kernel.

\subsection{Lipschitz tests}

For $A>1$ put
\[
 \Theta_A^{\rm Lip}(Q)=\frac{1}{\mu(Q)}
 \sup_g |\Lambda_\mu(g)|,
\]
where the supremum runs over real Lipschitz functions $g$ supported
in $B(x_Q,A\ell(Q))$ with $\int g\,d\mu=0$ and
$\Lip(g)\le\ell(Q)^{-1}$. Here $\Lambda_\mu$ is the vector pairing
in \eqref{pair}. For vector-valued $g$ we pair corresponding
components and sum. The resulting scalar pairing satisfies the
same estimates up to a dimensional factor.

\begin{lemma}\label{ex:bessel}
For each $A>1$ and every top cube $S_0$ one has
\begin{equation}\label{ex:theta}
 \sum_{Q\subset S_0}\Theta_A^{\rm Lip}(Q)^2\mu(Q)
 \lesssim_A\mu(S_0).
\end{equation}
\end{lemma}
\begin{proof}
For each cube $Q$ in a finite subcollection of the descendants of
$S_0$, choose an admissible test $g_Q$ and set $f_Q=g_Q/\sqrt{\mu(Q)}$.
The mean-zero condition and the Lipschitz bound give
$\|f_Q\|_\infty\lesssim_A\mu(Q)^{-1/2}$. If $\ell(P)=u\ell(Q)$
with $u\le1$, we can subtract $f_Q(x_P)$ in the pairing with $f_P$
to obtain
\[
 |\langle f_P,f_Q\rangle|
 \lesssim_A u\sqrt{\mu(P)/\mu(Q)} .
\]
The pairing vanishes unless the two supporting balls meet.
For a fixed pair of generations, the supporting ball of each $P$
meets those of $O_A(1)$ cubes $Q$. Conversely, for each
$Q$ the corresponding cubes $P$
have total measure $O_A(\mu(Q))$. Cauchy--Schwarz in $P$ followed
by summation in $Q$ thus bounds the operator norm of this block
of the Gram matrix by $C_Au$. Since $u$ decreases geometrically
with the difference of the generations, we obtain
$\sum_Q|\langle f,f_Q\rangle|^2\lesssim_A\|f\|_2^2$.

We apply this estimate to each component of $T_\mu\ind_D$, where
$D=B(x_{S_0},C_A\ell(S_0))$ contains $B(x_Q,2A\ell(S_0))$ for
every $Q\subset S_0$. By \eqref{pair}, the error in replacing
$\Lambda_\mu(f_Q)$ by $\langle T_\mu\ind_D,f_Q\rangle$ is at most
$C_A\sqrt{\mu(Q)}\ell(Q)/\ell(S_0)$. The squares of these errors
sum to $O_A(\mu(S_0))$. Since $\|T_\mu\ind_D\|_2^2\lesssim_A\mu(S_0)$,
taking the supremum independently over the tests and then over finite
subcollections proves \eqref{ex:theta}.
\end{proof}

\subsection{Rigidity for a quartic energy on the center}\label{sec:ric}

The antisymmetric kernel is cubic in the horizontal displacement.
Testing against the horizontal coordinate itself produces a fourth
power. When the rescaled supports approach the center, the resulting
energy takes the following form. Write $\mathcal A(x)=|x|^2x$ on
$\R^{2n}$ and, for $T>0$, define
\begin{align*}
 \mathcal F_T(v)&=\iint_{[-T,T]^2}
 \frac{|v(t)-v(u)|^4}{|t-u|^{5/2}}\,dt\,du,\\
 \mathcal L_T(v,g)&=\iint_{[-T,T]^2}
 \frac{\mathcal A(v(t)-v(u))\cdot(g(t)-g(u))}{|t-u|^{5/2}}\,dt\,du .
\end{align*}
The exponent $5/2$ comes from $d((0,t),(0,u))^5=32|t-u|^{5/2}$.

\begin{lemma}\label{ex:rigidity}
Let $v\colon\R\to\R^{2n}$ be continuous. Suppose that for $T\ge1$,
\begin{equation}\label{ex:bounds}
 |v(t)|\lesssim 1+|t|^{1/2},\qquad
 \mathcal F_T(v)\lesssim T^{3/2},
\end{equation}
and that
\begin{equation}\label{ex:limit}
 \lim_{M\to\infty}\mathcal L_M(v,g)=0
 \qquad
 \left(g\in C_c^\infty(\R,\R^{2n}),\ \int_{\R}g(t)\,dt=0\right).
\end{equation}
Then $v$ is constant.
\end{lemma}

\begin{proof}
We will test \eqref{ex:limit} against a sum of two localized
translates of $v$ minus $2v$. For this we need the equation for
compactly supported mean-zero tests in $W^{3/8,4}(\R,\R^{2n})$.
Suppose that $\supp g\subset[-T,T]$ with $T\ge1$. On $[-4T,4T]^2$
H\"older's inequality bounds the integral by
$\mathcal F_{4T}(v)^{3/4}[g]_{W^{3/8,4}}$. For $|t|\le T$ and
$|u|>4T$, the zero mean of $g$ permits us to subtract
$\mathcal A(-v(u))|u|^{-5/2}$ from the kernel paired with $g(t)$
at each finite outer truncation. The difference is bounded by
\[
 C_T\big((1+|v(u)|^2)|u|^{-5/2}
          +|v(u)|^3|u|^{-7/2}\big)
 \lesssim_T |u|^{-3/2}+|u|^{-2}.
\]
The tail is therefore bounded by $C_T\|g\|_1$, uniformly in the
outer truncation. These estimates give the desired extension by
mollification. Indeed, convolution with a smooth approximate identity
preserves the zero mean, enlarges the support by at most one for small
radii, and converges in $W^{3/8,4}$ by continuity of translations
(see also \cite[Theorem~2.4]{DNPV}).

We adapt the localized translations of \cite[Lemma~1]{SV}.
Fix $h\in\R$ and choose $\chi\in C_c^\infty((-2,2))$ equal to one
on $[-1,1]$. For $R$ sufficiently large relative to $1+|h|$, set
\[
 \Phi_\pm(t)=t\pm h\chi(t/R),\qquad
 v_\pm=v\circ\Phi_\pm^{-1},\qquad w_\pm=v_\pm-v.
\]
The maps $\Phi_\pm$ are increasing diffeomorphisms with derivatives
between $1/2$ and $3/2$, and they agree with the identity outside
$[-2R,2R]$. Thus $w_\pm$ are supported in that interval.
A change of variables on $[-4R,4R]^2$ and the integrability of the
kernel in the tail give $w_\pm\in W^{3/8,4}(\R)$. Changing variables
in the integral of $v_\pm$ over $[-M,M]$, $M>4R$, gives
\[
 \int_\R w_\pm(t)\,dt
   =\pm\frac hR\int_\R v(t)\chi'(t/R)\,dt.
\]
Although the two differences may have nonzero integrals, their
sum $w_++w_-$ is an admissible test.

For vectors $x,y$ the expansion of the fourth power gives
\[
 |x+y|^4-|x|^4-4\mathcal A(x)\cdot y
 =2|x|^2|y|^2+(2x\cdot y+|y|^2)^2\ge \tfrac13|y|^4.
\]
With $x=v(t)-v(u)$ and $y=w_\pm(t)-w_\pm(u)$, we integrate over
$[-M,M]^2$ against $|t-u|^{-5/2}$ and add the two inequalities.
This gives
\begin{align}
 \tfrac13\big(\mathcal F_M(w_+)+\mathcal F_M(w_-)\big)
 &\le \mathcal F_M(v_+)+\mathcal F_M(v_-)-2\mathcal F_M(v)
 \notag\\
 &\quad-4\mathcal L_M(v,w_++w_-).
 \label{ex:variation}
\end{align}
All energies here are computed on the same finite square, since
their individual limits may be infinite.

Each $\Phi_\pm$ maps $[-M,M]$ onto itself. Changing variables by
$\Phi_\pm$ in $\mathcal F_M(v_\pm)$ leaves the common numerator
$|v(t)-v(u)|^4$ and gives the kernels
\[
 K_\pm(t,u)=\frac{(1\pm a_t)(1\pm a_u)}
 {|t-u|^{5/2}(1\pm b_{tu})^{5/2}},
 \quad a_t=\tfrac hR\chi'(t/R),\quad
 b_{tu}=h\frac{\chi(t/R)-\chi(u/R)}{t-u}.
\]
On $[-4R,4R]^2$, all three quantities $a_t,a_u,b_{tu}$ are
$O(|h|/R)$. The terms linear in $h$ cancel in the sum, so
\[
 \big|K_+(t,u)+K_-(t,u)-2|t-u|^{-5/2}\big|
 \lesssim (h/R)^2|t-u|^{-5/2}.
\]
By \eqref{ex:bounds}, the integral of this bound against
$|v(t)-v(u)|^4$ is $O(h^2R^{-1/2})$. Outside the square, the
difference vanishes unless $|t|\le2R$ and $|u|>4R$, up to
interchanging $t$ and $u$. In this region $a_u=0$ and
$|b_{tu}|\lesssim |h|/|u|$. The numerator is now linear in $a_t$,
so the quadratic error contains no $a_t^2$ term. The sharper bound
for the difference is
\[
 C(|a_tb_{tu}|+|b_{tu}|^2)|t-u|^{-5/2}
 \lesssim \frac{h^2}{R}|u|^{-7/2}.
\]
Using \eqref{ex:bounds} again, we can therefore bound the tail by
\[
 C\frac{h^2}{R}\int_{|t|\le2R}\int_{|u|>4R}|u|^{2-7/2}\,du\,dt
 \lesssim h^2R^{-1/2}.
\]
As $M\to\infty$, the last term in \eqref{ex:variation} vanishes
by \eqref{ex:limit}. Monotone convergence on the left gives
$\mathcal F_\infty(w_+)+\mathcal F_\infty(w_-)\lesssim h^2R^{-1/2}$.
On any fixed bounded interval, $w_-(t)=v(t+h)-v(t)$ for all
sufficiently large $R$. Letting $R\to\infty$ shows that this
difference has zero energy on the interval. By continuity it is
constant there, hence constant on the line. Iterating the translation
by $h$ would give linear growth if this constant were nonzero,
contrary to \eqref{ex:bounds}. Since $h$ was arbitrary, $v$ is constant.
\end{proof}

\subsection{A lower bound at record values}

We now test at a cube $Q$ where $b_Q$ is at least as large as the
oscillation of every ancestor up to $S$. The second condition in
\eqref{ex:recordhyp} places $S$ far enough above $Q$ to control
the contribution from outside the ball associated with $S$.

\begin{lemma}\label{ex:record}
There are $A>1$ and $a,c,\tau_*>0$ with the following property.
Suppose $Q\subset S$, $H\ell(S)<\diam E$, $0<\delta=b_Q\le\tau_*$
and
\begin{equation}\label{ex:recordhyp}
 b_U\le\delta\quad(Q\subset U\subset S),\qquad
 \ell(Q)/\ell(S)\le\delta^4 .
\end{equation}
Then
\begin{equation}\label{ex:alternatives}
 \alpha_A(Q)\ge a\qquad\text{or}\qquad
 \Theta_A^{\rm Lip}(Q)\ge c\delta^4 .
\end{equation}
\end{lemma}

\begin{proof}
If the conclusion failed, then for each $j\ge2$ we could choose a
counterexample with $A=j$ and $a=c=\tau_*=1/j$, keeping the ADR
and operator bounds fixed. Denote the corresponding cubes by
$Q_j,S_j$ and set $\delta_j=b_{Q_j}$. We translate $x_{Q_j}$ to
the origin, dilate by $(H\ell(Q_j))^{-1}$, and multiply the measure
by $(H\ell(Q_j))^{-2}$. Write $\mu_j,E_j$ for the rescaled measure
and its support, and set $R_j^*=\ell(S_j)/\ell(Q_j)\ge\delta_j^{-4}$.
The upper mass bound holds at all radii, and the lower bound holds
at every fixed radius for all sufficiently large $j$.

The failure of the first alternative in \eqref{ex:alternatives}
gives $\alpha_j(Q_j)<1/j$. Consequently, after passage to a
subsequence,
\[
 \mu_j\rightharpoonup c_0'\,\delta_0\otimes dt
 \quad\text{locally},\qquad c_0'>0.
\]
Indeed, the rescaled discrepancy controls tests supported in
$B(0,j/H)$ up to a fixed normalization factor. Testing against
tents of arbitrarily small fixed radius at zero forces the comparison
axes to approach the axis through zero. A fixed tent then bounds
the densities above and away from zero. By the lower mass bound,
the distance functions of the supports converge locally uniformly
to the distance from the axis.

To retain the horizontal oscillation lost in this limit, we write
$B_R=B(0,R)$ and rescale the horizontal coordinate once more by setting
\[
 v_j(p)=z_p/\delta_j.
\]
The normalization and the record condition give, respectively,
\begin{equation}\label{ex:growth}
 \diam v_j(E_j\cap B_1)=1,\qquad
 |v_j(p)|\lesssim1+\rho(p)
 \quad(p\in E_j\cap B_{R_j^*/2}).
\end{equation}
For the growth bound, consider the rescaled ball associated with an
ancestor $U$ of $Q_j$ up to $S_j$. Its radius is $r=\ell(U)/\ell(Q_j)$,
and it contains $B_{r/2}$ by the choice of $H$. Since zero belongs
to the support, the horizontal diameter bound $r\delta_j$ on this
ball implies $|v_j(p)|\le r$ for $p\in E_j\cap B_{r/2}$. Starting at
$r=1$ and taking the first radius with $r>2\rho(p)$ gives
\eqref{ex:growth}.

\paragraph{Energy on the varying supports.}
The failure of the second alternative in \eqref{ex:alternatives}
will allow us to test against a cutoff times $v_j$ itself. For
each fixed $R\ge1$, every mean-zero vector test $g_j$ supported in
$B_{2R}$ with $\Lip(g_j)\le C_R/\delta_j$ satisfies
\begin{equation}\label{ex:test}
 \delta_j^{-3}|\Lambda_{\mu_j}(g_j)|
 \lesssim_R\delta_j^{-4}\Theta_j^{\rm Lip}(Q_j)=o_j(1).
\end{equation}
Indeed, the pullback of $g_j$ is supported in
$B(x_{Q_j},j\ell(Q_j))$ for large $j$ and has Lipschitz constant
at most $C_R/(H\delta_j\ell(Q_j))$. The kernel has degree $-2$,
so rescaling the pairing contributes the factor
$(H\ell(Q_j))^{-2}$, which cancels $\mu(Q_j)$ up to a fixed
constant. Thus the factor $\delta_j^{-4}$ on the right of
\eqref{ex:test} accounts for both the Lipschitz bound and the
normalization of the cubic kernel. The latter takes the form
\[
 K_j(p,q)=\delta_j^{-3}\mathcal K(p,q)
  =\frac{\mathcal A(v_j(p)-v_j(q))}{d(p,q)^5}.
\]
We estimate the tail in two ranges, according to whether the record
condition still controls the horizontal displacement. Fix
$p\in B_{2R}\cap E_j$. For $4R\le U<R_j^*/2$, integration over
$U\le\rho(q)<\min(2U,R_j^*/2)$ gives
\begin{equation}\label{ex:midtail}
 \int |K_j(p,q)-K_j(0,q)|\,d\mu_j(q)
 \lesssim U^2\left(\frac{RU^2}{U^5}+\frac{RU^3}{U^6}\right)
 \lesssim R/U .
\end{equation}
Here \eqref{ex:growth} bounds the change in the numerator by $CRU^2$,
while $|d(p,q)-\rho(q)|\le2R$ controls the change in the denominator.
Beyond this range we use the smoothness estimate for the original
kernel. For $R_j^*>8R$ it gives
\begin{equation}\label{ex:fartail}
 \int_{\rho(q)\ge R_j^*/2}|K_j(p,q)-K_j(0,q)|\,d\mu_j(q)
 \lesssim R\delta_j^{-3}/R_j^*\le R\delta_j .
\end{equation}
The mean-zero condition on $g_j$ justifies subtracting $K_j(0,q)$
in both ranges. Summing over dyadic annuli, we see that the part
of the pairing with $q$ outside $B_D$, $4R\le D<R_j^*/2$, is
bounded by $C(R/D+R\delta_j)\|g_j\|_{L^1(\mu_j)}$.

Choose $0\le\chi_R\le1$ equal to one on $B_R$ and supported in
$B_{2R}$, with $\Lip(\chi_R)\lesssim R^{-1}$. To meet the
mean-zero condition we set
\[
 m_j=\frac{\int\chi_R^4 v_j\,d\mu_j}{\int\chi_R^4\,d\mu_j},
 \qquad g_j=\chi_R^4(v_j-m_j).
\]
By \eqref{ex:growth}, $|m_j|\lesssim R$ and
$\|g_j\|_{L^1(\mu_j)}\lesssim R^3$. The map $p\mapsto z_p$ is
$1$-Lipschitz, so $g_j$ satisfies the Lipschitz bound in
\eqref{ex:test}. Taking $D=4R$ in the tail estimate and
antisymmetrizing the remaining integral, we obtain
\[
 \left|\frac12\iint_{B_{4R}^2}
 K_j(p,q)\cdot(g_j(p)-g_j(q))\,d\mu_j(p)d\mu_j(q)\right|
 \le CR^3+o_{j\to\infty,R}(1).
\]
The energy estimate rests on the following inequality, valid
for $0\le u,v\le1$ and vectors $x,y,m$.
\begin{align*}
 \mathcal A(x-y)\cdot\big[u^4(x-m)-v^4(y-m)\big]
 &\ge \tfrac12\max(u,v)^4|x-y|^4\\
 &\quad-C|u-v|^4(|x-m|^4+|y-m|^4).
\end{align*}
For $u\ge v$ the bracket equals $u^4(x-y)+(u^4-v^4)(y-m)$, so
the inequality follows from $u^4-v^4\le4u^3|u-v|$ and Young's
inequality. Interchanging the points covers $u<v$.
With $u=\chi_R(p)$ and $v=\chi_R(q)$, the error term involves
the cutoff difference. The upper mass bound and a sum over dyadic
shells give
\[
 \iint_{B_{4R}^2}
 \frac{|\chi_R(p)-\chi_R(q)|^4}{d(p,q)^5}\,d\mu_j(p)d\mu_j(q)
 \lesssim R^{-4}\mu_j(B_{4R})R\lesssim R^{-1}.
\]
Since $|v_j-m_j|\lesssim R$ on $E_j\cap B_{4R}$, the error
is $O(R^3)$. The cutoff equals one on $B_R$, so we conclude that
\begin{equation}\label{ex:energy}
 \iint_{B_R^2}\frac{|v_j(p)-v_j(q)|^4}{d(p,q)^5}\,d\mu_j(p)d\mu_j(q)
 \le CR^3+o_{j\to\infty,R}(1).
\end{equation}
\paragraph{Passage to the center.}
We need to show that the unit oscillation in \eqref{ex:growth}
survives in the limit. For a ball $B=B(p,r)\subset B_R$ centered
on $E_j$, let $(v_j)_B$ denote the average with respect to $\mu_j$.
By Jensen's inequality, \eqref{ex:energy} and the lower mass bound,
\[
 \frac1{\mu_j(B)}\int_B |v_j-(v_j)_B|^4\,d\mu_j
 \le \frac{r^5 2^5}{\mu_j(B)^2}
 \iint_{B^2}\frac{|v_j(x)-v_j(y)|^4}{d(x,y)^5}\,d\mu_j(x)d\mu_j(y)
 \lesssim_R r ,
\]
for all sufficiently large $j$. Thus the averages on concentric
balls of radii $r$ and $r/2$ differ by $O_R(r^{1/4})$. Summing over
successive halvings and using continuity gives the same bound for
$|v_j(p)-(v_j)_B|$. If $p,q\in E_j\cap B_{R/4}$ and $d(p,q)<R/8$,
we compare the averages on the two balls of radius $d(p,q)$ about
$p$ and $q$ with the average on $B(p,3d(p,q))$. It follows that
$|v_j(p)-v_j(q)|\lesssim_R d(p,q)^{1/4}$. For distances at least
$R/8$ this estimate follows directly from \eqref{ex:growth}.

The uniform modulus of continuity and local bounds now yield a
continuous limit $v$ on the axis. Indeed, for each point of a
countable dense subset of the axis, choose approximating points
in $E_j$ and pass to a common subsequence along which the values
of $v_j$ converge. The modulus of continuity then gives
$v_j(p_j)\to v(t)$ whenever $p_j\in E_j$ tends to $(0,t)$.
Equivalently, $v_j(p)-v(t_p)\to0$ uniformly on compact subsets
of the varying supports. Choose pairs of points in $E_j\cap B_1$
whose images under $v_j$ are at distance tending to one. After
passing to a subsequence, both points converge in $\overline B_1$,
and their limiting values under $v$ are still at distance one.
Thus $v$ is nonconstant.

Since $\rho(0,t)=2\sqrt{|t|}$, the growth bound in \eqref{ex:bounds}
follows from \eqref{ex:growth}. To obtain the energy bound there,
we take the lower limit in \eqref{ex:energy} on $B_{3\sqrt T}$,
first inserting continuous cutoffs away from the diagonal and then
exhausting the square $[-T,T]^2$. This gives
$\mathcal F_T(v)\lesssim T^{3/2}$ for $T\ge1$.

It remains to verify the weak equation \eqref{ex:limit}. Given
$g\in C_c^\infty(\R,\R^{2n})$ of integral zero, multiply $g(t_p)$ by
a smooth compactly supported horizontal cutoff equal to one near
zero. Subtracting a vector multiple of a fixed smooth bump with
positive limiting integral gives a test $g_j$ of zero $\mu_j$-mean.
The vector coefficient tends to zero by weak convergence. These
tests have uniformly bounded Lipschitz constants and supports in
a fixed $B_{2R}$. In the antisymmetrized integral over $B_D^2$,
$D\ge4R$, the contribution from $d(p,q)<\varepsilon$ is at most
\[
 C_D\left(\iint_{\substack{p,q\in B_D\\d(p,q)<\varepsilon}}
 \frac{|g_j(p)-g_j(q)|^4}{d(p,q)^5}\,d\mu_j(p)d\mu_j(q)\right)^{1/4}
 \lesssim_D\varepsilon^{1/4}
\]
by H\"older's inequality, \eqref{ex:energy} and the upper mass
bound. Away from the diagonal, we may insert a continuous cutoff
and pass to the limit by weak convergence of the product measures,
since the limiting measure assigns zero mass to $\partial B_D$.
By \eqref{ex:midtail}--\eqref{ex:fartail}, the tail is bounded by
$C_R(D^{-1}+\delta_j)$. We now let $j\to\infty$ in \eqref{ex:test},
then $\varepsilon\downarrow0$ and finally $D\to\infty$. The ball $B_D$
cuts out the interval $(-D^2/4,D^2/4)$ on the axis, so the resulting
identity is \eqref{ex:limit} up to the positive factor $(c_0')^2/64$.
Lemma~\ref{ex:rigidity} forces $v$ to be constant, contradicting
the unit oscillation. This proves \eqref{ex:alternatives}.
\end{proof}

\subsection{Counting the exits}

\begin{proof}[Proof of Proposition~\ref{prop:exit}]
Fix $A,a,c,\tau_*$ as in Lemma~\ref{ex:record} and decrease the
threshold $\tau$ in \eqref{treebound}, if necessary, so that
$\tau\le\tau_*$. Below a fixed top $S_0$ with $H\ell(S_0)<\diam E$
we call $Q$ bad if $b_Q>\tau$, and good otherwise.
For each good $S\subset S_0$, let $\mathcal T(S)$ consist of those
$Q\subset S$ for which every $U$ with $Q\subset U\subset S$ is good.
Applying \eqref{treebound}
and Lemma~\ref{density} to finite truncations and passing to the
limit gives
\begin{equation}\label{ex:within}
 \sum_{Q\in\mathcal T(S)}
 \left(\beta_Q^2+\ind_{\{\alpha_A(Q)\ge a\}}\right)\mu(Q)
 \le C_*\mu(S).
\end{equation}
Inside each bad cube we seek a descendant with oscillation so small
that the chain must pass through many new maxima before the next exit.
The enlarged ball for a child lies in that of its parent,
so $b_Q\le\sigma^{-1}b_{\widehat Q}$. Fix an integer $N>2C_*$,
then $0<d_0<\min(1,\tau\sigma^{N+2})$ and an integer $h_0$ with
$\sigma^{h_0}\le d_0^4$. We claim that every bad $P\subset S_0$
has a descendant $S$ within a fixed number $M_0$ of generations
such that
\[
 b_S\le d_0\sigma^{h_0},\qquad \mu(S)\ge c'\mu(P).
\]
To prove the claim, apply \eqref{seedcondition} in an interior ball
of $P$ of radius comparable to $\ell(P)$. On the resulting ball
$B(y,r)$ the horizontal diameter of the support is at most
$2\varepsilon r$. Let $S$ be the largest cube containing $y$ with
$\ell(S)\le r/(4H)$. Then $S\subset P$, the enlarged
ball of $S$ lies in $B(y,r)$, and $H\ell(S)>\sigma r/4$. Hence
$b_S\le 8\varepsilon/\sigma$, which is at most $d_0\sigma^{h_0}$
if we choose $\varepsilon$ sufficiently small. The lower bound
on $r/\ell(P)$ and regularity give uniform constants $M_0,c'$.

Along any chain from $S$ to its first bad descendant, $b_Q$ is
at most $d_0$ for the first $h_0$ generations. Starting
with $d_0$ as the running maximum, mark each cube at which $b_Q$
strictly exceeds the previous maximum. Each increase is by a factor
of at most $\sigma^{-1}$. Our choice of $d_0$ therefore forces at
least $N$ marked cubes strictly before the first bad cube. At every
such cube $Q$ we have $\delta=b_Q>d_0$ and
\[
 b_U\le\delta\quad(Q\subset U\subset S),\qquad
 \ell(Q)/\ell(S)\le\sigma^{h_0}\le d_0^4<\delta^4.
\]
Lemma~\ref{ex:record} gives $\alpha_A(Q)\ge a$ or
$\Theta_A^{\rm Lip}(Q)\ge cd_0^4$ at each of these cubes. Suppose
a chain reaches an exit and none of its marked cubes before the exit
satisfies the latter bound. The chain must then contain at least $N$
cubes in $\mathcal T(S)$ with $\alpha_A(Q)\ge a$. By \eqref{ex:within},
the set of points of $S$ on such chains has measure at most
$C_*\mu(S)/N$. Its complement $X_P$ in $S$ therefore has measure
at least $c'\mu(P)/2$ and includes every point whose chain never exits.

For a fixed $x$, group the bad cubes $P$ with $x\in X_P$ according to
their generation modulo $M_0+1$. Given two consecutive cubes in
one group, the second lies strictly below the descendant $S$ chosen
for the first. Since the second cube is bad, the chain through $x$
must leave $\mathcal T(S)$. By the definition of $X_P$, some cube
strictly between the two bad cubes satisfies
$\Theta_A^{\rm Lip}\ge cd_0^4$. Within each group the intervening
generation intervals are disjoint. Counting down to a finite depth
and then taking the limit gives
\[
 \sum_{\substack{P\subset S_0\\ b_P>\tau}}\ind_{X_P}(x)
 \le (M_0+1) \bigg(\ind_{S_0}(x)+
 \sum_{\substack{Q\subset S_0\\ \Theta_A^{\rm Lip}(Q)\ge cd_0^4}} \ind_Q(x) \bigg).
\]
Since $\mu(X_P)\ge c'\mu(P)/2$, integration and \eqref{ex:theta} give
\[
 \sum_{\substack{P\subset S_0\\ b_P>\tau}}\mu(P)
 \lesssim \mu(S_0)+c^{-2}d_0^{-8}
 \sum_{Q\subset S_0}\Theta_A^{\rm Lip}(Q)^2\mu(Q)
 \lesssim \mu(S_0).
\]
It remains to sum \eqref{ex:within} over the maximal trees of
good cubes. Each root is either $S_0$ or a child of a bad cube,
so the sum of the root masses is $O(\mu(S_0))$. The tree estimate
and the uniform bound for $\beta_Q$ on bad cubes now yield
$\sum_{Q\subset S_0}\beta_Q^2\mu(Q)\lesssim\mu(S_0)$.
For bounded $E$, the finitely many initial generations with
$H\ell(Q)\ge\diam E$ satisfy the same estimate by boundedness of
$\beta_Q$. The dyadic characterization \eqref{pre:dyad} proves
\eqref{S}.
\end{proof}

\section{Sharpness of the hypotheses}\label{sec:examples}

\subsection{Why the higher spatial dimension condition is needed}\label{sec:why}

For every $0\le k<n$ the product example of Hoffman and Jaye
\cite[Theorem~7.1(A)]{HJ} satisfies \eqref{R} but fails \eqref{S}.
We include the calculation to make explicit the cancellation
of the particular kernel $K_s$.

Fix an isotropic subspace $U$ of dimension $k+1$ and a Euclidean
$1/2$-ADR measure $\nu$ on the line with unbounded support.
One choice starts with the Cantor probability measure on the
numbers in $[0,1]$ with base-four digits $0$ and $3$, both digits
having equal weight. Dilate by $4^j$ and multiply the mass by
$2^j$ for $j\ge0$. By self-similarity these measures agree on
their common intervals $[0,4^j]$ as $j$ increases. In the resulting
measure, the basic intervals of length $4^l$ have mass $2^l$ and
are separated by at least $4^l$ for every $l\in\mathbb Z$. This
gives the required regularity at all radii.

Let $\mu=dz_U\otimes\nu$ on $U\times\R$. The group law on this
subgroup is additive, so a ball of radius $r$ is comparable to a
product of a horizontal ball of radius $r$ and a time interval of
length $r^2$. In particular $\mu$ is $s$-ADR. Given a vertical
$k$-plane $(a+V)\times\R$, we can choose a unit vector in
$U\cap V^\perp$. The variance in this direction on an inscribed
product box gives $\beta_\mu(x,r)\gtrsim1$ at every point and scale.
Moreover $\mu$ itself belongs to the comparison class for $d'=k+1$,
so $\mathfrak a_{k+1}(x,r)=0$ everywhere on the support.

To check \eqref{R}, take a smooth annular piece
$K_r=\phi(\rho/r)K_s$ from a dyadic partition of unity. Its Fourier
transform in $U$ satisfies
\[
 |\widehat K_r(\xi,t)|\lesssim
 r^{-1}\min(r|\xi|,(r|\xi|)^{-2})\ind_{\{|t|\le Cr^2\}}
\]
and vanishes at $\xi=0$. The factor $r^{-1}$ comes from the
homogeneity $-s$ and the $k+1$ horizontal variables of integration.
Oddness in those variables gives the bound at low frequencies,
and two integrations by parts give the bound at high frequencies.
Since $\nu([t-Cr^2,t+Cr^2])\lesssim r$, Schur's test in time
cancels the factor $r^{-1}$. The remaining bound is summable over
dyadic $r$ uniformly in $\xi$. Plancherel's theorem thus gives
uniform bounds for all finite sums of consecutive pieces.
Passing to sharp annular truncations changes the kernel only on
two annuli of bounded ratio, where upper regularity and Schur's
test give the same bound. This proves \eqref{R}.

\subsection{The antisymmetric part at the central endpoint}

At $k=0$ there is a second difficulty even after imposing \eqref{H}.
A small horizontal displacement enters the antisymmetric kernel
cubically and the symmetric kernel linearly. A lacunary series
allows us to separate these two orders of vanishing.

\begin{proposition}\label{crit2}
There is a $2$-ADR measure in $\H^n$ satisfying \eqref{H} for $k=0$
such that the antisymmetric part of $K_2$ has uniformly bounded
truncations, while both \eqref{R} and \eqref{S} fail.
\end{proposition}
\begin{proof}
Fix a horizontal unit vector $e$ and consider the curve and measure
given by
\[
 a(t)=\sum_{j\ge1}2^{-j/2}j^{-1/2}\sin(2\pi 2^jt),\qquad
 p(t)=(a(t)e,t),\qquad \mu=p_\# dt .
\]
For $0<|h|<1/2$, choose $J$ so that $2^J\le 1/|h|<2^{J+1}$.
Estimating the first $J$ terms by the mean value theorem gives
\[
 |a(t)-a(t-h)|
 \lesssim |h|\sum_{j\le J}2^{j/2}j^{-1/2}
          +\sum_{j>J}2^{-j/2}j^{-1/2}
 \lesssim |h|^{1/2}\big(\log(2/|h|)\big)^{-1/2}.
\]
Splitting the first sum at $J/2$ shows that it is bounded by
a constant times its last term. The group law on $\R e\times\R$
is additive and $a$ is bounded, so $d(p(t),p(t-h))\asymp |h|^{1/2}$
for all $h$. In particular $\mu$ is $2$-ADR. Using the axis through
$p(t)$ as a competitor, we see that $\beta_\mu(p(t),r)$ tends to
zero uniformly in $t$ as $r\downarrow0$ by the increment estimate,
and as $r\to\infty$ by boundedness of $a$. By \eqref{fwd:separation},
only a fixed compact interval of radii in $(0,\infty)$ can contribute
to \eqref{H}, so \eqref{H} holds.

The antisymmetric kernel is bounded in absolute value by
$C|h|^{-1}(\log(2/|h|))^{-3/2}$ for $0<|h|<1/2$ and by
$C|h|^{-5/2}$ for $|h|\ge1/2$. Both bounds are integrable in their
respective ranges, which proves \eqref{R}$_{\rm a}$ by Schur's test.

Consider now the component along $Je$. Up to a nonzero constant
and an error dominated by an integrable function of $h$, this
component equals
\[
 \frac{\operatorname{sgn}(h)}{|h|^{3/2}}\big(a(t)-a(t-h)\big).
\]
for $0<|h|<1/2$. Indeed, writing $\Delta a=a(t)-a(t-h)$ and
factoring $(16h^2)^{5/4}$ out of $(|\Delta a|^4+16h^2)^{5/4}$,
we see that the error is $O(|h|^{-1}(\log(2/|h|))^{-5/2})$.
We may truncate at $\varepsilon<|h|<1/2$ in place of the corresponding
metric radii. Since $d(p(t),p(t-h))\asymp |h|^{1/2}$, the difference
is supported on two annuli of bounded ratio and has uniformly
bounded operator norm.

We apply this last truncated kernel to $\ind_{[-1,2]}$ in the
$t$-coordinate. On $[0,1]$ the cosine coefficient of the output
at frequency $2^j$ is
\[
 2^{1-j/2}j^{-1/2}\int_\varepsilon^{1/2}
               h^{-3/2}\sin(2\pi2^jh)\,dh .
\]
As $\varepsilon\downarrow0$, this coefficient tends to a limit
of absolute value at least $c j^{-1/2}$ for all large $j$.
This follows by scaling, since pairing consecutive half periods of
the sine against the decreasing weight gives
$\int_0^\infty u^{-3/2}\sin u\,du>0$. The squares of the limiting
coefficients have divergent sum. Orthogonality and Fatou's lemma
therefore rule out \eqref{R}.

The same divergence can be seen directly in the Jones numbers.
For $l=c r^2$ with $c>0$ sufficiently small, $B(p(t),r)$ contains
$p(t+h)$ whenever $|h|<l$. Thus
\[
 \int_0^1\beta_\mu(p(t),r)^2\,dt
 \ge r^{-4}\int_0^1\inf_b\int_{-l}^l|a(t+h)-b|^2\,dh\,dt
 =\frac{l}{r^4}\sum_{j\ge1}\frac{2^{-j}}{j}
 \big(1-\operatorname{sinc}^2(2\pi 2^j l)\big),
\]
where $\operatorname{sinc}(u)=\sin(u)/u$. The equality follows by
choosing the interval mean for $b$ and applying Parseval's identity
over one period. Whenever $1\le 2^j c r^2\le2$, the $j$th term on
the right, including the prefactor, is bounded below by $c'/j$.
These intervals of radii have disjoint interiors and the same
positive logarithmic length. Integrating in $dr/r$ and summing in
$j$ gives divergence on any sufficiently large ball containing
$p([0,1])$. This proves the failure of \eqref{S}.
\end{proof}

\noindent\textbf{Acknowledgements.}
The authors acknowledge the use of AI tools to develop part of the mathematical arguments in this article.

\end{document}